\documentclass{amsart}

\usepackage[normalem]{ulem}
\usepackage{amsmath,amsthm,amsfonts,amscd,amssymb,tikz-cd}
\usepackage{verbatim}      	%
\usepackage{listings} %

\usepackage{mathtools}
\usepackage{epsfig}         	%
\usepackage{url}		%
\usepackage{epic,latexsym}
\usepackage{graphicx}
\usepackage{subcaption}
\usepackage{xcolor}

\usepackage{lcd}
\usepackage{mathrsfs}
\usepackage[centering,text={15.5cm,22cm},
marginparwidth=20mm,dvips]{geometry}

\usepackage{hyperref}
\hypersetup{%
pdftitle={Split Bases for Quantum Cluster Algebras Associated with Triangular Extensions},
pdfauthor={Fan Qin and Maopeng Wang},
pdfkeywords={quantum cluster algebra, triangular basis, split basis, triangular extension},
bookmarksnumbered,
pdfstartview={FitH},
breaklinks=true,
colorlinks=true, %
allcolors=black,
linkcolor=red,
citecolor=blue,
urlcolor=black,
linktocpage=true
}%

\usepackage[hypcap=true]{caption}

\usepackage{lscape}
\usepackage{tabularx}
\usepackage{marginnote}
\usepackage[all]{xy}
\usepackage{enumitem}
\usepackage{stmaryrd}
\usepackage{tipa}
\usepackage{upgreek}

\DeclareMathOperator{\uf}{uf}

\def\!{\mskip-\thinmuskip}
\let\?=\overline
\let\:=\colon

\let\x=\times

\theoremstyle{plain}%
\ifdefined\thm
\else
    \theoremstyle{plain}
    \newtheorem{thm}{Theorem}[section]
\fi

\ifdefined\prop
\else
    \theoremstyle{plain}
    \newtheorem{prop}[thm]{Proposition}
\fi

\ifdefined\cor
\else
    \theoremstyle{plain}
    \newtheorem{cor}[thm]{Corollary}
\fi

\ifdefined\lem
\else
    \theoremstyle{plain}
    \newtheorem{lem}[thm]{Lemma}
\fi

\ifdefined\def
\else
    \theoremstyle{definition}
    \newtheorem{def}[thm]{Definition}
\fi

\ifdefined\defn
\else
    \theoremstyle{definition}
    \newtheorem{defn}[thm]{Definition}
\fi

\ifdefined\example
\else
    \theoremstyle{definition}
    \newtheorem{example}[thm]{Example}
\fi

\ifdefined\eg
\else
    \theoremstyle{definition}
    \newtheorem{eg}[thm]{Example}
\fi

\ifdefined\rem
\else
    \theoremstyle{remark}
    \newtheorem{rem}[thm]{Remark}
\fi

\ifdefined\prob
\else
    \theoremstyle{definition}
    \newtheorem{prob}[thm]{Problem}
\fi

\ifdefined\ques
\else
    \theoremstyle{definition}
    \newtheorem{ques}[thm]{Question}
\fi

\newtheorem{dfn}[thm]{Definition}

\newtheorem{asm}[thm]{Assumption}

\newcommand{\calU}{{\mathcal U}}

\newcommand{\supp}{\operatorname{supp}}

\usepackage{tikz}
\usetikzlibrary{arrows.meta,calc}

\newcommand{\paren}[2]{{#1}^{(#2)}}

\newenvironment{myproof}[1][\proofname]{\proof[#1]\mbox{}}{\endproof}

\usepackage{tikz-cd}

\newcommand{\tB}{\widetilde{B}}

\newcommand{\NN}{\mathbb{N}}

\newcommand{\codeg}{\mathrm{codeg}}%

\newcommand{\clAlg}{{\mathcal{A}}}
\newcommand{\bClAlg}{\overline{\clAlg}}

\ifdefined\supp
\else
    \newcommand{\supp}{\operatorname{supp}}
\fi

\ifdefined\G
    \renewcommand{\G}{{\mathbb G}}
\else
    \newcommand{\G}{{\mathbb G}}
\fi

\ifdefined\C
    \renewcommand{\C}{{\mathbb C}}
\else
    \newcommand{\C}{{\mathbb C}}
\fi

\usepackage{comment}

\title{Split bases for quantum cluster algebras associated with triangular extensions}

\author{Fan Qin}
\address{Beijing Normal University \\ China}
\email{qin.fan.math@gmail.com}

\author{Maopeng Wang}
\address{Beijing Normal University \\ China}
\email{mpwang@mail.bnu.edu.cn}

\thanks{}

\begin{document}

    \begin{abstract}
    We consider quantum upper cluster algebras admitting a full-rank, injective-reachable seed whose principal part is a triangular extension of two blocks. For each basis parametrized by the tropical points, we construct a corresponding (weak) PBW-type basis called the split basis. We show that the common triangular basis is the Kazhdan--Lusztig-type basis associated with the corresponding split basis.

    Our construction applies to quantum upper cluster algebras with common
    triangular bases whose principal quivers belong to the Kontsevich--Soibelman class $\mathcal P$, including Lie-theoretic examples arising from double
    Bott--Samelson cells. As an application, we give a new proof that the
    Berenstein--Zelevinsky triangular basis coincides with the common
    triangular basis for acyclic seeds.
    \end{abstract}

    \maketitle

    \setcounter{tocdepth}{1} \tableofcontents{}

    \section{Introduction}	\label{intro}
    \subsection{Background}
    {Cluster algebras, introduced by Sergey Fomin and Andrei Zelevinsky
    \cite{fomin2002cluster}, are commutative algebras whose generators, called
    cluster variables, are constructed recursively. They have natural
    quantizations \cite{BerensteinZelevinsky05}. {These algebras occur, for example, as the homogeneous
    coordinate rings of Grassmannians and flag varieties.} Fomin and Zelevinsky's
    original motivation was to provide a combinatorial framework for studying
    dual canonical bases \cite{Lusztig90,Lusztig91,Kashiwara90} and total
    positivity \cite{Lusztig96}. {\color{black}Cluster algebras also appear in}
    Teichm\"uller spaces and higher Teichm\"uller theory
    \cite{fock2006moduli}, as well as the representation theory of quivers and
    finite-dimensional algebras; see the survey \cite{Keller12}. More recently,
    cluster algebras have been connected to symplectic topology, where they
    arise as coordinate rings of braid varieties
    \cite{casals2022cluster,casals2022lagrangian,casals2022infinitely,casals2024microlocal}.}
    
    The first author introduced common triangular bases for injective-reachable quantum cluster algebras~\cite{qin2017triangular}, providing cluster-algebraic analogues of the dual canonical bases arising in quantum groups. See the survey~\cite{qin2025introductionRTcanonicalBasesCluster}
    for the representation-theoretic interpretation of common triangular bases. The existence of
    common triangular bases has been established for many quantum cluster algebras
    arising from Lie theory~\cite{qin2023analogs}. For an acyclic skew-symmetrizable seed, the common triangular basis coincides with the corresponding Berenstein--Zelevinsky triangular basis ~\cite{BerensteinZelevinsky2012} \cite{qin2019compare} \cite{qin2020dual}.

    For the negative half of a finite-type quantum group, each reduced expression of the longest Weyl group element %
    determines a convex order on the positive roots and a corresponding PBW basis, whose elements are ordered products of divided powers of the associated root vectors. The canonical basis is the Kazhdan--Lusztig-type basis associated with this PBW basis. Since common triangular bases serve as analogs of dual canonical bases in the cluster setting, it is natural to seek a PBW-type basis from which the common triangular basis can be obtained via a Kazhdan--Lusztig-type unitriangular transition. This leads to the following question.

    \begin{ques}
        For which quantum upper cluster algebras does there exist a PBW-type basis, i.e., a basis consisting of monomials in  distinguished algebra elements, such that the common triangular basis is the Kazhdan--Lusztig-type basis associated with it?
    \end{ques}

    The first author answered the analogous question for the partially
    compactified quantum upper cluster algebras arising from half-decorated
    double Bott--Samelson cells~\cite[Theorem~8.10]{qin2023analogs}.
    In this setting, normalized ordered products of fundamental variables
    form a PBW-type basis, called the standard basis. The common triangular
    basis is the Kazhdan--Lusztig basis associated with this standard basis.
    
    In this paper, we study the question for seeds whose principal parts
    are triangular extensions of two blocks. Given a basis \(\mathcal B\) parametrized by
    tropical points, we construct a \emph{split basis} using the two blocks, which is of PBW type. When \(\mathcal B\) is the common triangular basis, we further show that  \(\mathcal B\) is the Kazhdan--Lusztig-type
    basis associated with the corresponding split basis. Notice that this basis is of \emph{PBW-type in a weak sense}: we do not allow arbitrary monomials in the construction, since the cluster algebra is not a (skew-)polynomial ring in general.

    \subsection{Main results}

    Let \(I\) be a finite set of vertices with a decomposition
    \(I=I_{\mathrm{uf}}\sqcup I_{\mathrm f}\) into unfrozen and frozen vertices. For our main results, we fix an injective-reachable seed \(t\)
    (Definition~\ref{inje_ass}) satisfying the full-rank condition of
    Assumption~\ref{asm:full-rank}. Let \(\mathcal U=\mathcal U(t)\) be the
    corresponding quantum upper cluster algebra. Assume that the principal
    part of \(t\) is a triangular extension. After interchanging the two
    blocks if necessary, we write
    \[
    I_{\mathrm{uf}}=I_{\mathrm{uf}}^{(1)}\sqcup I_{\mathrm{uf}}^{(2)},
    \]
    such that the entries of the exchange matrix of $t$ satisfy \(b_{ij}\leq 0\) for all \(i\in I_{\mathrm{uf}}^{(1)}\) and
    \(j\in I_{\mathrm{uf}}^{(2)}\). In the skew-symmetric case, by our convention, all arrows between
    the two blocks point from \(I_{\mathrm{uf}}^{(2)}\) to
    \(I_{\mathrm{uf}}^{(1)}\).
    
    For \(i=1,2\), let \(t^{(i)}\) denote the seed obtained from \(t\)
    by freezing \(I_{\mathrm{uf}}\setminus I_{\mathrm{uf}}^{(i)}\).
    Thus \(t^{(i)}\) has the same index set \(I\) as \(t\), with
    unfrozen index set \(I_{\mathrm{uf}}^{(i)}\).
    Let \(\mathcal U^{(i)}:=\mathcal U(t^{(i)})\) denote the corresponding
    quantum upper cluster algebra, where all frozen variables are inverted.
    Denote by \(\overline{\mathcal U^{(i)}}\) its partial compactification
    with respect to the newly frozen variables.
    More precisely, it consists of the elements of \(\mathcal U^{(i)}\)
    regular along \(X_j=0\) for all
    \(j\in I_{\mathrm{uf}}\setminus I_{\mathrm{uf}}^{(i)}\).
    Notice that the original frozen variables remain invertible.
    By Proposition~\ref{prop:frozen-partial-inclusion},
    \(\overline{\mathcal U^{(i)}}\) is a subalgebra of \(\mathcal U\).

    Throughout the main construction, we assume that \(\mathcal U\)
    admits an \(\mathcal M^\circ\)-pointed basis \(\mathcal B\), i.e.,
    a basis parametrized by the tropical points in the sense of
    Definition~\ref{parametrized_basis}. Examples include the
    common triangular basis and the quantum theta basis, whenever available.
    For each \(i=1,2\), the freezing construction gives a \(\mathbb K\)-basis \(\mathcal B^{(i)}\) of \(\mathcal U^{(i)}\). Moreover, by Proposition~\ref{prop:intesection_basis}, the subset
    \[
    \overline{\mathcal B^{(i)}}
    :=\mathcal B^{(i)}\cap\overline{\mathcal U^{(i)}}
    \]
    forms a \(\mathbb K\)-basis of \(\overline{\mathcal U^{(i)}}\).

    For a vertex \(j\) and cluster variable \(X_j\), let \(\nu_j\) denote the order of vanishing at \(X_j=0\); see Definition~\ref{def:valuation}.
    Let \(\overline{\mathcal B^{(i),0}}\) consist of the elements of
    \(\overline{\mathcal B^{(i)}}\) with zero valuation at every newly frozen
    vertex of \(t^{(i)}\). For \(b_i\in\overline{\mathcal B^{(i),0}}\),
    \(i=1,2\), the \emph{standard monomials} are the products
    \[
    [X^m*b_2*b_1]^t,
    \qquad m\in\mathbb Z^{I_{\mathrm f}},
    \qquad \operatorname{pr}_{I_{\mathrm f}}\deg^t b_i=0
    \quad (i=1,2).
    \]
    Write \(\mathcal M_{\mathcal B}\) for their set.
    For \(b_i\in\overline{\mathcal B^{(i),0}}\) of arbitrary original
    frozen degrees, we call \([b_2*b_1]^t\) a (normalized) \emph{ordered block product}.
    We denote the set of all such products by
    \(\widetilde{\mathcal M}_{\mathcal B}\).
    Here \([\cdot]^t\) denotes degree normalization: it removes the overall
    \(v\)-power so that the leading Laurent monomial has coefficient \(1\);
    see Definition~\ref{deg_norma}.

    \begin{rem}
        {The chosen factors have zero valuation at every newly frozen vertex. 
        In the quantum case, the zero-valuation conditions ensure that
        the degree-normalized product \([b_2*b_1]^t\) has codegree coefficient
        \(1\). Without these conditions, an additional power of \(v\) may
        remain in that coefficient; see
        Proposition~\ref{prop:standard_monomial_bipointed} and
        Remark~\ref{rem:essential_condition}.}
    \end{rem}

    We have the lattice of Laurent degrees
    \(M^\circ(t)=\mathbb Z^I\) with the natural basis
    \((f_i)_{i\in I}\). Consider the dominance order $\prec_t$ on Laurent degrees; see Definition~\ref{domin}. Following \cite{qin2020analog}, we use the term \emph{bipointed} for an element whose Laurent expansion has,
    with respect to the dominance order \(\prec_t\), both a unique leading monomial
    and a unique trailing monomial, each normalized with coefficient \(1\); see
    Definition~\ref{def:bipointed} for the precise definition.

    Recall that the \(f\)-vector of a classical cluster variable
    records the degree of its \(F\)-polynomial in each
    variable~\cite{FuKeller10,fujiwara2018duality}.
    Support dimension extends this notion to bipointed
    Laurent polynomials~\cite[Section~1.2 and Remark~3.4.7]{qin2019bases}.
    For such a polynomial \(Z\) at a seed \(t\), we denote this vector by
    \(\operatorname{SuppDim}^{t}Z\); see Definition~\ref{dfn:support_dim}.
    In the theorem below, support dimensions are compared coordinatewise:
    \(n'<n\) means \(n'_k\leq n_k\) for every \(k\in I_{\mathrm{uf}}\)
    and \(n'\neq n\).

    For \(g\in M^\circ(t)\), let \(B_g\in\mathcal B\) denote the unique element of degree \(g\).
    
    \begin{thm}[Split basis theorem]
    \label{thm:intro-split-basis}
    For any \(g\in M^\circ(t)\), there exists a unique standard
    monomial \(M_g\) of degree \(g\). Moreover, we have:
    \begin{enumerate}
        \item [(1)] The set \(\mathcal M_{\mathcal B}
    =\{M_g\mid g\in M^\circ(t)\}\)
    is a bipointed \(\mathbb K\)-basis of \(\mathcal U\).

    \item [(2)] \(B_g\) and \(M_g\) have the same support dimension,
    and the expansion of \(B_g\) into \(\mathcal M_{\mathcal B}\)
    takes the form
    \[
        B_g=M_g+
        \sum_{\substack{
            g'\prec_t g\\
            \operatorname{SuppDim}^t(M_{g'})
            <\operatorname{SuppDim}^t(M_g)
        }}
        a_{g,g'}M_{g'},
        \qquad a_{g,g'}\in\mathbb K.
    \]
    \end{enumerate}
    \end{thm}

    \begin{rem}
    The key step in the proof of Theorem~\ref{thm:intro-split-basis} is to show that the standard monomials are compatibly pointed at some particular seeds, i.e., the degrees of these elements are controlled by the tropical mutation rules when the seeds change. Then applying~\cite[Proposition~3.4.8, Lemma~5.1.1(1), and Section~6.2]{qin2019bases} gives the basis
    assertion. We also provide a direct proof which shows that in either change of basis between \(\mathcal M_{\mathcal B}\)
    and \(\mathcal B\), every lower term has strictly smaller support dimension than the leading term. We use this support-dimension control in Theorem~\ref{thm:intro-triangular-basis-control-suppdim}.
    
    Notice that tropical transformations are only piecewise
    linear. In general, the product of two compatibly
    pointed elements might not be compatibly pointed. It turns out that the triangular-extension assumption
    and the zero-valuation conditions allow us to establish
    the desired additivity of the tropical transformation (see Lemma~\ref{lem:blockwise-tropical-additivity}).  
    \end{rem}

    \begin{rem}
        We call this basis the \emph{split basis} associated with \(\mathcal{B}\).
        The term ``split'' refers to the ordered decomposition
        \(I_{\mathrm{uf}}=I_{\mathrm{uf}}^{(1)}\sqcup I_{\mathrm{uf}}^{(2)}\).

       One may also choose an ordered block product of each full degree.
    These choices also give bipointed \(\mathbb K\)-bases. All choices give \(\mathcal M_{\mathcal B}\) precisely when both
    zero-valuation families factor through the original frozen variables
    (Corollary~\ref{cor:full-standard-set-criterion}). In particular, the common triangular basis of \(\mathcal U\), when it
    exists, has this property.
    \end{rem}

    Let \(\mathbf m:=v^{-1}\mathbb Z[v^{-1}]\).
    In a \((\prec_t,\mathbf m)\)-unitriangular expansion,
    the leading coefficient is \(1\) and all non-leading coefficients
    belong to \(\mathbf m\), see Definition~\ref{unitri}.
    
    Assume now that \(\mathcal B=\mathbf L\) is the common triangular basis.  The following theorem shows that the transition from
    \(\mathcal M_{\mathbf L}\) to \(\mathbf L\) and its inverse are both \((\prec_t,\mathbf m)\)-unitriangular. 
    
    \begin{thm}[\(\mathbf m\)-unitriangularity]
    \label{thm:intro-triangular-basis-control-suppdim}
    Assume that \(\mathcal B=\mathbf L\). Then we have:
    
    \begin{enumerate}
        \item[(1)] The split basis \(\mathcal M_{\mathbf L}\) is
        \((\prec_t,\mathbf m)\)-unitriangular to \(\mathbf L\).
    
        \item[(2)] For any \(g\in M^\circ(t)\), consider the expansion
        \[
            L_g=M_g+
            \sum_{\substack{
                g'\prec_t g\\
                \operatorname{SuppDim}^t(M_{g'})
                <\operatorname{SuppDim}^t(M_g)
            }}
            c_{g'}M_{g'}.
        \]
        Then \(c_{g'}\in\mathbf m\) for all \(g'\) appearing in the sum.
    \end{enumerate}
    \end{thm}

    \begin{rem}
        This is Theorem~\ref{thm:triangular-basis-control-suppdim}. To prove the  \(\mathbf m\)-unitriangularity, we use the \emph{injective pointed set}
        \(\mathbf I^t=\{\mathbf I_g^t\mid g\in M^\circ(t)\}\) (see Section~\ref{subsection:triangular_basis}). Blockwise substitution
        (Lemma~\ref{lem:blockwise-substitution-split-standard}) guarantees that \(\mathcal M_{\mathbf L}\) is
        \((\prec_t,\mathbf m)\)-unitriangular
         to \(\mathbf I^t\). The zero-valuation
        conditions control the quantum normalization in this step. \cite{qin2017triangular} already proved that \(\mathbf I^t\) is
        \((\prec_t,\mathbf m)\)-unitriangular
         to \(\mathbf L\). Composing these results forces the coefficients to lie in \(\mathbf{m}\).

         Notice that the expansion in the above theorem, together with bar invariance, uniquely characterizes each \(L_g\); this is the Kazhdan--Lusztig-type
        characterization in Corollary~\ref{cor:KL-characterization-from-split}.
    \end{rem}

    In~\cite{qin2019compare,qin2020dual}, the first author proved that for any acyclic seed, the common triangular bases coincide with the triangular bases introduced by Berenstein--Zelevinsky~\cite{BerensteinZelevinsky2012}, which were constructed in a very different way. The proof is by induction on the rank, comparing the injective
    pointed sets before and after freezing a source. Here we give a new
    proof  based on our split-basis construction: Fix an acyclic ordering of the unfrozen vertices.
    Notice that adjoining the next vertex to an initial interval
    gives a triangular extension.
    We then proceed by induction on the length of the initial interval,
    with the help of Theorem~\ref{thm:intro-triangular-basis-control-suppdim} to obtain the desired coincidence of these two bases.

    \begin{thm}\cite[Corollary~9.5.3]{qin2020dual}
    \label{thm:BZ-common-triangular-coincidence}
    Let \(t\) be a quantum seed whose principal part \(B(t)\) is acyclic. Then the Berenstein--Zelevinsky triangular basis
    coincides with the common triangular
    basis \(\mathbf L\) of \(\mathcal U(t)\).
    \end{thm}

    \subsection{The class \(\mathcal P\) and Lie-theoretic examples}
    \label{subsec:lie-theoretic-examples}

    The class \(\mathcal P\) was introduced by Kontsevich and Soibelman in \cite[Section~8.4]{KontsevichSoibelman08}. It is the
    smallest class of quivers containing the one-vertex quiver and closed
    under mutation and triangular extensions. Thus every quiver in
    \(\mathcal P\) with at least two vertices is mutation equivalent to a
    triangular extension of two smaller quivers in \(\mathcal P\).
    
    Let \(t\) be a quantum seed whose principal part is a triangular extension. Assume that \(t\) satisfies the full-rank condition and
    is injective-reachable. Then Theorem~\ref{thm:intro-split-basis}
    associates a split basis to each \(\mathcal M^{\circ}\)-pointed basis
    of \(\mathcal U(t)\).

    Let \(\mathcal P'\) denote the smallest class of quivers containing
    the one-vertex quiver and closed under mutation and one-point triangular
    extensions, that is, adjoining a new vertex as a source or a sink
    \cite[Remark~4.21]{LadkaniPunctured}. Many standard Lie-theoretic seeds belong to \(\mathcal P'\). Cao proves
    that the skew-symmetrizable exchange matrices arising from
    Shen--Weng's string diagrams belong to the corresponding matrix
    class \(\mathcal P'\)
    \cite[Theorem~1.1]{cao2022exchange}.
    This includes, for example, unipotent
    cells, double Bruhat cells, and double Bott--Samelson cells. In the
    skew-symmetric case, their principal quivers therefore belong to
    \(\mathcal P'\subseteq\mathcal P\). %
     Braid varieties provide a further family of examples.
    Casals--Gorsky--Gorsky--Le--Shen--Simental prove that the principal
    quivers of their weave seeds belong to \(\mathcal P'\)
    \cite[Proposition~7.14]{casals2022cluster}. 

    The first author's work~\cite{qin2023analogs} shows that almost all the known quantum cluster algebras from Lie theory possess common triangular bases. While the authors were preparing this work, \cite{fei2026common} claimed that the common triangular bases exist for all injective-reachable quantum upper cluster algebras.

    \subsection{Contents}

    In Section~\ref{section_basic_clusters}, we review basic notions and results for quantum cluster algebras. 
    
    In Section~\ref{section_degrees}, we introduce dominance orders, pointedness, bidegrees, support dimension, injective-reachability, and tropical transformations. 
    
    In Section~\ref{sec_partial}, we develop the valuation and freezing results for partial compactifications and recall triangular bases. 
    
    In Section~\ref{section_main_results}, we construct split bases from bases parametrized by tropical points and prove the stronger unitriangular comparison for the common triangular basis. We then compare the common triangular basis with the Berenstein--Zelevinsky basis in the acyclic skew-symmetrizable case.
    
    Appendix~\ref{app:worked-example-details} records the supplementary constructions and calculations for Examples~\ref{ex_A2}, \ref{subsec:worked-gr27}, and~\ref{ex:gr27-blockwise-substitution}.

    \subsection{Conventions}
    Throughout this paper, we fix the base ring \( \mathbb{K} \) to be \( \mathbb{Z} \) for classical (upper) cluster algebras and \( \mathbb{Z}[v^{\pm 1}] \) for the quantum case.

    We use an indeterminate \(q\) for the quantum parameter and write
    \(v=q^{1/2}\).

    We use $\cdot$ for commutative multiplication in Laurent expansions
    and $*$ for the $v$-twisted product in quantum cluster algebras.
    Powers of quantum cluster variables and basis elements, such as
    $S_i^r$ and $I_i^r$, always mean twisted powers; we occasionally write
    $Z^{*r}$ to emphasize this convention. The symbols $X^g$ and $Y^n$
    denote Laurent monomials; in the quantum case, they correspond to normalized twisted products as explained below.
    In a Laurent expansion $X^g(\sum_n c_nY^n)$, the juxtaposition
    outside the parentheses denotes the commutative product.

    Given any skew-symmetric integer matrix \( (b_{ij}) \), we associate to it a unique quiver \( \widetilde{Q} \), whose vertex set is \( I \) and which contains  {neither loops nor }oriented 2-cycles. The quiver is defined by the rule that \( b_{ij} = \#\{\text{arrows from } i \text{ to } j\} - \#\{\text{arrows from } j \text{ to } i\} \).

    {We associate to the seed \(t\) the rank-\(\lvert I\rvert\) lattice
    \(M^{\circ}(t)=\mathbb Z^I\), with unit vectors \(f_i\), \(i\in I\).
    We also let \(N(t)\) be the rank-\(\lvert I\rvert\) lattice with
    \(\mathbb Z\)-basis \(\{e_i(t)\mid i\in I\}\), and let
    \(N_{\mathrm{uf}}(t)\) be the sublattice generated by
    \(\{e_k(t)\mid k\in I_{\mathrm{uf}}\}\). Finally, set
    \(N_{\mathrm{uf}}^{\geq0}(t)=\mathbb N^{I_{\mathrm{uf}}}\) and
    \(N_{\mathrm{uf}}^{>0}(t)=\mathbb N^{I_{\mathrm{uf}}}\setminus\{0\}\).}

    {In expressions such as
    \(Z=X^g(1+\sum_{n>0}c_nY^n)\), the notation \(n>0\) means
    \(n\in\mathbb N^{I_{\mathrm{uf}}}\setminus\{0\}\). Coordinatewise
    inequalities between exponent vectors are written explicitly, for example
    as \(n'\leq n\).}

    All vectors are column vectors unless otherwise specified, and $(\ )^T$ denotes the matrix transpose.

    \section*{Declaration on the use of AI}
A preliminary version of this paper was completed by the authors in early 2026. Its main results were presented by the second author at ICRA 2026 in July of that year.

AI was subsequently used as an auxiliary tool for manuscript review and expository improvements. In addition, an argument suggested by AI was used in revising the proof of Lemma \ref{lem:blockwise-substitution-split-standard}.

The authors take full responsibility for the content of the paper.

    \section{Quantum cluster algebras}\label{section_basic_clusters}

    \subsection{Background on cluster algebras}
    \begin{dfn}[(Classical) seed]
        Let \(I\) be a finite set of vertices with a decomposition
        \(I=I_{\mathrm{uf}}\sqcup I_{\mathrm f}\) into unfrozen and frozen vertices.
        A \emph{classical seed} \(t\) consists of an integer matrix
        \(\widetilde B=(b_{ij})_{i\in I,j\in I_{\mathrm{uf}}}\) and a tuple
        \((X_i)_{i\in I}\) of algebraically independent variables. We call
        \(\widetilde B\) the B-matrix of \(t\). Its principal part is
        the \(I_{\mathrm{uf}}\times I_{\mathrm{uf}}\) submatrix
        \(B=(b_{ij})_{i,j\in I_{\mathrm{uf}}}\).

        We assume that \(B\) is skew-symmetrizable: there exist positive integers
        \(d_i\), \(i\in I_{\mathrm{uf}}\), such that, for
        \(D=\operatorname{diag}(d_i)_{i\in I_{\mathrm{uf}}}\), the matrix  {\(DB\) }is
        skew-symmetric; equivalently,  {\(d_i b_{ij}=-d_j b_{ji}\) }for all
        \(i,j\in I_{\mathrm{uf}}\).
    \end{dfn}

    {\color{black}Throughout the paper, we impose the following assumption unless otherwise specified.}
    \begin{asm}[Full rank assumption]\label{asm:full-rank}
        We assume that \(\widetilde B(t)\) is of full rank.
    \end{asm}

    \begin{dfn}[Cluster and cluster variables]
        Let \(t=(\widetilde B,(X_i)_{i\in I})\) be a classical seed. The elements
        \(X_i\), \(i\in I\), are called the cluster variables of \(t\), and the set
        \(\{X_i\mid i\in I\}\) is called the cluster of \(t\). The variables
        \(X_i\) with \(i\in I_{\mathrm{uf}}\) are called unfrozen cluster variables,
        whereas those with \(i\in I_{\mathrm f}\) are called frozen variables.
    \end{dfn}

    \begin{rem}
        {Our convention for seeds follows Fomin--Zelevinsky.} In~\cite[Lemma 2.1.2]{qin2019bases}, the first author showed that our seed can be extended to a pair $\left( \left(b_{ij}\right)_{i,j\in I}, (X_i)_{i\in I} \right)$ by choosing an appropriate matrix extension. {Whenever such an extension is used below, \((b_{ij})_{i,j\in I}\) denotes the chosen square matrix, whereas \(\widetilde B\) continues to denote its \(I\times I_{\mathrm{uf}}\) submatrix.
        }

        {\color{black}For the lattice $M^\circ(t)$ fixed in the conventions, identify the group ring
        $\mathbb K[M^\circ(t)]=\bigoplus_{g\in M^\circ(t)}\mathbb K X^g$
        with the Laurent polynomial ring
        $\mathcal{LP}(t)=\mathbb K[X_i^{\pm1}\mid i\in I]$ via $X^{f_i}=X_i$.
        Denote its field of fractions by $\mathcal F(t)$.}
    \end{rem}

    \begin{dfn}[Cluster monomial]
        The \emph{cluster monomials} of \(t\) are the elements
        \[
            {X(t)^{{\color{black}a}}:=\prod_{i\in I}X_i(t)^{a_i},
            \qquad
            a=(a_i)_{i\in I}\in\mathbb N^I.
            }\]
        The \emph{localized cluster monomials} of \(t\) are the elements
        \[
            {X(t)^{{\color{black}a}}:=\prod_{i\in I}X_i(t)^{a_i},
            \qquad
            a=(a_i)_{i\in I}\in
            \mathbb N^{I_{\mathrm{uf}}}\oplus\mathbb Z^{I_{\mathrm f}}.
            }\]
    \end{dfn}

    {We now pass to the quantum case
    \(\mathbb{K}=\mathbb{Z}[v^{\pm1}]\), where \(v=q^{1/2}\).} Fix a classical seed
    \[
        {t=\bigl((b_{ij}(t))_{i\in I,\ j\in I_{\mathrm{uf}}},
        (X_i(t))_{i\in I}\bigr).
        }\]
    Any skew-symmetric integer matrix \(\Lambda=(\Lambda_{ij})_{i,j\in I}\) defines a skew-symmetric bilinear form on \(\mathbb{Z}^I\) (and hence on \(M^{\circ}(t)\)) by \(\Lambda(m,m') \coloneqq m^{T}\Lambda m'\). By \cite{GekhtmanShapiroVainshtein03,GekhtmanShapiroVainshtein05}, under the full rank assumption, we can choose $\Lambda$ such that it is compatible with $t$ in the following sense: for any $i \in I, k \in I_{\mathrm{uf}}$,
    \[
        {\Lambda\left(f_i, \operatorname{col}_k \widetilde{B}\right)=-\delta_{i k} d'_k,}
    \]
    where \(\operatorname{col}_k\widetilde B
    \) denotes the \(k\)-th column of
    \(\widetilde B\), and the \(d'_k\) are strictly positive integers. We refer to the \(d'_k\) as the corresponding compatibility entries.

    \begin{rem}\label{rem: compatibility condition}
        {The compatibility condition is equivalent to}
        \[
            {\widetilde B^T\Lambda=\begin{bmatrix}D'&0\end{bmatrix},
            \qquad D'=\operatorname{diag}(d_1',\ldots,d_n').}
        \]
        {By~\cite{BerensteinZelevinsky05}, the matrix \(D'\) skew-symmetrizes
        the principal part \(B\); equivalently,}
        \[
            {b_{ij}d_i'=-b_{ji}d_j'
            \qquad(i,j\in I_{\mathrm{uf}}).}
        \]
    \end{rem}

    \begin{dfn}[Quantum torus]\label{twist_product}
    The quantum torus \(\mathcal{T}\) is a free
    \(\mathbb{Z}[v^{\pm1}]\)-module with basis
    \(\{X^g \mid g\in\mathbb{Z}^I\}\), endowed with
    the twisted product \(*\) given by
    \begin{equation}\label{eq:twist}
        X^g * X^h=v^{\Lambda(g,h)}X^{g+h}
    \end{equation}
    for all \(g,h\in\mathbb{Z}^I\).
    \end{dfn}

    {\color{black}By \cite{BerensteinZelevinsky05}, \(\mathcal T\) embeds into its skew field of fractions. In the quantum case, we use \(\mathcal F(t)\) for this skew field.} We define the bar involution \(\overline{(\,)}\) on \(\mathcal{T}\) to be the anti-automorphism of \(\mathcal{T}\) determined by \(\overline{v}=v^{-1}\) and \(\overline{X^g}=X^g\).

    {We say that two elements \(Z_1,Z_2\in\mathcal T\)
    \(q\)-commute if
    \(Z_1*Z_2=q^\alpha Z_2*Z_1\) for some \(\alpha\in\mathbb Z\).}

    \begin{dfn}[Quantum seed]
        A quantum seed is a triple \(t=((X_i),(b_{ij}),\Lambda)\), where \(((X_i),(b_{ij}))\) is a seed and \(\Lambda\) is a bilinear form compatible with \((b_{ij})\).
    \end{dfn}

    \begin{rem}
        For a fixed quantum seed \(t\), the product \(*\) is the algebra multiplication in its quantum torus. We also use the
        auxiliary commutative product \(\cdot\) on Laurent polynomials, defined by \(X^a\cdot X^b=X^{a+b}\), to write Laurent expansions.
        
        In~\cite[Definition~4.1]{BerensteinZelevinsky05}, the based quantum
        torus is defined directly by its distinguished basis \(\{X^a\}\)
        and the multiplication \(X^aX^b=v^{\Lambda(a,b)}X^{a+b}\).
        Their juxtaposition denotes the multiplication that we write as \(*\).
        Thus the two presentations define the same algebra; our use of
        \(\cdot\) additionally records an auxiliary commutative product
        for Laurent expansions in a fixed seed.

        As in the classical case, the quantum cluster monomials and
        localized quantum cluster monomials are the elements \(X(t)^a\) with,
        respectively, \(a\in\mathbb N^I\) and
        \(a\in\mathbb N^{I_{\mathrm{uf}}}\oplus\mathbb Z^{I_{\mathrm f}}\).
        
    \end{rem}

    We now recall the mutation procedure that defines cluster algebras recursively. For \(a\in\mathbb{Z}\), set \([a]_+ := \max\{a,0\}\). For a vector \(a=(a_i)\in\mathbb{Z}^n\), define \([a]_+ := ([a_i]_+)\) and \([a]_- := ([-a_i]_+)\).

    {Let \(t\) be a seed and \(k\in I_{\mathrm{uf}}\). Mutation in
    direction \(k\) produces a new seed \(t'=\mu_k t\), with cluster
    variables \(X_i'\) and exchange matrix \((b_{ij}')\), defined by}
    \begin{equation}
        b_{i j}^{\prime}=
        \begin{cases}
            -b_{i j}    & i=k \text { or } j=k \\ %
            b_{i j}+b_{i k}\left[b_{k j}\right]_{+}+\left[-b_{i k}\right]_{+} b_{k j} & \text { otherwise }
        \end{cases}{.}
        \label{muta_rule}
    \end{equation}

    {The mutated cluster variables are the following elements of the skew field
    \(\mathcal F(t)\):}
    \begin{equation}
        {X_i^{\prime}= \begin{cases}
            X_i & i \neq k \\ %
            X^{-f_k+\sum_{j\in I}\left[-b_{j k}\right]_{+}f_j} + X^{-f_k+\sum_{j\in I}\left[b_{j k}\right]_{+}f_j} & i=k %
        \end{cases}{.}
        \label{muta_rule2}
        }\end{equation}

    {Equation~\eqref{muta_rule2} is usually called the exchange relation.
    Correspondingly, we identify the two skew fields
    $\mathcal{F}(t^{\prime})$ and $\mathcal{F}(t)$ via the isomorphism
    $\mu_k^*\colon\mathcal{F}(t^{\prime})\xrightarrow{\sim}\mathcal{F}(t)$,
    where $\mu_k^*(X_i^{\prime})$ is the Laurent polynomial defined in
    \eqref{muta_rule2}.}

    If \( t \) is a quantum seed, we can construct a new quantum seed \( t' = ((X'_i), (b'_{ij}), \Lambda\left(t^{\prime}\right)) = \mu_k t \) by mutation in the direction \( k \). {\color{black}The exchange matrix and cluster variables are given by Equations~\eqref{muta_rule} and~\eqref{muta_rule2}, respectively.} The skew-symmetric matrix \( \Lambda\left(t^{\prime}\right) \) is defined as follows:
    \begin{equation}
        {\begin{aligned}
            \Lambda(t')_{ij}&=\Lambda(t)_{ij} &&(i,j\ne k),\\
            \Lambda(t')_{ik}&=\Lambda(t)\left(f_i,-f_k+
            \sum_{j\in I}[-b_{jk}]_+f_j\right) &&(i\ne k),\\
            \Lambda(t')_{ki}&=-\Lambda(t')_{ik} &&(i\ne k),\\
            \Lambda(t')_{kk}&=0.&
        \end{aligned}
        }\end{equation}

    \begin{prop}[{\color{black}\cite{fomin2002cluster,BerensteinZelevinsky05}}]
        Mutation is an involution, i.e., $\mu_k(\mu_kt) = t$.
    \end{prop}

    {A \emph{mutation sequence} for a seed \(t\) is a finite word
    \(\mathbf k=(k_1,\ldots,k_m)\in I_{\mathrm{uf}}^m\), with
    \(m\in\mathbb N\). It encodes successive mutations in the directions
    \(k_1,\ldots,k_m\), with \(\mu_{k_1}\) applied first. We write
    \(\overleftarrow\mu=\mu_{k_m}\cdots\mu_{k_1}\); the empty word
    encodes the identity.}

    Fix an initial seed $t_0$, and let $\Delta^+$ denote the corresponding set of all seeds obtained from \(t_0\) by iterated mutation.

    \begin{dfn}[Cluster algebra]
        The (partially) compactified cluster algebra \(\bClAlg\) is the \(\mathbb{K}\)-algebra generated by all cluster variables \(X_i(t)\) with \(i\in I\) and \(t\in\Delta^{+}\); equivalently, \(\bClAlg=\mathbb{K}\bigl[X_i(t)\mid i\in I,\ t\in\Delta^{+}\bigr]\). We define the localized cluster algebra as $\mathcal{A} = \bClAlg[X_f^{-1}]_{f\in I_f}$.
    \end{dfn}

    Identify the {skew fields} $\mathcal{F}(t)$ using the maps \(\mu_k^*\) above for $t$ \(\in\) \(\Delta^+\){.} The upper cluster algebra is defined as follows:

    \begin{dfn}[(Localized) upper cluster algebra]
        The localized upper cluster algebra is defined as
        \[
            \mathcal{U}:=\bigcap_{t \in \Delta^{+}} \mathbb{K}\left[M^{\circ}(t)\right] = \bigcap_{t \in \Delta^{+}} \mathcal{LP}(t).
        \]
    \end{dfn}

    We also have the partially compactified version of the upper cluster algebra.

    \begin{dfn}[(Partially compactified) upper cluster algebra]\label{def:upper_cluster}
        The partially compactified upper cluster algebra is defined as
        \[
            \overline{\mathcal{U}} := \bigcap_{t \in \Delta^{+}} \overline{\mathcal{LP}}(t) = \bigcap_{t \in \Delta^{+}} \mathbb{K}[X_k^{\pm1}(t)]_{k\in I_\mathrm{uf} }[X_j]_{j\in I_\mathrm{f}}.
        \]
    \end{dfn}

    \section{Degrees, codegrees, and tropical transformations}\label{section_degrees}
    In this section, we review the dominance order in the sense of~\cite{qin2017triangular} (it also appeared in \cite[Proof of Proposition~4.3]{CILFS15}). {\color{black}We use this order to define degrees, codegrees, and supports of Laurent polynomials and formal Laurent series.}

{\color{black}We use the lattices and their bases fixed in the conventions.}

    \subsection{Dominance orders and pointedness}

    \begin{dfn}[$Y$-variables]
        {Given an initial seed \(t=((X_i),(b_{ij}))\), define its
        \(Y\)-variables and their monomials by
        \(Y_k:=X^{\operatorname{col}_k\widetilde B}\) for
        \(k\in I_{\mathrm{uf}}\) and
        \(Y^n:=X^{\widetilde Bn}\) for
        \(n\in\mathbb N^{I_{\mathrm{uf}}}\).}
    \end{dfn}

    The following theorem describes the Laurent expansions of the cluster monomials.

    \begin{thm}\cite{FominZelevinsky07, DerksenWeymanZelevinsky09, Tran09, gross2018canonical}\label{th_exp}
        {For every seed \(t'\in\Delta^+\) and every \(m\in\mathbb N^I\),
        the (quantum) cluster monomial \(X(t')^m\) has a Laurent expansion in
        \(\mathbb K[M^\circ(t)]\) of the form}
        \begin{equation}\label{cluster_expan}
            X(t')^m = X^{g} \cdot\left(\sum_{n \in \mathbb{N}^{I_{\mathrm{uf}}}} c_n Y^n\right)
        \end{equation}
        for some $c_n \in \mathbb{K}$ and $g \in M^{\circ}(t)$. Moreover, $c_0=1$.
    \end{thm}

    \begin{dfn}[(Extended) $g$-vector and $F$-polynomial]
        In the Laurent expansion \eqref{cluster_expan} of $X(t')^m$, $m\in \NN^I$, the vector $g$ is called its extended $g$-vector, and the polynomial $F = \sum_{n \in \mathbb{N}^{I_{\mathrm{uf}}}} c_n Y^n$ in the {$Y$-variables} is called its $F$-polynomial.

        {Let
        \(\operatorname{pr}_{I_{\mathrm{uf}}}\colon
        \mathbb Z^I\to\mathbb Z^{I_{\mathrm{uf}}}\)
        denote the natural projection. Then
        \(\operatorname{pr}_{I_{\mathrm{uf}}}g\) is called the principal
        \(g\)-vector.}
    \end{dfn}

    Under the full rank assumption ({Assumption~\ref{asm:full-rank}}), we have the following partial order.

    \begin{dfn}[Dominance order {\cite{qin2017triangular}, \cite[Proof of Proposition~4.3]{CILFS15}}]\label{domin}
        {For \(g,g'\in M^\circ(t)\), we write \(g'\preceq_t g\), and say
        that \(g'\) is dominated by \(g\), if
        \[
            g'=g+\widetilde Bn
            \qquad\text{for some }n\in\mathbb N^{I_{\mathrm{uf}}}.
        \]
        If, in addition, \(g'\neq g\), we write \(g'\prec_t g\).}
    \end{dfn}

    \begin{lem}\cite[Lemma~3.1.2]{qin2017triangular} \label{lem:finite_domin}
        {For any $g_1 \prec_t g_2$, there are only finitely many $g^\prime$
        such that $g_1 \prec_t g^\prime \prec_t g_2$.}
    \end{lem}

    {\color{black}For computations with formal Laurent series, we use the following completion of \(\mathcal{LP}(t)\).}

    {The Laurent polynomial algebra \(\mathcal{LP}(t)\) contains the
    quantum monoid algebra}
    \[
        {\mathbb K[N_{\mathrm{uf}}^{\geq0}(t)]
        :=\mathbb K[Y_k(t)]_{k\in I_{\mathrm{uf}}}.}
    \]
    {{\color{black}All products here use \(*\). The corresponding algebra of formal power series is}}
    \[
        {\mathbb K[[Y(t)]]
        :=
        \left\{
        \sum_{n\in N_{\mathrm{uf}}^{\geq0}(t)}c_nY(t)^n
        \ \middle|\ c_n\in\mathbb K
        \right\}.}
    \]
    {We then define the formal completion of \(\mathcal{LP}(t)\) by}
    \[
        {\widehat{\mathcal{LP}}(t)
        :=
        \left\{
        \sum_{a=1}^{r}X(t)^{g_a}*F_a
        \ \middle|\
        r\in\mathbb N,\quad g_a\in M^\circ(t),\quad
        F_a\in\mathbb K[[Y(t)]]
        \right\}.}
    \]
    {Equivalently, these are the formal Laurent series whose support is
    contained in a finite union of sets
    \(g_a+\widetilde B(t)N_{\mathrm{uf}}^{\geq0}(t)\). The twisted product
    extends coefficientwise to this completion. Indeed, the full-rank
    assumption makes \(n\mapsto\widetilde B(t)n\) injective, and each fixed
    coefficient in a product receives only finitely many contributions.}

    {\color{black}Elements of $\widehat{\mathcal{L P}(t)}$ are called functions or formal Laurent series.} By a formal sum, we mean a possibly infinite sum.

    \begin{dfn}[Degree, Pointed {\cite[Definitions~3.1.3--3.1.4]{qin2017triangular}}]
        {Let
        \(Z=\sum_{g\in M^\circ(t)}c_gX(t)^g\in\mathcal{LP}(t)\).
        If the Laurent degrees of the monomials occurring in \(Z\) with
        nonzero coefficients have a unique \(\preceq_t\)-maximal element
        \(g_0\), we say that \(Z\) has degree \(g_0\) with respect to \(t\),
        and write \(\deg^t Z=g_0\). Thus \(Z\) has a unique leading term
        in the sense of~\cite{qin2017triangular}. Equivalently,
        \(c_{g_0}\neq0\) and \(g\preceq_t g_0\) for every
        \(g\in M^\circ(t)\) such that \(c_g\neq0\).
        We use this coefficient condition to define the degree of a
        possibly infinite formal sum as well.

        If \(\deg^t Z=g_0\) and \(c_{g_0}=1\), then \(Z\) is pointed at
        \(g_0\). A set is pointed if its elements are pointed at pairwise
        distinct degrees.}
    \end{dfn}

    {For a subset \(\Gamma\subseteq M^\circ(t)\), a
    \(\Gamma\)-pointed set means a family
    \(S=\{S_g\mid g\in\Gamma\}\) such that \(S_g\) is pointed at \(g\) for
    every \(g\in\Gamma\). Thus an \(M^\circ(t)\)-pointed set contains exactly
    one element pointed at each degree in \(M^\circ(t)\).}

    \begin{rem}
        Note that the definition of the dominance order on $M^\circ(t)$ given above implies the following: $\deg^t X(t)^g Y(t)^n \preceq_t \deg^t X(t)^g$ for all $n \in \mathbb{N}^{I_\textup{uf}}$.
    \end{rem}

    \begin{dfn}[Degree normalization {\cite[Definition~3.4]{qin2020analog}}]\label{deg_norma}
        {Let \(\mathcal F(\mathbb K)\) be the fraction field of \(\mathbb K\).
        Suppose that
        \(Z=\sum_{h\in M^\circ(t)}c_hX(t)^h\) has degree \(g\). Its degree
        normalization in
        \(\widehat{\mathcal{LP}(t)}\otimes_{\mathbb K}\mathcal F(\mathbb K)\)
        is
        \[
            [Z]^t:=c_g^{-1}Z.
        \]}
    \end{dfn}
    In particular, if \(Z=v^\alpha X^g\cdot(1+\sum_{n>0}c_nY^n)\), then \([Z]^t=v^{-\alpha}Z\).

    We write \([Z]\) for \([Z]^t\) when the seed is clear.

    \begin{dfn}[Codegree, Copointed {\cite[Definition~3.2.2]{qin2019bases}}]
        {Let
        \(Z=\sum_{g\in M^\circ(t)}c_gX(t)^g\in\mathcal{LP}(t)\).
        If the Laurent degrees of the monomials occurring in \(Z\) with
        nonzero coefficients have a unique \(\preceq_t\)-minimal element
        \(h\), we say that \(Z\) has codegree \(h\) with respect to \(t\),
        and write \(\operatorname{codeg}^t Z=h\). Equivalently,
        \(c_h\neq0\) and \(h\preceq_t g\) for every
        \(g\in M^\circ(t)\) such that \(c_g\neq0\).
        We use this coefficient condition to define the codegree of a
        possibly infinite formal sum as well.}

        {If \(\operatorname{codeg}^t Z=h\) and \(c_h=1\), then \(Z\) is
        said to be copointed at \(h\). A set is copointed if its elements are
        copointed at pairwise distinct codegrees.}
    \end{dfn}

    \begin{dfn}[{Codegree normalization {\cite[Definition~3.4]{qin2020analog}}}]
        \label{dfn:codegree-normalization}
        {If \(Z=\sum_a c_aX(t)^a\) has codegree \(h\), its
        \emph{codegree normalization} is
        \[
            \{Z\}^t:=c_h^{-1}Z,
        \]
        with coefficients extended to \(\mathcal F(\mathbb K)\) when necessary.
        Thus \(\{Z\}^t\) is copointed at \(h\). Recall that \([Z]^t\) denotes the
        degree normalization. The two normalizations could be different.
        In particular, if \(Z\) is copointed at \(h\), then
        \[
            \{Z*X(t)^d\}^t=v^{-\Lambda(h,d)}Z*X(t)^d.
        \]}
    \end{dfn}

    \begin{dfn}[Bidegree, Bipointed {\cite[Definition~3.2.3]{qin2019bases}}]\label{def:bipointed}
        {Let \(Z=\sum_{a\in M^\circ(t)}c_aX(t)^a\) be a formal sum. If
        \(\deg^t Z=g\) and \(\operatorname{codeg}^t Z=h\), then \(Z\) has
        bidegree \((h,g)\), written
        \(\operatorname{bideg}^t Z=(h,g)\). If \(Z\) is pointed at \(g\)
        and copointed at \(h\), then it is bipointed at \((h,g)\).

        A set is bipointed if its elements are bipointed at pairwise distinct
        bidegrees.}
    \end{dfn}

    \begin{rem}
        {As explained in~\cite[Remark~4.7]{qin2021cluster}, the definitions of
        pointedness, degree, and dominance order are inspired by representation
        theory, particularly by monoidal categorifications of cluster algebras.}
    \end{rem}

    From now on, we omit the superscript $t$ in $\operatorname{deg}^t Z$, $\operatorname{codeg}^t Z$, and $\operatorname{bideg}^t Z$ whenever the seed $t$ is clear from the context. %
        \begin{lem}\cite[Lemma~3.2.4]{qin2019bases}
        {Let \(Z=\sum_{a\in M^\circ(t)}c_aX(t)^a\) be a formal sum with
        bidegree \((h,g)\). Then:}
        \begin{enumerate}
            \item $h \preceq_t g$.
            \item $Z$ is a Laurent polynomial.
            \item $Z$ is a Laurent monomial if and only if $h = g$.
        \end{enumerate}
    \end{lem}

    \begin{eg}[$A_2$ with coefficients]\label{ex_A2}
        Take $I = \{1,2,3\}$, $I_{\text{uf}} = \{1,2\}$, and $I_{\mathrm{f}} = \{3\}$. Consider the initial quantum seed $t_0$ with exchange matrix
        \[
            \widetilde{B}:=
            \begin{pmatrix}
                0 & -1  \\
                1 & 0  \\
                -1 & 1
            \end{pmatrix}
        \]
        {and the skew-symmetric matrix}
        \[
            \Lambda(t_0) := \Lambda :=
            \begin{pmatrix}
                0 & -1 & 0 \\
                1 & 0 & 0 \\
                0 & 0 & 0
            \end{pmatrix}.
        \]
        A direct computation shows that
        \[
            \widetilde B^{\,T}\Lambda
            =
            \begin{pmatrix}
                0&1&-1\\
                -1&0&1
            \end{pmatrix}
            \begin{pmatrix}
                0&-1&0\\
                1&0&0\\
                0&0&0
            \end{pmatrix}
            =
            \begin{pmatrix}
                1&0&0\\
                0&1&0
            \end{pmatrix}.
        \]
        So the compatibility condition is satisfied.

        {\color{black}Figure~\ref{fig_A2_coe} shows the quiver of $t_0$ in our convention, with circles for the unfrozen vertices $1,2$ and a square for the frozen vertex $3$.}

        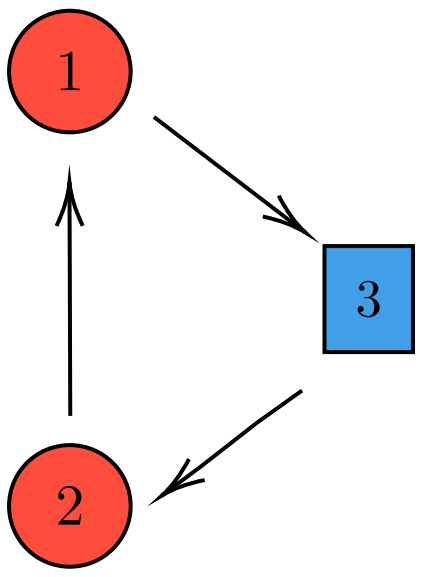
\begin{figure}[htbp]
            \centering
            \tikzset{every picture/.style={line width=0.75pt}} %

            \begin{tikzpicture}[x=0.75pt,y=0.75pt,yscale=-1,xscale=1]

                \draw    (123.2,173.6) -- (123.1,141.6) -- (123.01,117) ;
                \draw [shift={(123,115)}, rotate = 89.78] [color={rgb, 255:red, 0; green, 0; blue, 0 }  ][line width=0.75]    (10.93,-3.29) .. controls (6.95,-1.4) and (3.31,-0.3) .. (0,0) .. controls (3.31,0.3) and (6.95,1.4) .. (10.93,3.29)   ;
                \draw    (181.37,167.24) -- (170.01,175.36) -- (155.98,186.31) -- (147.8,192.4) ;
                \draw [shift={(146.2,193.6)}, rotate = 323.29] [color={rgb, 255:red, 0; green, 0; blue, 0 }  ][line width=0.75]    (10.93,-3.29) .. controls (6.95,-1.4) and (3.31,-0.3) .. (0,0) .. controls (3.31,0.3) and (6.95,1.4) .. (10.93,3.29)   ;
                \draw  [fill={rgb,255:red,65;green,159;blue,232}  ,fill opacity=1 ] (187,131) -- (209.2,131) -- (209.2,157.6) -- (187,157.6) -- cycle ;

                \draw    (144.2,98.6) -- (180.61,126.39) ;
                \draw [shift={(182.2,127.6)}, rotate = 217.35] [color={rgb, 255:red, 0; green, 0; blue, 0 }  ][line width=0.75]    (10.93,-3.29) .. controls (6.95,-1.4) and (3.31,-0.3) .. (0,0) .. controls (3.31,0.3) and (6.95,1.4) .. (10.93,3.29)   ;

                \draw  [color=black  ,draw opacity=1 ][fill={rgb,255:red,255;green,77;blue,61}  ,fill opacity=1 ]  (123.1, 196.2) circle [x radius= 15.26, y radius= 15.26]   ;
                \draw (123.1,196.2) node  [font=\large]  {$2$};
                \draw  [color=black  ,draw opacity=1 ][fill={rgb,255:red,255;green,77;blue,61}  ,fill opacity=1 ]  (123.1, 87.2) circle [x radius= 15.26, y radius= 15.26]   ;
                \draw (123.1,87.2) node  [font=\large]  {$1$};
                \draw (198.1,144.3) node    {$3$};
            \end{tikzpicture}
            \caption{{The quiver $Q$ associated with the seed $t_0$}}
            \label{fig_A2_coe}
        \end{figure}

        {\color{black}Write $X_i=X_i(t_0)$ for $i=1,2,3$.} Then we have $Y_1 = X^{f_2 - f_3} = X_2\cdot X_3^{-1}$ and $Y_2 = X^{-f_1 + f_3} = X_1^{-1}\cdot X_3$, where $f_i$ denotes the $i$-th unit vector.

        {Put \(X_1'=X_1(\mu_1t_0)\), \(X_2'=X_2(\mu_2t_0)\), and
        \(X_{12}=X_2(\mu_2\mu_1t_0)\), with \(\mu_1\) applied first in the
        last expression. Their Laurent expansions are computed directly
        from the exchange relations.
        We retain the module labels explained in Appendix~\ref{app:a2-details}:}
        \[
            {\begin{aligned}
                &  X_1' := I_1 = S_1 = X^{-f_1 +f_3}+X^{-f_1+f_2} = X^{-f_1 +f_3} \cdot\left(1+Y_1\right),\\
                & X_{12} := I_2 = P_1 =X^{-f_2}+X^{-f_1-f_2 + f_3}+X^{-f_1}=X^{-f_2} \cdot\left(1+Y_2+Y_1 \cdot Y_2\right), \\
                & X_2' := P_2= S_2 = X^{f_1 - f_2}+X^{-f_2 +f_3}=X^{f_1 - f_2} \cdot\left(1+Y_2\right).
            \end{aligned}}
        \]
        Then $X_2', X_{12}, X_1'$ are bipointed at the bidegrees $\left(-f_2+f_3,f_1-f_2\right),\left(-f_1,-f_2\right),\left(-f_1+f_2 ,-f_1+f_3\right)${,} respectively.
        {The mutable parts of the five clusters form the pentagon:}
        \[
            \{X_1,X_2\},\quad
            \{X_2,S_1\},\quad
            \{S_1,P_1\},\quad
            \{P_1,S_2\},\quad
            \{S_2,X_1\}.
        \]

        Note that $X_i*X_j=v^{\Lambda(f_i,f_j)} X_i\cdot X_j$, $X_i*Y_j=v^{-\delta_{ij}}X_i\cdot Y_j$, and $Y_1*Y_2=v^{-1}Y_1\cdot Y_2$. We have the following (quantum) exchange relations.
        \begin{align*}
            X_1*S_1 &= X_3+v^{-1}X_2,
            &
            S_1*X_1 &= X_3+v\,X_2 ,\\
            X_2*S_2 &=v\,X_1+ X_3,
            &
            S_2*X_2 &= v^{-1}X_1+X_3.
        \end{align*}

        We further compute several degree-normalized products in \( \mathcal{L P}(t_0) \).
        \[
            {\begin{aligned}
                & \left[X_2 * X_1\right] = v^{-\Lambda_{2 1}} X_2 * X_1 = X^{f_1+f_2}=X_2\cdot X_1, \\
                & \left[X_2 * S_1\right] = v^{-\Lambda(f_2,-f_1+f_3)} X_2 * S_1 = X^{-f_1+f_2+f_3}(1+Y_1) = X_2 \cdot S_1, \\
                & \left[S_2 * X_1\right] = v^{-\Lambda(f_1-f_2,f_1)} S_2 * X_1 = X^{2f_1-f_2}(1+Y_2)= S_2\cdot X_1, \\
                & \left[S_2 * S_1\right] = v^{-\Lambda(f_1-f_2,-f_1+f_3)}S_2 * S_1 =  X^{-f_2+f_3} (1+v^{-1}Y_1+Y_2+Y_1\cdot Y_2) = X_3\cdot I_2+ v^{-1}\cdot 1{.}
            \end{aligned}}
        \]
        {For the twisted squares, the corresponding expansion is}
        \[
            [S_2^{2}*S_1^{2}]
            =
            X_3^{2}\cdot I_2^{2}
            +\bigl(v^{-1}+v^{-3}\bigr)\,X_3\cdot I_2
            +v^{-4}.
        \]
        {The full Laurent-polynomial calculation is recorded in
        Appendix~\ref{app:a2-squares}.}
        {\color{black}All the displayed normalized products are bipointed.}
    \end{eg}

    \begin{dfn}[Unitriangularity \cite{qin2017triangular}]\label{unitri}

        Let $\{Z_s\}_{s \in \mathbb{N}}$ denote a collection of pointed elements {with pairwise distinct degrees} in $\widehat{\mathcal{L P}}$. A (possibly infinite) decomposition of any pointed element $Z$ in $\widehat{\mathcal{L P}}$ is called $\prec_{t}$-unitriangular if{, after relabeling the leading summand as \(Z_0\),} it takes the form:
        \begin{equation}{\label{un_deco}
            Z=Z_0+\sum_{\operatorname{deg}^t Z_{s'} \prec_{t} \operatorname{deg}^t Z_0} c_{s'} Z_{s'},\qquad c_{s'} \in \mathbb{K}.
            }\end{equation}
        {In the quantum case, where \(\mathbb K=\mathbb Z[v^{\pm1}]\), set
        \(\mathbf m:=v^{-1}\mathbb Z[v^{-1}]\). The decomposition is called
        \((\prec_t,\mathbf m)\)-unitriangular if every lower coefficient belongs
        to \(\mathbf m\). Throughout the paper, statements involving
        \(\mathbf m\)-unitriangularity are understood in this quantum setting.}

        A set of pointed elements is said to be $\prec_{t}$-unitriangular
        (resp. $\left(\prec_{t}, \mathbf{m}\right)$-unitriangular) to $\{Z_s\}$ if all its elements have this property.
    \end{dfn}

    \begin{dfn}[{Codegree unitriangularity {\cite[Definition~3.6]{qin2020analog}}}]
        \label{dfn:codegree-unitriangularity}
        Let \(\{Z_s\}_{s\in \mathbb{N}}\) denote a collection of copointed elements with pairwise
        distinct codegrees. A (possibly infinite) decomposition is \emph{codegree
        \(\succ_t\)-unitriangular} if it has the form
        \[
            Z=Z_0+\sum_{\operatorname{codeg}^t Z_s\succ_t
            \operatorname{codeg}^t Z_0}c_sZ_s,
            \qquad c_s\in\mathbb K.
        \]
        Here \(\succ_t\) is the reverse of \(\prec_t\), so the distinguished
        term has the smallest codegree. 
        The decomposition is called \emph{codegree \((\succ_t,\mathbf m)\)-unitriangular}
        if every \(c_s\) belongs to \(\mathbf m=v^{-1}\mathbb Z[v^{-1}]\).

        A set of copointed elements is said to be codegree
        \(\succ_t\)-unitriangular
        (resp. codegree $\left(\succ_{t}, \mathbf{m}\right)$-unitriangular) to $\{Z_s\}$ if all its elements have this property.
    \end{dfn}

    \begin{eg}\label{ex:A2-cluster-monomial-basis}%
        In Example~\ref{ex_A2}, the corresponding quantum upper cluster algebra $\mathcal{U}$ contains five clusters, and its localized cluster monomials form the following \(\mathbb K\)-basis of $\mathcal{U}$:
        \[
            {S:=
            \Bigl\{
            X_3^k\cdot }[{X_1^m * X_2^n}]{,\space
            X_3^k\cdot }[{X_2^m * S_1^n}]{,\space
            X_3^k\cdot }[{S_1^m * I_2^n}]{,\space
            X_3^k\cdot }[{I_2^m * S_2^n}]{,\space
            X_3^k\cdot }[{S_2^m * X_1^n}]
            {\Bigm|\ %
            k\in\mathbb Z,\ m,n\in\mathbb N
            \Bigr\}.
            }\]
        If we set \(\mathcal{Z}:=\bigl\{[X_2*X_1],\ [X_2*S_1],\ [S_2*X_1],\ [S_2*S_1],\ [S_2^{2}*S_1^{2}] \bigr\}\), then the computation in Example~\ref{ex_A2} shows that \(\mathcal{Z}\) is \((\prec_t,\mathbf m)\)-unitriangular to \(S\).
    \end{eg}

    We present the following useful result of unitriangular expansions which will be used frequently later.

    \begin{lem}\cite[Lemma~3.1.10(i)]{qin2017triangular}\label{untri}
        Let \(S\) be an \(M^\circ(t)\)-pointed set. Then every pointed
        function \(Z\in\widehat{\mathcal{LP}(t)}\) can be expressed uniquely as
        a \(\prec_t\)-unitriangular expansion of elements of \(S\).
    \end{lem}

    \begin{rem}
        For a fixed family of pointed elements with pairwise distinct degrees, a unitriangular expansion, whenever it exists, is unique. Indeed,
        adjoining Laurent monomials at all missing degrees gives an
        \(M^\circ(t)\)-pointed set, so Lemma~\ref{untri} applies.
    \end{rem}

    We will also use the following finite-expansion version.

    \begin{lem}\cite[Lemma~3.1.10(iii)]{qin2017triangular} \label{untri_finite}
        Let $Z$ and the $Z_j$ be pointed formal Laurent series in $\widehat{\mathcal{L P}(t)}${, with the }$Z_j$ having distinct degrees. If
        \[
            {Z = \sum_{0\le j \le r} c_j Z_j,
            \qquad r\in \mathbb{N},\quad c_j\in \mathbb{K},
            }\]
        is a finite decomposition, then it is $\prec_{t}$-unitriangular: after deleting zero-coefficient terms and relabeling the remaining summands, one has \(c_0=1\), \(\deg^t Z_0=\deg^t Z\), and \(\deg^t Z_j\prec_t\deg^t Z_0\) for \(j>0\), as in Equation~\eqref{un_deco}.
    \end{lem}

    \begin{lem}%
    \label{lem:finite-codegree-bound}
        {Let \(Z_1,\ldots,Z_r\in\mathcal{LP}(t)\) be copointed with
        pairwise distinct codegrees \(h_1,\ldots,h_r\), and let
        \(Z=\sum_{j=1}^r c_jZ_j\), where \(c_j\in\mathbb K\).
        Suppose that \(h\in M^\circ(t)\) satisfies \(h\preceq_t a\)
        for every Laurent monomial \(X(t)^a\) occurring in \(Z\) with
        nonzero coefficient. Then \(h\preceq_t h_j\) whenever \(c_j\neq0\).}
    \end{lem}

    \begin{myproof}
        Suppose otherwise. The nonempty finite set
        \(
            \{h_j\mid c_j\neq0,\ h\not\preceq_t h_j\}
        \)
        has a \(\preceq_t\)-minimal element \(h_s\).

        Suppose that \(c_j\neq0\) and \(X(t)^{h_s}\) occurs in \(Z_j\).
        Since \(Z_j\) is copointed at \(h_j\), we have \(h_j\preceq_t h_s\).
        If \(h\preceq_t h_j\), transitivity would give \(h\preceq_t h_s\),
        a contradiction. Thus \(h_j\) belongs to the nonempty finite set as well. Its relation \(h_j\preceq_t h_s\) and the
        minimality of \(h_s\) imply \(h_j=h_s\). Since the codegrees are
        pairwise distinct, \(j=s\).
        Therefore only \(c_sZ_s\) contributes to the coefficient of
        \(X(t)^{h_s}\) in \(Z\). As \(Z_s\) is copointed, this coefficient
        equals \(c_s\neq0\), contrary to the assumption on the Laurent
        monomials of \(Z\).
    \end{myproof}

    {We present the composition property used in~\cite{qin2017triangular};
    see the discussion preceding Lemma~3.1.11 there.}

    \begin{lem}[Composition of unitriangular expansions]\label{lem:unitriangular-composition}
        {Let \(S=\{S_a\mid a\in M^\circ(t)\}\) and
        \(T=\{T_a\mid a\in M^\circ(t)\}\) be \(M^\circ(t)\)-pointed sets
        in \(\widehat{\mathcal{LP}(t)}\).
        Suppose that a pointed element \(Z\) is
        \((\prec_t,\mathbf m)\)-unitriangular to \(S\), and that \(S\) is
        \((\prec_t,\mathbf m)\)-unitriangular to \(T\).
        Then \(Z\) is
        \((\prec_t,\mathbf m)\)-unitriangular to \(T\).
        If, in addition, \(Z\in\operatorname{span}_{\mathbb K}T\),
        this expansion is finite.}
    \end{lem}

    \begin{myproof}
        Set \(g=\deg^t Z\) and suppose we have the expansions
        \[
        Z=\sum_{a\preceq_t g}\alpha_aS_a,\qquad
        S_a=\sum_{b\preceq_t a}\beta_{a,b}T_b,
        \]
        where \(\alpha_g=\beta_{a,a}=1\),
        \(\alpha_a\in\mathbf m\) for \(a\prec_t g\), and
        \(\beta_{a,b}\in\mathbf m\) for \(b\prec_t a\).
        Substituting the second expansion into the first, we obtain
        the coefficient of \(T_b\) in the resulting expansion:
        \[
        \gamma_b=\sum_{b\preceq_t a\preceq_t g}
        \alpha_a\beta_{a,b}.
        \]
        This sum is finite by Lemma~\ref{lem:finite_domin}.
        More generally, a fixed Laurent monomial \(X(t)^h\) can receive
        contributions only from indices satisfying
        \(h\preceq_t b\preceq_t a\preceq_t g\).
        There are only finitely many such pairs \((a,b)\), so substitution
        and regrouping preserve equality coefficientwise.
        We have \(\gamma_g=1\). If \(b\prec_t g\), each summand defining
        \(\gamma_b\) has at least one factor in \(\mathbf m\), and the
        other factor belongs to \(\{1\}\cup\mathbf m\).
        Since \(\mathbf m+\mathbf m\subseteq\mathbf m\) and
        \(\mathbf m\mathbf m\subseteq\mathbf m\), we obtain
        \(\gamma_b\in\mathbf m\).

        Finally, if \(Z\in\operatorname{span}_{\mathbb K}T\), it has a finite
        expansion in \(T\). This expansion is \(\prec_t\)-unitriangular
        by Lemma~\ref{untri_finite}, and hence coincides with the formal
        expansion above by uniqueness in Lemma~\ref{untri}.
    \end{myproof}

    {Unitriangularity is also preserved under inversion, as follows.}

    \begin{lem}[{\cite[Lemma~3.1.11]{qin2017triangular}}]\label{lem:inverse-unitriangular-degree-chain}
        Let $M$ and $L$ be any two $M^\circ(t)$-pointed sets of Laurent polynomials. If $M$ is $\left(\prec_t, \mathbf{m}\right)$-unitriangular to $L$, then $L$ is also $\left(\prec_t, \mathbf{m}\right)$-unitriangular to $M$.
    \end{lem}

    \begin{dfn}[Support \cite{qin2019bases}]\label{dfn:support_dim}
        {For \(n=\sum_k n_ke_k\in N_{\mathrm{uf}}\), define
        \[
            \operatorname{supp}n:=\{k\in I_{\mathrm{uf}}\mid n_k\neq0\}.
        \]
        Let \(Z\in\mathcal{LP}(t)\) have bidegree \((h,g)\). Its support
        dimension, denoted by \(\operatorname{SuppDim}^t Z\), is the unique
        element \(n\in N_{\mathrm{uf}}^{\geq0}(t)\) such that
        \(h=g+\widetilde Bn\). We define the support of \(Z\) by
        \(\operatorname{supp}^t Z:=\operatorname{supp}n\).}
    \end{dfn}

    {Inequalities between support dimensions are always coordinatewise; in
    particular, \(n'<n\) means \(n'\leq n\) and \(n'\neq n\). When the seed
    is clear, we write \(\operatorname{SuppDim}Z\) and omit the superscript
    \(t\).}

    \begin{rem}
        {\color{black}For $Z=X^g\cdot\sum_{n\in\mathbb N^{I_{\mathrm{uf}}}}c_nY^n\in\widehat{\mathcal{LP}(t)}$, with $c_n\in\mathbb K$ and $c_0\neq0$, we can define $\operatorname{supp}Z:=\bigcup_{n:c_n\neq0}\operatorname{supp}n$.} Note that for an element with bidegree \((h,g)\), the relation \(h\preceq_t g\) already implies that its support dimension belongs to \(N_{\mathrm{uf}}^{\geq0}(t)\).
    \end{rem}

    \subsection{Injective-reachability}\label{sec_injec-reach}
    Recall that \(\Delta^+\) is the set of seeds obtained from the
    initial seed by iterated mutations. A mutation sequence
    \(t'=\overleftarrow\mu\,t\) induces an isomorphism
    \(\overleftarrow\mu^*\colon\mathcal F(t')\xrightarrow{\sim}\mathcal F(t)\),
    which we use to identify the two skew fields. Accordingly,
    \(\mathcal{LP}(t')\cap\mathcal{LP}(t)\) denotes the intersection after
    transporting \(\mathcal{LP}(t')\) into \(\mathcal F(t)\) by
    \(\overleftarrow\mu^*\). We therefore identify 
    \(Z\) and its image \(\overleftarrow\mu^*Z\) for simplicity.

    \begin{dfn}[\cite{qin2017triangular}] \label{inje_ass}
        {A seed \(t\) is \emph{injective-reachable} if there exist a mutation
        sequence \(\overleftarrow\mu\), a seed
        \(t'=\overleftarrow\mu\,t\), and a permutation \(\sigma_{\mathrm{inj}}\) of
        \(I_{\mathrm{uf}}\) such that, for every \(k\in I_{\mathrm{uf}}\),
        the cluster variable \(X_{\sigma_{\mathrm{inj}}k}(t')\) has principal \(g\)-vector
        \[
            \operatorname{pr}_{I_{\mathrm{uf}}}
            \deg^t X_{\sigma_{\mathrm{inj}}k}(t')
            =-\operatorname{pr}_{I_{\mathrm{uf}}}f_k,
        \]
        where \(f_k\) is the \(k\)-th unit vector.}
    \end{dfn}

    {If a seed \(t\) is injective-reachable, we denote the seed \(t'\)
    in Definition~\ref{inje_ass} by \(t[1]\), and equivalently denote \(t\)
    by \(t'[-1]\).}

    {{\color{black}An (upper) cluster algebra is called injective-reachable if one, and hence every, seed is injective-reachable; see~\cite{qin2017triangular}.}}

    {We call a mutation sequence \(\overleftarrow\mu\) satisfying
    Definition~\ref{inje_ass} an \emph{injective-reachable sequence} for
    \(t\).}

    \begin{dfn}[{Reddening sequences}]
        \label{dfn:reddening-sequence}
        {Let \(B=B(t)\) be the principal exchange matrix and let
        \(\mathbf k=(k_1,\ldots,k_m)\) be a mutation sequence for \(t\).
        Let \(C_{\mathbf k}\) denote the \(C\)-matrix obtained after applying
        the mutation sequence \(\mathbf k\), so that}
        \[
            {
            \mu_{k_m}\cdots\mu_{k_1}
            \begin{pmatrix}B\\ \mathrm{Id}\end{pmatrix}
            =
            \begin{pmatrix}B_{\mathbf k}\\ C_{\mathbf k}\end{pmatrix},
            \qquad
            C_{\mathbf k}=(c_j)_{j\in I_{\mathrm{uf}}}.
            }
        \]
        {The columns \(c_j\) of \(C_{\mathbf k}\) are the corresponding \(c\)-vectors.
        A \(c\)-vector \(c_j\) is called \emph{green} if
        \(c_j\in\mathbb N^{I_{\mathrm{uf}}}\), and \emph{red} if
        \(c_j\in-\mathbb N^{I_{\mathrm{uf}}}\).
        We call \(\mathbf k\) a \emph{reddening sequence} if all columns
        of \(C_{\mathbf k}\) are red, or equivalently, if every entry of
        \(C_{\mathbf k}\) is nonpositive; see
        \cite[Definition~1.0.4]{bruestle2017semiInvariant}. Such a sequence is also
        called a \emph{green-to-red sequence}; see
        \cite[Definition~15]{muller2015existence}.}
    \end{dfn}

    {{\color{black}For a reddening sequence,
    \cite[Lemma~2.2.1 and Definition~2.2.2]{bruestle2017semiInvariant}
    give a unique permutation} \(\rho\) such that}
    \[
        {C_{\mathbf k}=-P_\rho,
        \qquad P_\rho e_j=e_{\rho(j)}
        \quad (j\in I_{\mathrm{uf}}).}
    \]
    Here \(P_\rho\) denotes the permutation matrix associated with
    \(\rho\). We call \(\rho\) the \emph{associated reddening permutation}.

    {By \cite[Proposition~2.3.3 and Corollary~2.3.4]{qin2019bases}, if
    \(t'=\overleftarrow\mu\,t\), then \(t'=t[1]\) (up to
    a relabeling of the unfrozen vertices) if and only if
    \(\overleftarrow\mu\) is a reddening sequence starting from \(t\). With
    the preceding column convention, its associated reddening permutation is
    \(\rho=\sigma_{\mathrm{inj}}^{-1}\), rather than
    \(\sigma_{\mathrm{inj}}\) itself. In the skew-symmetric case, the existence
    of a reddening sequence is inherited by every full subquiver; see
    \cite[Theorem~17]{muller2015existence}.}

        \begin{asm}
        {Unless otherwise specified, every seed considered below is assumed to
        be injective-reachable.}
    \end{asm}

    \subsection{Tropical transformations}\label{tropical_rule}

    {Let \(t'=\mu_k t\), where \(k\in I_{\mathrm{uf}}\). The tropical
    transformation is the piecewise-linear map}
    \[
        {\phi_{t',t}\colon M^\circ(t)\longrightarrow M^\circ(t').}
    \]
    {It sends \(g=(g_i)\) to \(g'=(g_i')\), where}
    \[
        g_i' =
        \begin{cases}
            -g_k & \text{if } i = k, \\
            g_i + [b_{ik}]_+ g_k & \text{if } i \neq k \text{ and } g_k \geq 0, \\
            g_i + [-b_{ik}]_+ g_k & \text{if } i \neq k \text{ and } g_k < 0.
        \end{cases}
    \]

    {If \(t'=\overleftarrow\mu\,t\), define \(\phi_{t',t}\) to be the
    composition of the tropical transformations along
    \(\overleftarrow\mu\). By~\cite{gross2013birational}, this map depends
    only on \(t\) and \(t'\).}

    \begin{rem}\label{sign_coh_of_phi}
        Assume that two vectors $\eta^1, \eta^2 \in M^{\circ}(t)$ are sign-coherent at the $k$-th component; that is, {either both $\eta^1_k,\eta^2_k$ are nonnegative or both are nonpositive}. When $t'=\mu_k t$, we observe that the tropical transformation $\phi_{t', t}$ is additive on them: $\phi_{t', t}(\eta^1) + \phi_{t', t}(\eta^2) = \phi_{t', t}(\eta^1 + \eta^2)$.
    \end{rem}

    {\color{black}The following theorem gives the transformation rule for extended \(g\)-vectors of cluster monomials.}

    \begin{thm} \cite{DerksenWeymanZelevinsky09,gross2018canonical}
        \label{tropical_properties}
        If the extended $g$-vector of a cluster monomial with respect to the initial seed $t$ is $g$, then its extended $g$-vector with respect to the mutated seed $t' = \mu_k t$ is given by $\phi_{t',t} g$.
    \end{thm}

    \begin{dfn}[Tropical points \cite{qin2019bases}]\label{dfn:tropical_points}
        {The set of tropical points, denoted by \(\mathcal M^\circ\), is the
        quotient of \(\bigsqcup_{t\in\Delta^+}M^\circ(t)\) by the equivalence
        relation that identifies \(g\in M^\circ(t)\) with
        \(\phi_{t',t}(g)\in M^\circ(t')\).}
    \end{dfn}

    \begin{dfn}[Compatible pointedness and parametrization by tropical points
    {\cite{qin2019bases}}]\label{parametrized_basis}
    Let \(\Sigma\subseteq\Delta^+\) be a nonempty set of seeds,
    and let \(Z\in\bigcap_{s\in\Sigma}\mathcal{LP}(s)\).
    We say that \(Z\) is \emph{compatibly pointed at the seeds in \(\Sigma\)}
    if \(Z\) is pointed in every seed \(s\in\Sigma\) and
    \[
    \deg^{s'} Z=\phi_{s',s}(\deg^s Z)
    \qquad\text{for all }s,s'\in\Sigma.
    \]
    
    Fix \(t\in\Delta^+\) and \(g\in M^\circ(t)\), and let
    \([g]\in\mathcal M^\circ\) denote the tropical point represented by \(g\).
    An element \(Z\in\mathcal U\) is \emph{\([g]\)-pointed}, or
    \emph{parametrized by \([g]\)}, if it is compatibly pointed at all seeds
    in \(\Delta^+\) and \(\deg^t Z=g\).
    
    A collection \(\{Z_{[g]}\mid [g]\in\mathcal M^\circ\}\) is
    \emph{parametrized by tropical points}, or
    \emph{\(\mathcal M^\circ\)-pointed}, if each \(Z_{[g]}\) is
    \([g]\)-pointed.
    \end{dfn}

    The first author also introduced compatible
    copointedness; see \cite[Definition~3.16]{qin2020analog}. This notion
    requires copointedness in the seeds under consideration, with codegrees related by the codegree tropical maps. We use a weaker condition that requires copointedness at pairwise distinct codegrees in every seed
    but imposes no transformation rule on the codegrees. 
    
    \begin{dfn}[Weak compatible copointedness]
        \label{dfn:copointed-tropical-points}
         A collection \(\mathcal S\subseteq\mathcal U\) is said to be
    \emph{weakly compatibly copointed} if, for every seed
    \(t'\in\Delta^+\), its elements are copointed in
    \(\mathcal{LP}(t')\) and their codegrees are pairwise distinct.
    \end{dfn}
    
    \begin{rem}\label{rem:bipint_tropical_argument}
        In \cite[Theorem~1.2.1]{qin2019bases}, the first author classified
        bases parametrized by tropical points in the classical case under the
        full-rank and injective-reachability assumptions; the quantum case is
        also discussed in that paper. Moreover by \cite[Proposition~3.4.8]{qin2019bases}, compatible
        pointedness at \(t\) and \(t[-1]\) is equivalent to bipointedness at
        \(t\) with the correct support dimension. Thus the elements of an
        \(\mathcal M^\circ\)-pointed basis are bipointed. Elements indexed by
        the same tropical point in different such bases have the same degree
        in every seed.
    \end{rem}

    \begin{dfn}[Degree transformation]
        {Following }\cite[Definition~3.3.1]{qin2019bases}{, we }define a linear map
        \(\psi_{t', t} \colon M^{\circ}(t) \to M^{\circ}(t')\) by setting
        \[
            \psi_{t', t} \left( \sum_{i \in I} g_i f_i \right) = \sum_{i \in I} g_i \phi_{t', t}(f_i)
        \]
        for any \((g_i)_{i \in I} \in \mathbb{Z}^I\).
    \end{dfn}

    The following result describes the relation between degrees and codegrees in $t$ and $t[-1]$.

    \begin{prop}\cite[Proposition 3.3.12]{qin2019bases}\label{swap}
        Let $t = \overleftarrow{\mu} t[-1]$ be an injective-reachable seed, and let $Z \in \mathcal{L}\mathcal{P}(t)$ be such that $\overleftarrow{\mu}^* Z \in \mathcal{L}\mathcal{P}(t[-1])$. Then $Z$ is \emph{copointed} in $\mathcal{L}\mathcal{P}(t)$ at codegree $\operatorname{codeg}^t Z = \eta$ if and only if $\overleftarrow{\mu}^* Z$ is \emph{pointed} in $\mathcal{L}\mathcal{P}(t[-1])$ at degree $\operatorname{deg}^{t[-1]}(\overleftarrow{\mu}^* Z) = \psi_{t[-1], t} \, \eta$.
    \end{prop}

    \begin{rem}\label{rem:weak-copointedness}
    We point out that under our full-rank and
    injective-reachability assumptions, every \(\mathcal M^\circ\)-pointed
    basis is weakly compatibly copointed. Indeed,
    fix a seed \(t\). Its basis elements are bipointed, hence copointed, at
    \(t\). If two of them had the same codegree at \(t\),
    Proposition~\ref{swap} would give them the same degree at the inverse
    injective seed \(t[-1]\), contradicting their distinct tropical-point
    degrees there.
    \end{rem}

    \section{Partial compactification, freezing, and triangular bases}\label{sec_partial}

    \subsection{Valuations, optimized seeds, and partial compactification}

    Fix a quantum seed \(t\). We recall the orders of vanishing in \cite{qin2023analogs}.
    These valuations describe partial compactifications and the zero-valuation
    conditions used to define standard monomials later.

    \begin{dfn}[{Order of vanishing {\cite[Section~2.4]{qin2023analogs}}}]
        \label{def:valuation}
        {For a seed \(t\) and \(j\in I\), let \(\nu_j\) be the valuation
        on \(\mathcal F(t)\) induced by the order of vanishing at \(X_j=0\)
        on \(\mathcal{LP}(t)\). Explicitly, every nonzero \(Z\in\mathcal F(t)\) has a reduced form
        \[
            Z=X_j^r*P*Q^{-1},\qquad \nu_j(Z)=r,
        \]
        where \(r\in\mathbb Z\) and \(P,Q\in\mathbb K[X_i]_{i\in I}\)
        are nonzero quantum polynomials not divisible by \(X_j\).
        Since \(X_j\) is normal in the quantum polynomial algebra \(\mathbb K[X_i]_{i\in I}\), left and right
        divisibility are equivalent. For a nonzero Laurent polynomial \(Z= \sum_{a} c_a X^a,\) the valuation is \(\nu_j(Z) = \min_{c_a\ne 0}a_j.\) The exponent \(r\) is uniquely determined. We set \(\nu_j(0)=+\infty\) and say that
        \(Z\) is \emph{regular at \(X_j=0\)} if \(\nu_j(Z)\geq0\).}
    \end{dfn}

    \begin{eg}
        In Example~\ref{ex_A2}, recall the following expressions for the relevant cluster variables: \(S_1=X^{-f_1+f_3}+X^{-f_1+f_2}\), \(S_2=X^{f_1-f_2}+X^{-f_2+f_3}\), and \(I_2=P_1=X^{-f_2}+X^{-f_1-f_2+f_3}+X^{-f_1}\). For \(S_1\), we have {the following reduced expressions with respect to the twisted product}: \(S_1=X_1^{-1}*(X_3+v^{-1}X_2)\){,} which is reduced with respect to \(X_1\), and \(S_1=(vX_2+X_3)*X_1^{-1}\){,}
        which is reduced with respect to both \(X_2\) and \(X_3\). Hence
        \[
            \nu_1(S_1)=-1,\qquad
            \nu_2(S_1)=0,\qquad
            \nu_3(S_1)=0.
        \]

        For \(S_2\), we have \(S_2=X_2^{-1}*(vX_1+X_3)\){,} which is reduced with respect to \(X_2\), and \(S_2=(v^{-1}X_1+X_3)*X_2^{-1}\){,}
        which is reduced with respect to both \(X_1\) and \(X_3\). Hence
        \[
            \nu_1(S_2)=0,\qquad
            \nu_2(S_2)=-1,\qquad
            \nu_3(S_2)=0.
        \]
    \end{eg}

    For a fixed vertex \(j\), the valuation \(\nu_j\) is preserved under
    mutations in vertices different from \(j\). In particular, if \(j\) is
    frozen, then \(j\) is never mutated, and \(\nu_j\) is independent of the
    seed choice under the mutation identifications of the skew fields.

    \begin{lem}\cite[Lemma~2.12]{qin2023analogs}\label{valu_independent}
        Let \( t' = \mu_k t \) for some \( k \in I_\mathrm{uf} \) with \( j \neq k \), and let \( \nu_j \) and \( \nu_j' \) denote the orders of vanishing on \( \mathcal{F}(t) \) and \( \mathcal{F}(t') \), respectively. Then for any \( Z \in \mathcal{F}(t') \), we have \( \nu_j'(Z) = \nu_j(\mu_k^* Z) \).
    \end{lem}

    \begin{dfn}[Optimized seed \cite{gross2018canonical}]
        Let $j \in I_\mathrm{f}$ be a frozen vertex of a seed $t$. We say that $j$ is optimized in $t$ if $b_{jk}(t) \geq 0$, for all $k \in I_\mathrm{uf}$, or equivalently, $\nu_{j}(Y_{k}(t))\geq 0$, for all $k \in I_\mathrm{uf}$.

        We say that $j$ can be optimized if there exists some seed \( t_{j} \in \Delta^{+} \) in which $j$ is optimized.
        {We say that a seed \(t\) can be optimized if each of its frozen
        vertices \(j\) can be optimized, possibly at a seed \(t_j\) depending on
        \(j\).}
        We call such a seed \( t_j \) a $j$-optimized seed, or simply an optimized seed of $j$.
    \end{dfn}

    Similarly, the dual sign condition defines what we call an inverse optimized seed.

    \begin{dfn}[Inverse optimized seed]
        Let $j \in I_\mathrm{f}$ be a frozen vertex of a seed $t$. We say that $j$ is inverse optimized in $t$ if $b_{jk}(t) \leq 0$, for all $k \in I_\mathrm{uf}$, or equivalently, $\nu_{j}(Y_{k}(t))\leq 0$, for all $k \in I_\mathrm{uf}$.
    \end{dfn}

    {\color{black}In the triangular-extension construction, the newly frozen vertices are optimized in one block and inverse optimized in the other. The following identities express the zero-valuation conditions in terms of degrees and codegrees.}

    \begin{lem}\cite[Lemma~2.14]{qin2023analogs}\label{lem:valuation-optimized}
        Let \(i,j\in I_{\mathrm f}\).
        \begin{enumerate}
            \item If \(t_j\) is a \(j\)-optimized seed and
            \(Z\in\mathcal{L P}(t_j)\) is \(t_j\)-pointed with
            \(\deg^{t_j} Z=m\), then
            \[
                {\nu_j(Z)=m_j.}
            \]
            \item If \(t_i\) is an \(i\)-inverse optimized seed and
            \(Z\in\mathcal{L P}(t_i)\) is \(t_i\)-copointed with
            \(\operatorname{codeg}^{t_i} Z=h\), then
            \[
                {\nu_i(Z)=h_i.}
            \]
        \end{enumerate}
    \end{lem}

    \begin{myproof}
    Part (1) is \cite[Lemma~2.14]{qin2023analogs}.
    For (2), every exponent of \(Z\) is of the form
    \(h-\widetilde B(t_i)n\) with \(n\geq0\).
    Since \(b_{ik}(t_i)\leq0\) for all
    \(k\in I_{\mathrm{uf}}\), its \(i\)-th coordinate
    is at least \(h_i\).
    The Laurent monomial \(X(t_i)^h\) occurs in \(Z\).
    Hence \(\nu_i(Z)=h_i\).
    \end{myproof}

    Note that for the quantum algebra of Definition~\ref{def:upper_cluster}, valuation gives
    \[
        \overline{\mathcal U}
        =\bigcap_{t\in\Delta^+}
        \mathbb K[X_k^{\pm1}(t)]_{k\in I_{\mathrm{uf}}}
        [X_j]_{j\in I_{\mathrm f}}
        =\{Z\in\mathcal U\mid
        \nu_j(Z)\geq0\text{ for every }j\in I_{\mathrm f}\},
    \]
    where the intersection is taken in the skew field and all rings
    carry the twisted product \(*\). The following result from~\cite{qin2023analogs} provides a sufficient condition under which the intersection of a basis of \(\mathcal U\) with \(\overline{\mathcal U}\) forms a basis of \(\overline{\mathcal U}\).

    \begin{prop}\cite[Proposition~2.15]{qin2023analogs}\label{prop:compactified_basis}
        Let \( S \) be any \(\mathcal{M}^{\circ}\)-pointed basis of \( \mathcal{U} \). Assume that for each \( j \in I_\mathrm{f} \), there exists a \( j \)-optimized seed \( t_j \). Then the intersection \( S \cap \overline{\mathcal{U}} \) forms a basis of \( \overline{\mathcal{U}} \).
    \end{prop}

    \begin{rem}
        Although the valuation inequalities along frozen vertices give an
        intrinsic characterization of \(\overline{\mathcal U}\), for
        \(\overline{\mathcal A}\) they typically yield only the inclusion
        \[
            \overline{\mathcal A}\subseteq
            \{Z\in\mathcal A\mid
            \nu_j(Z)\geq0\text{ for every }j\in I_{\mathrm f}\},
        \]
        which may be strict in the classical case; see~\cite[Proposition~4.1]{BucherMachacekShapiro19}
        and, for the underlying strictness result and its explicit formulation,
        \cite[Theorem~8 and Corollary~11]{GekhtmanShapiroVainshtein13}. 
    \end{rem}

    We also need the inverse optimized analogue of
    Proposition~\ref{prop:compactified_basis}.

    \begin{prop}\label{prop:inverse-optimized-intersection-basis}
        Let \(J\) be a subset of the frozen vertices of a seed \(t\), and set
        \[
            \overline{\mathcal U}_J
            :=\{Z\in\mathcal U(t)\mid
            \nu_j(Z)\geq0\text{ for every }j\in J\}.
        \]
        Let \(\mathcal S\) be a \(\mathbb K\)-basis of \(\mathcal U(t)\).
        Assume that, for every \(j\in J\), there exists a \(j\)-inverse optimized
        seed \(t_j\) at which the elements of \(\mathcal S\) are copointed at
        pairwise distinct codegrees. Then \(\mathcal S\cap\overline{\mathcal U}_J\) is a \(\mathbb K\)-basis of \(\overline{\mathcal U}_J\).
    \end{prop}

    \begin{myproof}
        For any element \(Z\in \overline{\mathcal U}_{J}\), we have a finite expansion \(Z=\sum_{a=1}^r c_aS_a\), where \(S_a\in\mathcal S\) and \(0\neq c_a\in\mathbb K\). It suffices to show that, for any \(j\in J\), one has \(\nu_j(S_a)\geq 0\) for all \(a\).

        {Fix \(j\in J\). Working inside \(\mathcal{LP}(t_j)\), write
        \(h_a=\operatorname{codeg}^{t_j}S_a\), and choose a
        \(\preceq_{t_j}\)-minimal element \(h_k\) of
        \(\{h_a\mid1\leq a\leq r\}\). Since the codegrees are pairwise
        distinct, the Laurent monomial \(X(t_j)^{h_k}\) must occur in the Laurent
        expansion of \(Z\). Because \(Z\in\overline{\mathcal U}_J\), it is
        regular at \(X_j(t_j)=0\), and hence \((h_k)_j\geq0\). Since \(t_j\) is
        \(j\)-inverse optimized and \(S_k\) is \(t_j\)-copointed,
        Lemma~\ref{lem:valuation-optimized} gives
        \(\nu_j(S_k)=(h_k)_j\geq0\).}

        For the fixed \(j\), both \(Z\) and \(c_kS_k\) have nonnegative \(j\)-valuation. Hence so does \(Z-c_kS_k.\) Induction on the number of the remaining summands gives \(\nu_j(S_a)\geq 0\) for every \(a.\) Repeating this argument for each \(j\in J\) shows that every \(S_a\) lies in \(\mathcal S\cap\overline{\mathcal U}_{J}\). Thus \(\mathcal S\cap\overline{\mathcal U}_{J}\) spans \(\overline{\mathcal U}_{J}\). Its linear independence follows from the fact that it is a subset of the basis \(\mathcal S\).
    \end{myproof}

    \begin{rem}
    If inverse optimized seeds exist, the condition on the codegrees of the elements of \(\mathcal S\) is automatic when \(\mathcal S\) is weakly compatibly copointed, as in Definition~\ref{dfn:copointed-tropical-points}. 
    \end{rem}

    \subsection{Freezing}\label{operation:freeze}

    For any \(F\subset I_{\mathrm{uf}}\), freezing the vertices in \(F\) means setting them to be frozen. This gives a new quantum seed \(\mathfrak f_F(t)\). 

    \begin{dfn}[Freezing operator]
    For a pointed element
    \(
    Z=X^g\cdot\sum_{n\in\mathbb N^{I_{\mathrm{uf}}}}c_nY^n
    \in\mathcal{LP}(t)
    \)
    with \(c_0=1\), define
    \[
        {\mathfrak{f}_F(Z)
        :=
        X^g\cdot
        \sum_{\substack{n\in\mathbb N^{I_{\mathrm{uf}}}\\ n_k=0\text{ for all }k\in F}}
        c_nY^n.
        }\]
    \end{dfn}

    We refer to \cite[Section~3]{qin2023analogs} for properties and applications of the freezing operators.
    
    \begin{eg}\label{ex:A2-freezing-operator}
        {In Example~\ref{ex_A2}, freeze vertex \(2\) of the initial
        seed \(t_0\). In the expansion
        \(I_2=X^{-f_2}\cdot(1+Y_2+Y_1\cdot Y_2)\), the freezing operator
        removes the terms with positive \(Y_2\)-exponent, so
        \[
            \mathfrak f_{\{2\}}(I_2)=X^{-f_2}.
        \]
        Figure~\ref{Freezing operator} in Appendix~\ref{app:a2-freezing}
        illustrates the corresponding change of quivers.}
    \end{eg}

    \subsection{Triangular bases}\label{subsection:triangular_basis}

    \begin{dfn}[Triangular basis \cite{qin2017triangular}] \label{triangualr_basis}
        {\color{black}For a quantum seed $t\in\Delta^+$,} a triangular basis $\mathbf{L}^t$ of $\mathcal{U}$ is a $\mathbb{K}$-basis such that
        \begin{itemize}
            \item {\(\mathbf L^t\) contains the quantum cluster monomials in
            \(t\) and \(t[1]\).}
            \item {(pointedness) One has
            \(\mathbf L^t=\{L_g^t\mid g\in M^\circ(t)\}\), where each
            \(L_g^t\) is \(g\)-pointed.}
            \item {(bar-invariance) Each \(L_g^t\) is invariant under the bar
            involution determined by
            \(\overline{v^\alpha X(t)^m}=v^{-\alpha}X(t)^m\).}
            \item (degree triangularity)  {for every \(i\in I\) and
            \(g\in M^\circ(t)\), there exists
            \(\alpha=\alpha(i,g)\in\mathbb Z\) }such that
            \[
                {v^\alpha {X_i(t)} * {L}_g^t \in {L}_{f_i+g}^t+\sum_{g^{\prime} \prec_{t} g+f_i} v^{-1} \mathbb{Z}\left[v^{-1}\right] {L}_{g^{\prime}}^t.}
            \]
        \end{itemize}
    \end{dfn}

    The first author introduced injective cluster variables and the injective pointed
    set in~\cite[Section~5]{qin2017triangular} to study triangular bases of
    injective-reachable quantum cluster algebras. We briefly review these notions. %
    
    Choose \(t[1]\) and \(\sigma_{\mathrm{inj}}\) as in Definition~\ref{inje_ass}. {{For \(k\in I_{\mathrm{uf}}\), the cluster variable
    \(I_k(t):=X_{\sigma_{\mathrm{inj}}k}(t[1])\) is called the \(k\)-th
    \emph{injective cluster variable} associated with \(t\). By
    Definition~\ref{inje_ass}, it satisfies
    \[
        \operatorname{pr}_{I_{\mathrm{uf}}}\deg^t I_k(t)
        =-\operatorname{pr}_{I_{\mathrm{uf}}}f_k.
    \]
    }For
    \(u\in\mathbb N^{I_{\mathrm{uf}}}\), define the normalized ordered product
    \[
        I(t)^u:=\left[\prod_{k\in I_{\mathrm{uf}}}I_k(t)^{u_k}\right]^t.
    \]
    Given \(g\in M^\circ(t)\), set
    \(
    m'=[\operatorname{pr}_{I_{\mathrm{uf}}}g]_+
    \)
    and
    \(
    m''=[-\operatorname{pr}_{I_{\mathrm{uf}}}g]_+.
    \)
    There is a unique vector \(m\in\mathbb Z^{I_{\mathrm f}}\) such that
    \([X^m*X(t)^{m'}*I(t)^{m''}]^t\) has degree \(g\); denote this element by
    \(\mathbf I_g^t\). The set
    \(\mathbf I^t:=\{\mathbf I_g^t\mid g\in M^\circ(t)\}\) is called the
    injective pointed set. Its elements are the distinguished functions that
    form a topological basis of \(\widehat{\mathcal{LP}(t)}\) in the sense
    of~\cite{davison2019strong}.}

    {Every pointed function
    \(Z\in\widehat{\mathcal{LP}(t)}\) has a unique
    \(\prec_t\)-decomposition with respect to \(\mathbf I^t\). The
    triangularity of \(\mathbf L^t\) then implies that \(\mathbf I^t\) is
    \((\prec_t,\mathbf m)\)-unitriangular to \(\mathbf L^t\).}

    \begin{lem}[Substitution {\cite[Lemma~6.2.4]{qin2017triangular}}]\label{substitution}
        Let \( t \) be any given seed. Assume that for all \( m \in \mathbb{Z}^{I_\mathrm{f}} \), \( m', m'' \in \mathbb{N}^{I_\mathrm{uf}} \), the normalized product $[X^m *X(t)^{m'} *I(t)^{m''}]^t$ is \( (\prec_t, \mathbf{m}) \)-unitriangular to \( \mathbf{I}^t \). If a pointed function \( Z \in \widehat{\mathcal{L P}(t)} \) is \( (\prec_t, \mathbf{m}) \)-unitriangular to \( \mathbf{I}^t \), then the normalized products $ [X^m* X(t)^{m'} *Z *I(t)^{m''}]^t $
        are also \( (\prec_t, \mathbf{m}) \)-unitriangular to \( \mathbf{I}^t \).
    \end{lem}

    \begin{rem}
    The assumption of {Lemma~\ref{substitution}} is satisfied when the triangular basis exists. Indeed, \(I(t)^{m''}\) is a cluster monomial of \(t[1]\), hence lies in \(\mathbf L^t\).
    Apply degree triangularity successively to the left factors of \(X(t)^{m'}\).
    At each step a lower degree \(a+\widetilde Bn\) acquires, relative to the leading degree \(a\), the factor
    \(v^{\Lambda(f_i,\widetilde Bn)}=v^{-d_i'n_i}\), so its coefficient stays in \(\mathbf m\).
    The original frozen factor translates all degrees by \(m\) \cite[Lemma~6.2.1(i)]{qin2017triangular}. The assertion then follows since \(\mathbf L^t\) is
    \((\prec_t,\mathbf m)\)-unitriangular to \(\mathbf I^t\) by Lemma~\ref{lem:inverse-unitriangular-degree-chain}.
    \end{rem}

    \begin{lem}\cite[Lemma~6.3.2]{qin2017triangular}\label{unique_basis}
        For any $t\in \Delta^+$, the triangular basis $\mathbf{L}^t$ is unique if it exists.
    \end{lem}

    \begin{rem}
        {The uniqueness argument in Lemma~\ref{unique_basis} uses the
        unitriangular transitions through \(\mathbf I^t\), bar invariance,
        and \(\mathbf m\cap\overline{\mathbf m}=\{0\}\); see
        \cite[proof of Lemma~6.3.2]{qin2017triangular}.}
    \end{rem}

    \begin{dfn}[{Codegree-triangular basis {\cite[Definition~4.2]{qin2020analog}}}]
        \label{dfn:codegree-triangular-basis}
    Let \(\mathbf L^t\) be a \(\mathbb K\)-basis of \(\mathcal U\)
    consisting of bar-invariant elements.
    Assume that \(X_i(t)\in\mathbf L^t\) for all \(i\in I\) and that,
    for any \(h\in M^\circ(t)\), there exists a unique element of
    \(\mathbf L^t\) copointed at \(h\).
    We call \(\mathbf L^t\) \emph{codegree-triangular with respect to \(t\)}
    if it satisfies the following right-multiplication property. For every \(L\in\mathbf{L}^t\)
        with codegree \(h\) and every \(i\in I\),
        \[
            \{L*X_i(t)\}^t
            =L_0+\sum_{\substack{L'\in\mathbf L^t\\
            \operatorname{codeg}^t L'\succ_t h+f_i}}c_{L'}L',
            \qquad \operatorname{codeg}^t L_0=h+f_i,\quad c_{L'}\in\mathbf m.
        \]
         This is codegree
        \((\succ_t,\mathbf m)\)-unitriangularity in the sense of
        Definition~\ref{dfn:codegree-unitriangularity}.
    \end{dfn}

    The following Lemma shows that the same right-multiplication property holds for monomials in the unfrozen cluster variables of \(t\).
    
     \begin{lem}%
        \label{lem:codegree-monomial-multiplication}
        {Let \(\mathbf{L}^t\) be a codegree-triangular basis with respect
        to \(t\). For \(L\in\mathbf{L}^t\) with
        \(\operatorname{codeg}^t L=h\) and
        \(d\in\mathbb N^{I_{\mathrm{uf}}}\), there is a finite expansion
        \[
            \{L*X(t)^d\}^t
            =L_0+\sum_{\substack{L'\in\mathbf L^t\\
            \operatorname{codeg}^t L'\succ_t h+d}}c_{L'}L',
            \qquad \operatorname{codeg}^t L_0=h+d,\quad c_{L'}\in\mathbf m.
        \]}
    \end{lem}

    \begin{myproof}
        We give a proof by induction on \(\sum_j d_j\). The case \(d=0\) is trivial.
        Assume that the codegree-normalized product already has
        lowest codegree \(a\) and a finite codegree-unitriangular expansion
        in \(\mathbf L^t\). Any nonleading term has codegree
        \(a'=a-\widetilde Bn\), where
        \(n\in\mathbb N^{I_{\mathrm{uf}}}\setminus\{0\}\).
        After right multiplication by \(X_j(t)\), its normalization relative
        to that of the leading term contributes the factor
        \[
            v^{\Lambda(a'-a,f_j)}=v^{-d'_jn_j}\in\mathbb Z[v^{-1}],
        \]
        where \(d'_j>0\) is the corresponding compatibility entry;
        see Remark~\ref{rem: compatibility condition}.
        Note that every
        basis term arising from a nonleading term still has codegree strictly
        above \(a+f_j\). Its coefficient remains in \(\mathbf m\), because
        \(\mathbb Z[v^{-1}]\mathbf m\subseteq\mathbf m\).
        The leading term contributes the unique basis element of codegree
        \(a+f_j\) with coefficient \(1\), and its other coefficients
        lie in \(\mathbf m\). Each expansion is finite, so collecting
        terms preserves these properties. This proves the induction step.
    \end{myproof}

    \begin{dfn}[Common triangular basis]
    {\color{black}        A $\mathbb K$-basis}
        $\mathbf{L}$ of $\calU$ is said to be a common triangular basis if $\mathbf{L}$ is the triangular basis $\mathbf{L}^t$ for all seeds $t \in \Delta^+$.
    \end{dfn}

    By \cite[Definition~5.5 and Remark~5.6]{qin2021cluster}, this definition
    is equivalent to the original definition requiring parametrization by
    tropical points. In particular, a common triangular basis is an
    \(\mathcal M^\circ\)-pointed basis.%

      \begin{eg}
        {For the quantum cluster algebra in Example~\ref{ex_A2}, the common triangular
        basis \(\mathbf L\) is the basis \(S\) of localized quantum cluster
        monomials described above. The calculation with squares in that
        example gives the \((\prec_t,\mathbf m)\)-unitriangular expansion of
        \([S_2^2*S_1^2]\), with}
        \[
            {
            L_{-2f_2+2f_3}=X_3^2\cdot I_2^2=[X_3^{*2}*I_2^{*2}],
            \qquad L_{-f_2+f_3}=X_3\cdot I_2=[X_3*I_2],
            \qquad L_0=1=[1].
            }
        \]
    \end{eg}
    
    Let \(\mathbf A\) denote either \(\mathcal A\) or \(\mathcal U\). Suppose that
    \(\mathbf L\) is the common triangular basis (respectively, a triangular
    basis with respect to \(t\)) of \(\mathbf A\), and that
    \(\mathbf L\cap\overline{\mathbf A}\) is a basis of
    \(\overline{\mathbf A}\). We call this intersection the common triangular
    basis (respectively, the triangular basis with respect to \(t\)) of
    \(\overline{\mathbf A}\).

    \begin{rem}\label{rem:common-basis-codegree-triangularity}
        {By \cite[Theorem~4.10(1)]{qin2020analog}, a common triangular
        basis is codegree-triangular with respect to every seed. In particular,
        it satisfies the right-multiplication property in
        Definition~\ref{dfn:codegree-triangular-basis}.}
    \end{rem}

    \begin{lem}%
        \label{lem:normalized-cluster-monomial-multiplication}
        Assume that \(\mathcal U\) has a common triangular basis
        \(\mathbf L\). {Let \(t\) be a seed and let \(L_g\in\mathbf L\)
        satisfy \(\deg^tL_g=g\).} Let
        \(R\) be a localized quantum cluster monomial in \(t\). Then
        \([R*{L_g}]^t\) has a finite \( (\prec_t, \mathbf{m}) \)-unitriangular expansion in \(\mathbf{L}\).
    \end{lem}

    \begin{myproof}
        Let \(R=[X^m*X(t)^p]^t\), where
        \(m\in\mathbb Z^{I_{\mathrm f}}\) and \(p\in\mathbb N^{I_{\mathrm{uf}}}\).
        By Section~\ref{subsection:triangular_basis}, the injective pointed set
        \(\mathbf I^t\) is \((\prec_t,\mathbf m)\)-unitriangular to \(\mathbf L\).
        By Lemma~\ref{lem:inverse-unitriangular-degree-chain}, \(L_g\) has a
         \((\prec_t,\mathbf m)\)-unitriangular expansion in \(\mathbf I^t\).
        Applying Lemma~\ref{substitution} with \(m''=0\), we deduce that
        \[
        [R*L_g]^t=[X^m*X(t)^p*L_g]^t
        \]
        is also \((\prec_t,\mathbf m)\)-unitriangular to \(\mathbf I^t\).
        Since \([R*L_g]^t\in\mathcal U
        =\operatorname{span}_{\mathbb K}\mathbf L\),
        the assertion follows from Lemma~\ref{lem:unitriangular-composition}.
    \end{myproof}

    \begin{lem}\label{lem:degree-normalization-single-mutation}
    Assume that \(\mathcal U\) has a common triangular basis
    \(\mathbf L\).
    Fix a seed \(t\) and \(k\in I_{\mathrm{uf}}\).
    Set \(t'=\mu_k(t)\) and \(S_k=X_k(t')\).
    Let \(L_g\in\mathbf L\) satisfy
    \(\deg^t L_g=g\) and \(g_k\geq0\).
    Then, for every \(r\in\mathbb N\),
    \[
        [S_k^r*L_g]^{t'}
        =v^{-rd'_kg_k}[S_k^r*L_g]^t.
    \]
    Moreover, \([S_k^r*L_g]^{t'}\) has a finite
    \((\prec_{t'},\mathbf m)\)-unitriangular expansion
    in \(\mathbf L\).
    \end{lem}

    \begin{myproof}
        Set \(b_k=\widetilde B(t)e_k\). By the exchange relation, we have 
        \[
            S_k=X(t)^{-f_k+[-b_k]_+}+X(t)^{-f_k+[b_k]_+}.
        \]
        Thus \(S_k\) is
        pointed at \(a_k:=-f_k+[-b_k]_+\). Let \(f_i'\) be the
        unit basis at \(t'\), and define
        \(E_k\colon M^\circ(t')\to M^\circ(t)\) by
        \(E_kf_k'=a_k\) and \(E_kf_i'=f_i\) for \(i\neq k\).
        The mutation rule for the compatible skew form gives
        \[
            \Lambda_{t'}(u,u')=\Lambda_t(E_ku,E_ku')
            \qquad(u,u'\in M^\circ(t')).
        \]
        By compatible pointedness of the common triangular basis,
        \(\deg^{t'}{L_g}=\phi_{t',t}(g)\).
        As \(g_k\geq0\), we have
        \[
            \phi_{t',t}(g)=-g_kf_k'
            +\sum_{i\neq k}(g_i+[b_{ik}]_+g_k)f_i',
            \qquad E_k\phi_{t',t}(g)=g+g_kb_k.
        \]
        Compatibility implies
        \(\Lambda_t(a_k,b_k)=-d'_k(a_k)_k=d'_k\). Consequently,
        \[
            \Lambda_{t'}(rf_k',\phi_{t',t}(g))
            =r\Lambda_t(a_k,g+g_kb_k)
            =\Lambda_t(ra_k,g)+rd'_kg_k.
        \]
        Set \(P=S_k^r*{L_g}\). Note that the leading coefficient of
        \(P\) is \(v^{\Lambda_t(ra_k,g)}\) at \(t\) and
        \(v^{\Lambda_{t'}(rf_k',\phi_{t',t}(g))}\) at \(t'\), where
        \(S_k^r=X(t')^{rf_k'}\). By Definition~\ref{deg_norma},
        \[
            [P]^{t'}
            =v^{-\Lambda_{t'}(rf_k',\phi_{t',t}(g))}P
            =v^{-rd'_kg_k}v^{-\Lambda_t(ra_k,g)}P
            =v^{-rd'_kg_k}[P]^t.
        \]
        Finally, note that \(S_k^r\) is a quantum cluster monomial in \(t'\).
        Applying Lemma~\ref{lem:normalized-cluster-monomial-multiplication}
        at \(t'\) proves the assertion about the finite basis expansion.
    \end{myproof}

    \begin{dfn}[Factor-through property]\label{dfn:Factor-through property}
        {\color{black}Let \(t\) be a quantum seed, \(J\subset I_{\mathrm f}\), and
        \(\Theta\subset M^\circ(t)\). Let
        \(\mathcal S^t=\{s_g^t\mid g\in\Theta\}\) be a family with each \(s_g^t\) pointed at \(g\). We say that}
        \(\mathcal S^t\) \emph{factors through the frozen variables in \(J\)} if, for every
        \(m=\sum_{j\in J}m_jf_j\in \mathbb Z^J\) and every \(g,g'\in\Theta\) satisfying
        \(
        g'=g+m,
        \)
        one has
        \(
        [X(t)^m*s_g^t]=s_{g'}^t.
        \)
        Note that \( [X(t)^m*s_g^t]=X(t)^m\cdot s_g^t,\)
        so this condition is equivalent to 
        \(
        X(t)^m\cdot s_g^t=s_{g+m}^t
        \)
        whenever both \(g\) and \(g+m\) belong to \(\Theta\).
    \end{dfn}

    \begin{rem}\label{factor_through}
        We point out that the common triangular basis \(\mathbf{L}\) satisfies this factor-through
        property, see~\cite[Lemma~6.2.1]{qin2017triangular}. In the skew-symmetric case, the quantum theta basis also satisfies this property, see~\cite[Proposition~3.18]{davison2019strong}.
        \end{rem}

    \section{Split bases for triangular extensions}\label{section_main_results}

    \subsection{Construction and properties of split bases}

    We recall the notion of a triangular extension
    and the definition of the Kontsevich--Soibelman class
    \(\mathcal P\) of quivers for the reader's convenience.

    \begin{dfn}[Triangular extension]\label{triangular_def}
    Let \(\paren{B}{1}\) and \(\paren{B}{2}\) be two skew-symmetrizable
    matrices indexed by \(I\) and \(I'\), respectively.
    Put \(J=I\sqcup I'\).
    We say that a skew-symmetrizable matrix \(B\) indexed by \(J\)
    is a \emph{triangular extension} of \(\paren{B}{1}\) and
    \(\paren{B}{2}\) if
    \[
    B_{I,I}=\paren{B}{1},\qquad
    B_{I',I'}=\paren{B}{2},
    \]
    and the entries of \(B_{I,I'}\) are either all nonnegative
    or all nonpositive.
    \end{dfn}

    From the above definition, either sign of the off-diagonal block is allowed. For our split-basis
    construction, we assume that
    \(b_{ij}\leq0\) for all \(i\in I_{\mathrm{uf}}^{(1)}\) and
    \(j\in I_{\mathrm{uf}}^{(2)}\). Such an ordering is obtained by
    interchanging the two parts if necessary, since skew-symmetrizability
    reverses the sign of the opposite off-diagonal block. If there are no
    cross-block entries, either ordering is allowed.

    In the skew-symmetric case, this means that the quiver associated with \(B\) is obtained from the disjoint union of the quivers {associated with} \(\paren{B}{1}\) and \(\paren{B}{2}\) by adding arrows between the two parts, all oriented in the same direction.

    \begin{eg}

        Let
        \[
            Q_{\paren{B}{1}} =
            \begin{tikzcd}[ampersand replacement=\&, column sep=small]
                1 \arrow[r] \& 2
            \end{tikzcd}
            \qquad\text{and}\qquad
            Q_{\paren{B}{2}} =
            \begin{tikzcd}[ampersand replacement=\&, column sep=small]
                3
                \arrow[r, shift left=0.5ex]
                \arrow[r, shift right=0.5ex]
                \& 4
            \end{tikzcd}.
        \]
        Then the following quiver is a triangular extension of \(Q_{\paren{B}{1}}\) and \(Q_{\paren{B}{2}}\).
        
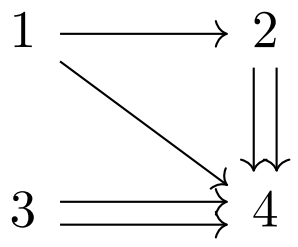
\[
            \begin{tikzcd}[
                ampersand replacement=\&,
                column sep=3.2em,
                row sep=2.0em
                ]
                1
                \arrow[r]
                \arrow[dr]
                \& 2
                \arrow[d, shift left=0.5ex]
                \arrow[d, shift right=0.5ex]
                \\
                3
                \arrow[r, shift left=0.5ex]
                \arrow[r, shift right=0.5ex]
                \& 4
            \end{tikzcd}
        \]
    \end{eg}

    \begin{dfn}[The class \(\mathcal P\)]
        The class \(\mathcal P\)  is defined to be the smallest class of quivers satisfying the following properties:
        \begin{enumerate}
            \item the one-vertex quiver belongs to \(\mathcal P\);
            \item if \(Q\in \mathcal P\), then every quiver mutation-equivalent to \(Q\) also belongs to \(\mathcal P\);
            \item if \(Q^{(1)},Q^{(2)}\in \mathcal P\), then every triangular extension of \(Q^{(1)}\) and \(Q^{(2)}\) also belongs to \(\mathcal P\).
        \end{enumerate}
        A quiver belonging to \(\mathcal P\) is called a \emph{class \(\mathcal P\) quiver}.
    \end{dfn}
    
    \begin{prop}
    Let \(t\) be a seed with ice quiver \(\widetilde Q\), and let \(Q\)
    be its principal quiver. If \(Q\in\mathcal P\), then \(t\) is
    injective-reachable.
    \end{prop}
    
    \begin{myproof}
    By \cite[Theorem~3.3]{BucherMachacekRS}, \(Q\) admits a reddening
    sequence. Since the \(c\)-vectors are computed from the principal
    part, this sequence is a green-to-red sequence for \(t\). Hence
    \(t\) is injective-reachable by
    \cite[Corollary~2.3.4]{qin2019bases}.
    \end{myproof}

    Throughout this section, we fix an injective-reachable quantum seed
    \[
    t=\bigl((X_i)_{i\in I},(b_{ij})_{i,j\in I},\Lambda\bigr),
    \qquad I=I_{\mathrm{uf}}\sqcup I_{\mathrm f},
    \]
    and write \(\mathcal U=\mathcal U(t)\) for the corresponding quantum
    upper cluster algebra. Fix a decomposition
    \[
    I_{\mathrm{uf}}=I_{\mathrm{uf}}^{(1)}\sqcup I_{\mathrm{uf}}^{(2)}
    \]
    such that \(b_{ij}\leq 0\) for all \(i\in I_{\mathrm{uf}}^{(1)}\) and
    \(j\in I_{\mathrm{uf}}^{(2)}\). Thus the principal part of the exchange
    matrix is a triangular extension. In the skew-symmetric case, all arrows
    between the two blocks point from \(I_{\mathrm{uf}}^{(2)}\) to
    \(I_{\mathrm{uf}}^{(1)}\). We always keep this ordering in what follows. 
    
    Let
    \[
    t^{(1)}:=\mathfrak f_{I_{\mathrm{uf}}^{(2)}}(t),
    \qquad
    t^{(2)}:=\mathfrak f_{I_{\mathrm{uf}}^{(1)}}(t).
    \]
    For \(i=1,2\), the unfrozen vertex set of \(t^{(i)}\) is
    \(I_{\mathrm{uf}}^{(i)}\). Write
    \(\mathcal U^{(i)}:=\mathcal U(t^{(i)})\) for the corresponding quantum
    upper cluster algebra. Moreover, by the valuations of
    Section~\ref{sec_partial}, we can characterize the corresponding partially compactified quantum upper cluster algebras as
    \[
    \overline{\mathcal U^{(i)}}:=
    \left\{
        Z\in\mathcal U^{(i)}
        \ \middle|\
        \nu_j(Z)\geq 0 \text{ for all }
        j\in I_{\mathrm{uf}}\setminus I_{\mathrm{uf}}^{(i)}
    \right\}.
    \]
    Note that the original frozen variables \(X_j\), \(j\in I_{\mathrm f}\), remain invertible.
    
    The following proposition is analogous to \cite[Proposition~3.3]{qin2023analogs}, with the original frozen
    variables inverted. We give a direct proof here.

    \begin{prop}\label{prop:frozen-partial-inclusion}
    Let \(t\) be a quantum seed and \(F\subseteq I_{\mathrm{uf}}\).
    Put \(t_F:=\mathfrak f_F(t)\).
    Take any \(Z\in\mathcal U(t_F)\) such that
    \(\nu_j(Z)\geq0\) for all \(j\in F\).
    Then \(Z\in\mathcal U(t)\).
    In particular, we have
    \[
    \overline{\mathcal U^{(i)}}\subseteq\mathcal U(t),
    \qquad i=1,2.
    \]
    \end{prop}
    
    \begin{myproof}
    Freezing preserves the initial quantum torus, so
    \(Z\in\mathcal{LP}(t_F)=\mathcal{LP}(t)\).
    By the formula in
    \cite[Theorem~5.1 and (5.2)--(5.3)]{BerensteinZelevinsky05},
    it remains to show that \(Z\in\mathcal{LP}(\mu_k t)\) for every
    \(k\in I_{\mathrm{uf}}\).
    
    If \(k\notin F\), then \(\mu_k t_F=\mathfrak f_F(\mu_k t)\).
    Since \(Z\in\mathcal U(t_F)\), we have \(Z\in\mathcal{LP}(\mu_k t_F)=\mathcal{LP}(\mu_k t)\).
    
    Assume now that \(k\in F\). Since \(\nu_k(Z)\geq0\), we have
    \(
    Z\in\mathbb K[X_k(t),X_j(t)^{\pm1}\mid j\neq k]
    \subseteq\mathcal{LP}(\mu_k t),
    \)
    where the inclusion follows from the exchange
    relation~\eqref{muta_rule2} applied at \(\mu_k t\).
    \end{myproof}

    \begin{lem}\label{rem:frozen-ambient-dominance}
    Let \(Z\in\mathcal{LP}(t)\) be bipointed at \((h,g)\) with respect
    to \(t\). If \(\operatorname{supp}^t Z\subseteq I_{\mathrm{uf}}^{(i)}\), then \(Z\)
    is bipointed at \((h,g)\) with respect to \(t^{(i)}\). Moreover,
    \[
        \operatorname{SuppDim}^{t^{(i)}} Z
        = \bigl(\operatorname{SuppDim}^t Z\bigr)|_{I_{\mathrm{uf}}^{(i)}}.
    \]
    \end{lem}
    
    \begin{myproof}
    Let \(n=\operatorname{SuppDim}^t Z\). Then  we have
    \(h=g+\widetilde Bn\) and \(\operatorname{supp}n\subseteq I_{\mathrm{uf}}^{(i)}\).
    Take any \(X^m\)  in \(Z\). Since \(Z\)
    is bipointed at \((h,g)\), we have \(h\preceq_t m\preceq_t g\).
    By Definition~\ref{domin}, we can write
    \[
        m=g+\widetilde Ba,\qquad h=m+\widetilde Bb,
        \qquad a,b\in\mathbb N^{I_{\mathrm{uf}}}.
    \]
    Since \(\widetilde B\) has full rank, \(a+b=n\).
    Hence both \(a\) and \(b\) are supported on \(I_{\mathrm{uf}}^{(i)}\).
    
    The exchange matrix of \(t^{(i)}\) retains precisely the columns
    of \(\widetilde B\) indexed by \(I_{\mathrm{uf}}^{(i)}\). Thus the same two equalities
    give \(h\preceq_{t^{(i)}}m\preceq_{t^{(i)}}g\). Freezing
    preserves the Laurent expansion of \(Z\), so the coefficients at
    \(h\) and \(g\) are still \(1\). This proves that \(Z\) is
    bipointed at \((h,g)\) with respect to \(t^{(i)}\).
    
    Finally, \(h=g+\widetilde B(t^{(i)})(n|_{I_{\mathrm{uf}}^{(i)}})\), so
    \(\operatorname{SuppDim}^{t^{(i)}}Z=n|_{I_{\mathrm{uf}}^{(i)}}\) by
    Definition~\ref{dfn:support_dim}.
    \end{myproof}
    
    \begin{lem}\label{lem_freezing_injective_reachable}
        Let \(t\) be an injective-reachable seed, and let
        \(F\subset I_{\mathrm{uf}}\). Then the frozen seed
        \(
        \mathfrak f_F(t)
        \)
        is injective-reachable.
    \end{lem}

    \begin{myproof}
    Recall that a seed is injective-reachable if and only if
    it admits a green-to-red sequence
    \cite[Corollary~2.3.4]{qin2019bases}.
    The claim thus follows from \cite[Lemma~4.9]{cao2019uniform}
    in the skew-symmetrizable case.
    The skew-symmetric case was proved earlier
    in~\cite[Theorem~17]{muller2015existence}.
    \end{myproof}

    \begin{asm}[\(\mathcal M^\circ\)-pointed basis]\label{ass:pointed-basis}
        Assume that \(\mathcal U\) admits an \(\mathcal M^\circ\)-pointed
        \(\mathbb K\)-basis \(\mathcal B\). We write \(B_g\) for the element of \(\mathcal{B}\) of degree \(g\). 
    \end{asm}

    By Lemma~\ref{lem_freezing_injective_reachable}, the frozen seeds
    \(t^{(1)}\) and \(t^{(2)}\) are injective-reachable. By
    \cite[Theorem~3.11]{qin2023analogs}, the frozen bases
    \(\mathcal B^{(1)}:=\mathfrak f_{I_{\mathrm{uf}}^{(2)}}(\mathcal B)\)
    and
    \(\mathcal B^{(2)}:=\mathfrak f_{I_{\mathrm{uf}}^{(1)}}(\mathcal B)\)
    are \(\mathcal M^\circ\)-pointed \(\mathbb K\)-bases of
    \(\mathcal U^{(1)}\) and \(\mathcal U^{(2)}\), respectively. Their
    elements are bipointed by Remark~\ref{rem:bipint_tropical_argument}.

    \begin{prop}\label{prop:intesection_basis}
        For \(i=1,2\), set
        \(
        \overline{\mathcal B^{(i)}}
        :=\mathcal B^{(i)}\cap\overline{\mathcal U^{(i)}}.
        \)
        Then \(\overline{\mathcal B^{(i)}}\) is a \(\mathbb K\)-basis of
        \(\overline{\mathcal U^{(i)}}\). Moreover, 
        \[
            \overline{\mathcal B^{(i)}}
            =\mathcal B\cap\overline{\mathcal U^{(i)}}.
        \]
        If, in addition, \(\mathcal B=\mathbf L\)
        is a common triangular basis of \(\mathcal U\), then
        \(\mathcal B^{(i)}\) is the common triangular basis of
        \(\mathcal U^{(i)}\).
    \end{prop}

    \begin{myproof}
    By the triangular-extension
    assumption, we have \(b_{ij}(t)\leq0\) for all
    \(i\in I_{\mathrm{uf}}^{(1)}\) and \(j\in I_{\mathrm{uf}}^{(2)}\). Since the
    principal part is skew-symmetrizable, there are positive integers \(d_i^\prime\)
    such that \(d_i^\prime b_{ij}(t)=-d_j^\prime b_{ji}(t)\){.} Hence \(b_{ji}(t)\geq0
    \) for all \(j\in I_{\mathrm{uf}}^{(2)}\) and
    \(i\in I_{\mathrm{uf}}^{(1)}\).

    For \(t^{(1)}\), the inequalities above show that every newly frozen vertex is optimized.
    Fix such a vertex \(j\) and expand \(Z\in\overline{\mathcal U^{(1)}}\) in \(\mathcal B^{(1)}\).
    If any summands have negative \(j\)-valuation, choose one of maximal degree \(g\) among them.
    By Lemma~\ref{lem:valuation-optimized}, \(g_j<0\). Any other summand containing \(X^g\) would also have
    negative \(j\)-valuation and degree strictly above \(g\).
    Thus \(X^g\) would survive in \(Z\), contradicting \(\nu_j(Z)\geq0\).
    Applying this argument at each newly frozen vertex, as in the proof of
    \cite[Proposition~2.15]{qin2023analogs}, we obtain that
    \(\overline{\mathcal B^{(1)}}=\mathcal B^{(1)}\cap\overline{\mathcal U^{(1)}}\)
    is a \(\mathbb K\)-basis of \(\overline{\mathcal U^{(1)}}\).

        {Next consider
        \(t^{(2)}=\mathfrak f_{I_{\mathrm{uf}}^{(1)}}(t)\), whose unfrozen
        vertices are precisely \(I_{\mathrm{uf}}^{(2)}\). For every newly frozen
        vertex \(i\in I_{\mathrm{uf}}^{(1)}\) and every remaining unfrozen vertex
        \(j\in I_{\mathrm{uf}}^{(2)}\), we have \(b_{ij}\leq0\). Hence each such
        \(i\) is inverse optimized in \(t^{(2)}\). By
        Remark~\ref{rem:weak-copointedness}, the
        \(\mathcal M^\circ\)-pointed basis \(\mathcal B^{(2)}\) has elements copointed at pairwise distinct
        codegrees in every seed, in particular in \(t^{(2)}\). Applying
        Proposition~\ref{prop:inverse-optimized-intersection-basis} to the newly
        frozen vertices \(I_{\mathrm{uf}}^{(1)}\), we conclude that
        \(\overline{\mathcal B^{(2)}}
        =\mathcal B^{(2)}\cap\overline{\mathcal U^{(2)}}\) is a
        \(\mathbb K\)-basis of \(\overline{\mathcal U^{(2)}}\).}

        Fix \(i\in\{1,2\}\), set \(F=I_{\mathrm{uf}}\setminus I_{\mathrm{uf}}^{(i)}\),
        and let \(b=\mathfrak f_F(B_g)\in\overline{\mathcal B^{(i)}}\).
        Write \(h=\codeg^{t^{(i)}}b\). Since the dominance order of \(t^{(i)}\)
        is defined by the columns of \(\widetilde B(t)\) indexed by
        \(I_{\mathrm{uf}}^{(i)}\), the bidegree of \(b\) at \(t\) is also
        \((h,g)\). By Proposition~\ref{prop:frozen-partial-inclusion},
        \(b\in\mathcal U\), so Lemma~\ref{untri_finite} gives a finite expansion
        \(        b=B_g+\sum_{g'\prec_t g}c_{g'}B_{g'}.
        \)
        The elements of \(\mathcal B\) have pairwise distinct codegrees at \(t\)
        by Remark~\ref{rem:weak-copointedness}. Hence
        Lemma~\ref{lem:finite-codegree-bound} gives \(h\preceq_t\codeg^t B_g\).
        
        Since \(h\preceq_{t^{(i)}}g\), we may write
        \(h=g+\widetilde B(t)n\) with \(n\in\mathbb N^{I_{\mathrm{uf}}}\)
        supported on \(I_{\mathrm{uf}}^{(i)}\). For every \(Y^a\)
        appearing in the pointed expansion of \(B_g\), we have
        \[
        h\preceq_t\codeg^t B_g
         \preceq_t g+\widetilde B(t)a\preceq_t g.
        \]
        By the definition of \(\preceq_t\) and the injectivity of
        \(\widetilde B(t)\), it follows that \(0\leq a\leq n\) coordinatewise.
        Thus every such \(a\) vanishes on \(F\), and
        \(\mathfrak f_F(B_g)=B_g\).
        
        We have shown that \(\overline{\mathcal B^{(i)}}\subseteq\mathcal B\).
        Since \(\overline{\mathcal B^{(i)}}\) is a basis of
        \(\overline{\mathcal U^{(i)}}\), we obtain
        \(
        \overline{\mathcal B^{(i)}}
        =\mathcal B\cap\overline{\mathcal U^{(i)}}
        \) by the uniqueness of expansion in
        \(\mathcal B\).

        Finally, assume that \(\mathcal B=\mathbf L\) is the common triangular basis of
        \(\mathcal U\). By \cite[Theorem~3.17]{qin2023analogs},
        \(\mathcal B^{(i)}\) is the common triangular basis of
        \(\mathcal U^{(i)}\). 
    \end{myproof}

    \begin{eg}\label{A2_basis}
        Example~\ref{ex_A2} meets the triangular-extension case, since the unique arrow between the two unfrozen vertices is oriented from vertex \(2\) to vertex \(1\). We take
        \(I_{\mathrm{uf}}^{(1)}=\{1\}\), \(I_{\mathrm{uf}}^{(2)}=\{2\}\). Thus
        \(t^{(1)}=\mathfrak f_{\{2\}}(t)\) has remaining unfrozen vertex \(1\), while
        \(t^{(2)}=\mathfrak f_{\{1\}}(t)\) has remaining unfrozen vertex \(2\).
        {\color{black}The two frozen seeds are shown in Figure~\ref{Fig:two-new-seeds}.}

        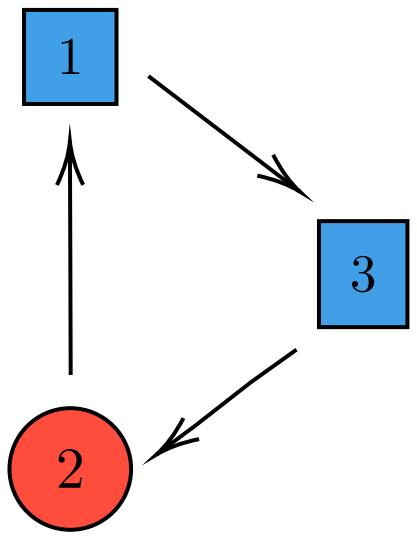
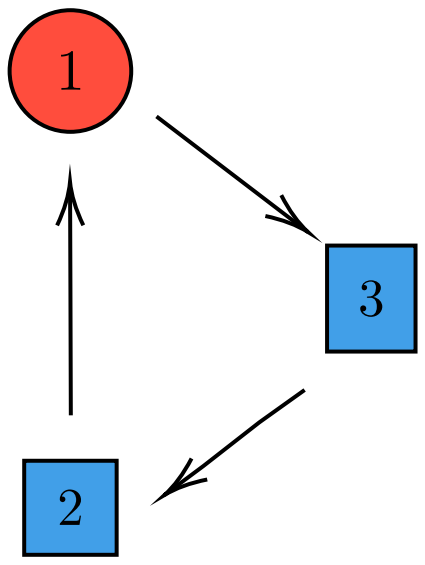
\begin{figure}[ht]
            \centering
            \begin{subfigure}{0.35\textwidth} %
                \centering

                \tikzset{every picture/.style={line width=0.75pt}} %

                \tikzset{every picture/.style={line width=0.75pt}} %

                \begin{tikzpicture}[x=0.75pt,y=0.75pt,yscale=-1,xscale=1]

                    \draw  [fill={rgb,255:red,65;green,159;blue,232}  ,fill opacity=1 ] (407,92) -- (430.2,92) -- (430.2,115.6) -- (407,115.6) -- cycle ;

                    \draw    (418.7,183.6) -- (418.6,151.6) -- (418.51,127) ;
                    \draw [shift={(418.5,125)}, rotate = 89.78] [color={rgb, 255:red, 0; green, 0; blue, 0 }  ][line width=0.75]    (10.93,-3.29) .. controls (6.95,-1.4) and (3.31,-0.3) .. (0,0) .. controls (3.31,0.3) and (6.95,1.4) .. (10.93,3.29)   ;
                    \draw    (475.37,177.24) -- (464.01,185.36) -- (449.98,196.31) -- (441.8,202.4) ;
                    \draw [shift={(440.2,203.6)}, rotate = 323.29] [color={rgb, 255:red, 0; green, 0; blue, 0 }  ][line width=0.75]    (10.93,-3.29) .. controls (6.95,-1.4) and (3.31,-0.3) .. (0,0) .. controls (3.31,0.3) and (6.95,1.4) .. (10.93,3.29)   ;
                    \draw  [fill={rgb,255:red,65;green,159;blue,232}  ,fill opacity=1 ] (481,145) -- (503.2,145) -- (503.2,171.6) -- (481,171.6) -- cycle ;

                    \draw    (438.2,108.6) -- (474.61,136.39) ;
                    \draw [shift={(476.2,137.6)}, rotate = 217.35] [color={rgb, 255:red, 0; green, 0; blue, 0 }  ][line width=0.75]    (10.93,-3.29) .. controls (6.95,-1.4) and (3.31,-0.3) .. (0,0) .. controls (3.31,0.3) and (6.95,1.4) .. (10.93,3.29)   ;

                    \draw  [color=black  ,draw opacity=1 ][fill={rgb,255:red,255;green,77;blue,61}  ,fill opacity=1 ]  (418.6, 207.2) circle [x radius= 15.26, y radius= 15.26]   ;
                    \draw (418.6,207.2) node  [font=\large]  {$2$};
                    \draw (492.1,158.3) node    {$3$};
                    \draw (418.6,103.8) node    {$1$};

                \end{tikzpicture}
                \caption{New seed $t^{(2)} = \mathfrak{f}_{\{1\}}(t) $}
            \end{subfigure}
            \hfill
            \begin{subfigure}{0.35\textwidth} %
                \centering
                \tikzset{every picture/.style={line width=0.75pt}} %

                \tikzset{every picture/.style={line width=0.75pt}} %

                \begin{tikzpicture}[x=0.75pt,y=0.75pt,yscale=-1,xscale=1]

                    \draw  [fill={rgb,255:red,65;green,159;blue,232}  ,fill opacity=1 ] (131,205) -- (154.2,205) -- (154.2,228.6) -- (131,228.6) -- cycle ;

                    \draw    (142.7,193.6) -- (142.6,161.6) -- (142.51,137) ;
                    \draw [shift={(142.5,135)}, rotate = 89.78] [color={rgb, 255:red, 0; green, 0; blue, 0 }  ][line width=0.75]    (10.93,-3.29) .. controls (6.95,-1.4) and (3.31,-0.3) .. (0,0) .. controls (3.31,0.3) and (6.95,1.4) .. (10.93,3.29)   ;
                    \draw    (201.37,187.24) -- (190.01,195.36) -- (175.98,206.31) -- (167.8,212.4) ;
                    \draw [shift={(166.2,213.6)}, rotate = 323.29] [color={rgb, 255:red, 0; green, 0; blue, 0 }  ][line width=0.75]    (10.93,-3.29) .. controls (6.95,-1.4) and (3.31,-0.3) .. (0,0) .. controls (3.31,0.3) and (6.95,1.4) .. (10.93,3.29)   ;
                    \draw  [fill={rgb,255:red,65;green,159;blue,232}  ,fill opacity=1 ] (207,151) -- (229.2,151) -- (229.2,177.6) -- (207,177.6) -- cycle ;

                    \draw    (164.2,118.6) -- (200.61,146.39) ;
                    \draw [shift={(202.2,147.6)}, rotate = 217.35] [color={rgb, 255:red, 0; green, 0; blue, 0 }  ][line width=0.75]    (10.93,-3.29) .. controls (6.95,-1.4) and (3.31,-0.3) .. (0,0) .. controls (3.31,0.3) and (6.95,1.4) .. (10.93,3.29)   ;

                    \draw  [color=black  ,draw opacity=1 ][fill={rgb,255:red,255;green,77;blue,61}  ,fill opacity=1 ]  (142.6, 107.2) circle [x radius= 15.26, y radius= 15.26]   ;
                    \draw (142.6,107.2) node  [font=\large]  {$1$};
                    \draw (218.1,164.3) node    {$3$};
                    \draw (142.6,216.8) node    {$2$};

                \end{tikzpicture}
                \caption{New seed $t^{(1)} = \mathfrak{f}_{\{2\}}(t)$ }
            \end{subfigure}
            \caption{Two new seeds $t^{(1)}$ and $t^{(2)}$}
            \label{Fig:two-new-seeds}
        \end{figure}

        The localized quantum cluster-monomial basis in
        Example~\ref{ex:A2-cluster-monomial-basis} is the common triangular
        basis \(\mathbf L\).

        {In \(\mathcal U^{(1)}\) and \(\mathcal U^{(2)}\), the newly
        frozen variables \(X_2\) and \(X_1\), respectively, are inverted.
        The two algebras are}
        \[
            {\begin{aligned}
                \mathcal{U}^{(1)}
                &=\operatorname{span}_{\mathbb{K}[X_2^{\pm1},X_3^{\pm1}]}
                \{X_1^m,S_1^n\mid {\color{black}m,n\in\mathbb N}\},\\
                \mathcal{U}^{(2)}
                &=\operatorname{span}_{\mathbb{K}[X_1^{\pm1},X_3^{\pm1}]}
                \{X_2^m,S_2^n\mid {\color{black}m,n\in\mathbb N}\}.
            \end{aligned}
            }\]
        {The partial compactifications consist of elements
        \(Z\in\mathcal U^{(1)}\) with \(\nu_2(Z)\ge0\), and elements
        \(Z\in\mathcal U^{(2)}\) with \(\nu_1(Z)\ge0\), respectively. Thus}
        \[
            {\begin{aligned}
                \overline{\mathcal{U}^{(1)}}
                &=\operatorname{span}_{\mathbb{K}[X_2,X_3^{\pm1}]}
                \{X_1^m,S_1^n\mid {\color{black}m,n\in\mathbb N}\},\\
                \overline{\mathcal{U}^{(2)}}
                &=\operatorname{span}_{\mathbb{K}[X_1,X_3^{\pm1}]}
                \{X_2^m,S_2^n\mid {\color{black}m,n\in\mathbb N}\}.
            \end{aligned}
            }\]
        {In all four algebras, the original frozen variable \(X_3\)
        remains invertible.}
    \end{eg}

    We now define the set of standard monomials associated with \(\mathcal B\). Let \(\overline{\mathcal B^{(i),0}}\) consist of the elements of
    \(\overline{\mathcal B^{(i)}}\) with zero valuation at every newly
    frozen vertex of \(t^{(i)}\).
    For \(b_i\in\overline{\mathcal B^{(i),0}}\), \(i=1,2\), the
    \emph{standard monomials} are the products
    \[
    [X^m*b_2*b_1]^t,
    \qquad m\in\mathbb Z^{I_{\mathrm f}},
    \qquad \operatorname{pr}_{I_{\mathrm f}}\deg^t b_i=0
    \quad (i=1,2).
    \]
    Let \(\mathcal M_{\mathcal B}\) denote the set of these standard monomials.
    For \(b_i\in\overline{\mathcal B^{(i),0}}\) of arbitrary original
    frozen degrees, we call \([b_2*b_1]^t\) an \emph{ordered block product}.
    We denote the set of all such products by
    \(\widetilde{\mathcal M}_{\mathcal B}\).
    Recall that \([b_2*b_1]\) denotes the degree normalization of the twisted product \(b_2*b_1\).

    The following proposition describes when one can remove a newly frozen monomial factor from a regular basis element. The frozen common triangular bases \(\mathbf L^{(i)}\) satisfy the factor-through property (see Remark~\ref{factor_through}), so a newly frozen monomial factor can be removed without leaving \(\mathbf L^{(i)}\).
    
     \begin{prop}\label{prop:zero-valuation-representatives}
    Fix \(i\in\{1,2\}\) and set \(J=I_{\mathrm{uf}}\setminus I_{\mathrm{uf}}^{(i)}\). Assume
    that \(\mathcal B^{(i)}\) factors through the frozen variables in \(J\).
    Then every element
    \(b_g^{(i)}\in\overline{\mathcal B^{(i)}}\)
    of degree \(g\) admits a unique decomposition
    \[
        b_g^{(i)}=[X^{d_J}*b_{g-d_J}^{(i)}]^t,
        \qquad
        d_J=\sum_{j\in J}\nu_j(b_g^{(i)})f_j\in\mathbb N^J,
        \qquad
        b_{g-d_J}^{(i)}\in\overline{\mathcal B^{(i),0}}.
    \]
    Consequently, normalized multiplication by monomials in the newly
    frozen variables recovers \(\overline{\mathcal B^{(i)}}\) from
    \(\overline{\mathcal B^{(i),0}}\).
\end{prop}

\begin{myproof}
    Since \(\nu_j(b_g^{(i)}) \geq 0\), we have \(d_J\in\mathbb N^J\).
    Note that the localized basis has an element of every full degree.
    Thus \(b_g^{(i)}=[X^{d_J}*b_{g-d_J}^{(i)}]^t\) by Definition~\ref{dfn:Factor-through property}.

    It remains to check the valuation. For any pointed element
    \(Z\) and any monomial \(X^m\), we have
    \(\nu_j([X^m*Z])=m_j+\nu_j(Z)\). Applying this identity with \(m=d_J\) gives
    \(\nu_j(b_{g-d_J}^{(i)})=0\) for every \(j\in J\).
    In any such decomposition, the valuations of \(b_g^{(i)}\)
    determine the exponents of the monomial. Its degree then determines
    the remaining basis element. Conversely, multiplying a zero-valuation
    basis element by \(X^m\), \(m\in\mathbb N^J\), and normalizing
    gives the basis element at the shifted degree, with valuations \(m_j\)
    for \(j\in J\).
\end{myproof}

    \begin{eg}
        In Example~\ref{A2_basis}, let \(r,n\in\mathbb N\) and
        \(k\in\mathbb Z\). Consider the element
        \(X_2^r\cdot X_3^k\cdot S_1^n\in\overline{\mathbf L^{(1)}}\). We have:
        \[
            {
            X_2^r\cdot X_3^k\cdot S_1^n
            =
            [X_2^r*(X_3^k\cdot S_1^n)],
            \qquad
            \nu_2(X_3^k\cdot S_1^n)=0.
            }
        \]
        Since \(\nu_2( X_2^r\cdot X_3^k\cdot S_1^n) = r\), the newly
        frozen factor is \(X_2^r\). Proposition~\ref{prop:zero-valuation-representatives}
        identifies \(X_3^k\cdot S_1^n\in\overline{\mathbf L^{(1),0}}\) as
        the unique zero-valuation representative.
    \end{eg}
    
    \begin{lem}\label{lem:valuation-triangular-extension}
    Let \(b_r\in\overline{\mathcal B^{(r),0}}\) for \(r=1,2\). Then
    \[
    \begin{aligned}
        (\deg^t b_1)_j &= 0
        && \text{for all } j\in I_{\mathrm{uf}}^{(2)},\\
        (\operatorname{codeg}^t b_2)_i &= 0
        && \text{for all } i\in I_{\mathrm{uf}}^{(1)}.
    \end{aligned}
    \]
    \end{lem}
    
    \begin{myproof}
    Recall that \(b_r\) is bipointed with respect to \(t^{(r)}\)
    for \(r=1,2\), see Remark~\ref{rem:bipint_tropical_argument}.
    Notice that the degree and codegree of \(b_r\) in \(t^{(r)}\)
    agree with those in \(t\).
    
    For \(i\in I_{\mathrm{uf}}^{(1)}\) and
    \(j\in I_{\mathrm{uf}}^{(2)}\), the triangular-extension assumption
    gives \(b_{ij}(t)\leq 0\), and skew-symmetrizability gives
    \(b_{ji}(t)\geq 0\). Thus \(j\) is optimized in \(t^{(1)}\),
    and \(i\) is inverse optimized in \(t^{(2)}\). Applying
    Lemma~\ref{lem:valuation-optimized} in the two frozen seeds, we obtain
    \[
    \begin{aligned}
        (\deg^t b_1)_j
        &= (\deg^{t^{(1)}} b_1)_j = \nu_j(b_1) = 0,\\
        (\operatorname{codeg}^t b_2)_i
        &= (\operatorname{codeg}^{t^{(2)}} b_2)_i = \nu_i(b_2) = 0,
    \end{aligned}
    \]
    where the last equalities follow from the definition of
    \(\overline{\mathcal B^{(r),0}}\).
    \end{myproof}

    \begin{lem}\label{lem:standard_monomial_unitriangular}
        The set \(\widetilde{\mathcal M}_{\mathcal B}\) of ordered block products is \(\prec_{t}\)-unitriangular to \(\mathcal B\).
    \end{lem}

    \begin{myproof}
        By Proposition~\ref{prop:frozen-partial-inclusion}, we have \(\overline{\mathcal U^{(i)}}\subseteq\mathcal U\). So both factors of any ordered block product  lie in \(\mathcal U\).
        Since \(\mathcal B\) is an \(\mathcal M^\circ\)-pointed \(\mathbb K\)-basis
        of \(\mathcal U\), Lemma~\ref{untri_finite} reduces the claim to
        pointedness of each product. Let \(Z=[b_2*b_1]\in \widetilde{\mathcal M}_{\mathcal B}\). Since the frozen bases are \(\mathcal M^\circ\)-pointed, their elements are bipointed in \(t^{(i)}\) by Remark~\ref{rem:bipint_tropical_argument}.
        Hence we may write
        \[
            {b_1=X^{g_1}\sum_{0\leq a\leq n_1}c_aY^a,
            \qquad
            b_2=X^{g_2}\sum_{0\leq b\leq n_2}d_bY^b,
            }\]
        where \(n_1\in\mathbb N^{I_{\mathrm{uf}}^{(1)}}\),
        \(n_2\in\mathbb N^{I_{\mathrm{uf}}^{(2)}}\),
        {\(c_0=c_{n_1}=d_0=d_{n_2}=1\), and
        \(\operatorname{codeg}^t(b_i)=g_i+\widetilde Bn_i\).
        }

        The product \(b_2*b_1\) has degrees of the form \(g_2+g_1+\widetilde B(b+a)\), where \(0\le a\le n_1\) and \(0\le b\le n_2\).
        Since \(n_1\) and \(n_2\) are supported on the complementary subsets
        \(I_{\mathrm{uf}}^{(1)}\) and \(I_{\mathrm{uf}}^{(2)}\), respectively, the
        product has unique leading degree \(g_2+g_1\). Thus \(Z=[b_2*b_1]\) is pointed. {Its finite expansion in \(\mathcal B\) is therefore unitriangular by Lemma~\ref{untri_finite}.}
    \end{myproof}

    \begin{prop}\label{prop:standard_monomial_bipointed}
        Every element of the sets \(\mathcal{M}_{\mathcal{B}}\) and \(\widetilde{\mathcal M}_{\mathcal B}\) is bipointed.
    \end{prop}

    \begin{myproof}
    With the notation of the proof of
    Lemma~\ref{lem:standard_monomial_unitriangular},
    we already know that \(Z=[b_2*b_1]^t\) is pointed.
    
    Put
    \(
    h_i:=\codeg^t(b_i)=g_i+\widetilde Bn_i, i=1,2.
    \)
    Since \(b_1,b_2\) are bipointed, only the pair
    \((h_2,h_1)\) contributes to the term of codegree
    \(h_2+h_1\) in \(b_2*b_1\).
    After degree normalization, its coefficient is
    \(v^\Delta\), where
    \[
    \Delta =\Lambda(h_2,h_1)-\Lambda(g_2,g_1) =\Lambda(h_2,\widetilde Bn_1)
    +\Lambda(\widetilde Bn_2,g_1)
    =0.
    \]
    Indeed, by Lemma~\ref{lem:valuation-triangular-extension},
    \(h_2\) vanishes on the support of \(n_1\)
    and \(g_1\) on that of \(n_2\).
    The last equality follows from compatibility.
    Thus \(Z\) is bipointed.
    
    Finally, for an original frozen exponent \(m\),
    compatibility gives
    \(\Lambda(m,\widetilde Bn)=0\)
    for all \(n\in\mathbb Z^{I_{\mathrm{uf}}}\).
    Thus
    \(
    [X^m*Z]^t=X^m\cdot Z.
    \)
    This proves the assertion for
    \(\mathcal M_{\mathcal B}\).
    \end{myproof}

    \begin{rem}\label{rem:essential_condition}
        The valuation-zero conditions in the definition of
        \(\mathcal M_{\mathcal B}\) are essential in the quantum setting. For example, in the \(A_2\) seed of Example~\ref{ex_A2}, take \(b_1 = X_2\) and \(b_2 = S_2.\) Both are regular in the respective partial compactification, with \(\nu_2(b_1) = 1\) and \(\nu_1(b_2) = 0.\) The exchange relation gives \(S_2*X_2 = v^{-1}X_1 + X_3.\) Thus \([S_2*X_2]^{t_0} = X_1 + vX_3,\) and the codegree coefficient of the normalized product is \(v\). Hence nonnegative valuations alone do not guarantee bipointedness. 
    \end{rem}

    \begin{eg}\label{ex:A2-split-tropical}
        In Example~\ref{ex_A2}, Proposition~\ref{prop:standard_monomial_bipointed}
        specializes to the following statement. The standard monomials associated
        with the decomposition \(I_{\mathrm{uf}}^{(1)}=\{1\}\),
        \(I_{\mathrm{uf}}^{(2)}=\{2\}\) are precisely the elements of the family
        \[
            {\mathcal{M}_{A_2}
            =\Bigl\{
            X_3^{k}\cdot }[{X_2^{m}*X_1^{n}}]{,\quad
            X_3^{k}\cdot }[{X_2^{m}*S_1^{n}}]{,\quad
            X_3^{k}\cdot }[{S_2^{m}*X_1^{n}}]{,\quad
            X_3^{k}\cdot }[{S_2^{m}*S_1^{n}}]
            {\ \Bigm|\ %
            k\in\mathbb Z,\ m,n\in\mathbb N
            \Bigr\}.
            }\]
        Hence every element of \(\mathcal{M}_{A_2}\) is bipointed. In particular, the
        elements \([X_2 * X_1]\), \([X_2 * S_1]\), \([S_2 * X_1]\),
        \([S_2 * S_1]\), and \([S_2^2 * S_1^2]\) are bipointed.

    Let \(M=[S_2*S_1]^{t_0}\) and \(s=\mu_1t_0\), and write
    \(f_i'\) for the standard basis vectors of \(M^\circ(s)\).
    The cluster variables \(S_2\) and \(S_1\) have degrees \(f_1-f_2\)
    and \(-f_1+f_3\) at \(t_0\), respectively. Tropical mutation at \(1\)
    sends these degrees to \(-f_1'\) and \(f_1'\). Since degrees add
    under the twisted product, we obtain
    \[
    \deg^s M=-f_1'+f_1'=0,\qquad
    \phi_{s,t_0}(\deg^{t_0} M)
    =\phi_{s,t_0}(-f_2+f_3)=-f_2'+f_3'\ne0.
    \]
    Thus \(\mathcal M_{A_2}\) is not parametrized by tropical points
    in the sense of Definition~\ref{parametrized_basis}.
    \end{eg}

     \begin{cor}\label{prop:split-support-dimension}
        {Let \(M=[b_2*b_1]^t\in\widetilde{\mathcal M}_{\mathcal B}\), and put
        \(g_i=\deg^t(b_i)\) and
        \(n_i=\operatorname{SuppDim}^t(b_i)\) for \(i=1,2\).
        Then \(n_i\in\mathbb N^{I_{\mathrm{uf}}^{(i)}}\), viewed by
        extension by zero in \(\mathbb N^{I_{\mathrm{uf}}}\), and
        \[
            \begin{aligned}
                \deg^t(M)&=g_2+g_1,\\
                \operatorname{codeg}^t(M)
                &=\operatorname{codeg}^t(b_2)+\operatorname{codeg}^t(b_1),\\
                \operatorname{SuppDim}^t(M)&=n_2+n_1.
            \end{aligned}
        \]}
    \end{cor}

    \begin{myproof}
        {By Proposition~\ref{prop:standard_monomial_bipointed},
        \(M\) is bipointed; its proof gives the degree and codegree
        equalities and the supports of \(n_i\). Hence
        \[
            \operatorname{codeg}^t(M)-\deg^t(M)
            =\widetilde B(n_2+n_1).
        \]
        Definition~\ref{dfn:support_dim} and the full column rank of
        \(\widetilde B\) give the support-dimension equality.}
    \end{myproof}

   We now describe the zero-valuation factors in terms of their degrees. Set \(J_i=I_{\mathrm{uf}}^{(i)}\) for \(i=1,2\), and write the coordinates of elements of \(M^\circ(t)\) in the order \((J_1,J_2,I_{\mathrm f})\).

    \begin{lem}[One-sided degree realization and uniqueness]
    \label{lem:one-sided-degree-realization}
    With \(\overline{\mathcal B^{(i),0}}\) as above, the following statements hold.
    \begin{enumerate}
        \item For any \(b_1 \in \overline{\mathcal B^{(1),0}}\), \(\deg^t b_1\) has the form  \((u,0,c)\), where
        \(u\in\mathbb Z^{J_1}\) and
        \(c\in\mathbb Z^{I_{\mathrm f}}\).
        For each such degree, there is a unique element
        \(b_1(u,c)\) of \(\overline{\mathcal B^{(1),0}}\)
        corresponding to it.

        \item There exists a map
        \(p\colon\mathbb Z^{J_2}\to\mathbb N^{J_1}\)
        such that for any \(b_2 \in \overline{\mathcal B^{(2),0}}\), \(\deg^t b_2\) has the form \((p(w),w,d)\), where
        \(w\in\mathbb Z^{J_2}\) and
        \(d\in\mathbb Z^{I_{\mathrm f}}\).
        For each such degree, there is a unique element
        \(b_2(w,d)\) of \(\overline{\mathcal B^{(2),0}}\)
        corresponding to it.
    \end{enumerate}
\end{lem}

\begin{myproof}
    Since the newly frozen vertices in \(J_2\) are optimized
    in \(t^{(1)}\), by
    Lemma~\ref{lem:valuation-optimized}, the valuations at these vertices equal the corresponding degree coordinates. Moreover, each frozen basis has one element at every degree. This proves (1).

    For (2), let \(s = t^{(2)}[-1]\) and let
    \[
        \kappa=\psi_{s,t^{(2)}}^{-1}\circ\phi_{s,t^{(2)}}.
    \]
    Let \(b_q^{(2)}\) be the element of degree \(q\) at \(t^{(2)}\).
    By compatible pointedness and Proposition~\ref{swap},
    it has codegree \(\kappa(q)\) at \(t^{(2)}\).
    Suppose that \(f\) is supported on \(J_1\sqcup I_{\mathrm f}\).
    Since no vertex in the support of \(f\) is mutated along
    the path from \(t^{(2)}\) to \(s\), the tropical mutation rule
    preserves the difference \(f\) at each step.
    Consequently,
    \[
    \phi_{s,t^{(2)}}(q+f)=\phi_{s,t^{(2)}}(q)+f.
    \]
    Moreover, the linear map \(\psi_{s,t^{(2)}}\) fixes
    each frozen coordinate vector.
    It follows that \(\kappa(q+f)=\kappa(q)+f\).

    Now take \(q=(0,w,0)\) and define
    \(p(w):=-\operatorname{pr}_{J_1}\kappa(q)\).
    By the preceding identity, the \(J_1\)-component of the
    codegree of an element of degree \((a,w,d)\) is \(a-p(w)\).
    Since the vertices in \(J_1\) are inverse optimized
    in \(t^{(2)}\), the corresponding codegree coordinates
    coincide with the valuations at these vertices by
    Lemma~\ref{lem:valuation-optimized}.
    Hence the element has zero valuation at every vertex in
    \(J_1\) if and only if \(a=p(w)\).
    
    Finally, set
    \(n=\operatorname{SuppDim}^{t^{(2)}}(b_q^{(2)})
    \in\mathbb N^{J_2}\).
    Since the codegree of \(b_q^{(2)}\) is
    \(q+\widetilde B(t^{(2)})n\), we have
    \[
    p(w)_i=-\sum_{j\in J_2}b_{ij}n_j\geq0
    \qquad (i\in J_1),
    \]
    where the inequality follows from the triangular-extension
    sign condition.
\end{myproof}

  Given a degree in the order  \((J_1,J_2,I_{\mathrm f})\), we now show that there exists a unique standard monomial corresponding to it.

\begin{lem}
    \label{lem:split-degree_occupy}
    For each \(g=(a,w,m)\in M^\circ(t)\), there is a unique standard monomial
    of degree \(g\), namely
    \[
        M_g=[X^m*S_{a-p(w),w}]^t,
    \]
    where \(S_{u,w}=[b_2(w,0)*b_1(u,0)]^t\).
    The set of ordered block products of degree \(g\) is
    \[
        \{M_{g,d}\mid d\in\mathbb Z^{I_{\mathrm f}}\},
        \qquad
        M_{g,d}:=[b_2(w,d)*b_1(a-p(w),m-d)]^t.
    \]
    In particular, the degree map
    \(\deg^t:\widetilde{\mathcal M}_{\mathcal B}\to M^\circ(t)\)
    is surjective. If both zero-valuation families
    \(\overline{\mathcal B^{(i),0}}\), \(i=1,2\), factor through the
    original frozen variables, then \(M_{g,d}=M_g\) for every \(d\).
\end{lem}

\begin{myproof}
    By Lemma~\ref{lem:one-sided-degree-realization}, the zero-valuation
    factors in the two blocks are precisely the elements \(b_1(u,c)\)
    and \(b_2(z,d)\), of degrees \((u,0,c)\) and \((p(z),z,d)\),
    respectively. Then we have
    \[
        \deg^t [b_2(z,d)*b_1(u,c)]^t
        =(u+p(z),z,c+d).
    \]

    By definition, every standard monomial has the form
    \([X^e*S_{u,z}]^t\). Its degree is \((u+p(z),z,e)\), which equals
    \(g=(a,w,m)\) precisely when \(z=w\), \(u=a-p(w)\), and \(e=m\).
    This gives the asserted formula for \(M_g\) and proves uniqueness.

    For an arbitrary ordered block product, the same calculation gives
    \[
        z=w,\qquad u=a-p(w),\qquad c=m-d.
    \]
    Every \(d\in\mathbb Z^{I_{\mathrm f}}\) occurs by
    Lemma~\ref{lem:one-sided-degree-realization}. This proves the
    case of ordered block products,  and
    hence the surjectivity of the degree map.

    Suppose now that both zero-valuation families factor through the
    original frozen variables. Put \(u=a-p(w)\). Then the factor-through property gives
    \[
        b_2(w,d)=[X^d*b_2(w,0)]^t,\qquad
        b_1(u,m-d)=[X^{m-d}*b_1(u,0)]^t.
    \]
    By compatibility, \(\Lambda(f,\widetilde B(t)n)=0\) for
    \(f\in\mathbb Z^{I_{\mathrm f}}\) and
    \(n\in\mathbb Z^{I_{\mathrm{uf}}}\). Thus moving \(X^{m-d}\)
    past \(b_2(w,0)\) contributes the same power of \(v\) to every
    Laurent term. Thus we obtain
    \[
        M_{g,d}=[X^m*S_{u,w}]^t=M_g.
    \]
\end{myproof}
    
     \begin{eg}
    \label{ex:A2-one-sided-degree-realization}
    \label{ex:A2-split-degree-occupy}
    Recall from Example~\ref{ex_A2} that
    \(S_1=X^{-f_1+f_3}(1+Y_1)\) and \(S_2=X^{f_1-f_2}(1+Y_2)\).
    Some representatives in Lemma~\ref{lem:one-sided-degree-realization}
    are given by the following table, where \(n\in\mathbb N_{>0}\) and
    the original frozen coordinate is identified with its \(f_3\)-coefficient.
    \[
    \begin{array}{c|c|c|c}
        \text{parameter} & \text{representative}
            & \deg^t & \operatorname{codeg}^t \\
        \hline
        u\geq 0 & b_1(u,0)=X_1^u
            & uf_1 & uf_1 \\
        u=-n<0 & b_1(-n,n)=S_1^n
            & n(-f_1+f_3) & n(-f_1+f_2) \\
        w\geq 0 & b_2(w,0)=X_2^w
            & wf_2 & wf_2 \\
        w=-n<0 & b_2(-n,0)=S_2^n
            & n(f_1-f_2) & n(-f_2+f_3)
    \end{array}
    \]
    The newly frozen vertex \(2\) of \(t^{(1)}\) is optimized, while
    vertex \(1\) of \(t^{(2)}\) is inverse optimized. Thus the table and
    Lemma~\ref{lem:valuation-optimized} give
    \(\nu_2(b_1(u,c))=\nu_1(b_2(w,d))=0\), with the prescribed one-sided
    degrees \(u\) and \(w\). All zero-valuation representatives are
    obtained from these elements by multiplication by Laurent powers of
    \(X_3\). For \(w=-n<0\), the preliminary element \([X_1^{-n}*S_2^n]\)
    has \(\nu_1\)-valuation \(-n\). Here \(p(w)=[-w]_+f_1\), so the
    correction \(p(-n)=nf_1\) gives
    \([X_1^n*[X_1^{-n}*S_2^n]]=S_2^n=b_2(-n,0)\).
    
    For \(m=f_1-3f_2\) and \(g=m+2f_3\), the two block factors of zero
    original frozen degree are \(b_2(-3,0)=S_2^3\) and
    \(b_1(-2,0)=[X_3^{-2}*S_1^2]^t\). Thus
    \[
    M_g=[X_3^2*S_2^3*b_1(-2,0)]^t=[S_2^3*S_1^2]^t=M_{g,0}.
    \]
    The second equality moves the original frozen monomial into the
    first-block factor \(b_1(-2,2)=S_1^2\) and normalizes.
    \end{eg}

    {Recall that, for an injective-reachable seed \(t\), we write
    \(t[1]=\overleftarrow\mu\,t\) and denote by
    \(\sigma_{\mathrm{inj}}\) the permutation in
    Definition~\ref{inje_ass}. If \(\rho\) is the associated reddening permutation, then \(\sigma_{\mathrm{inj}}=\rho^{-1}\). The injective cluster variable
    \(I_i(t):=X_{\sigma_{\mathrm{inj}}i}(t[1])=X_{\rho^{-1}(i)}(t[1])\), viewed in
    \(\mathcal F(t)\) via \(\overleftarrow\mu^*\), satisfies
    \[
        \operatorname{pr}_{I_{\mathrm{uf}}}\deg^t I_i(t)
        =-\operatorname{pr}_{I_{\mathrm{uf}}}f_i,
        \qquad i\in I_{\mathrm{uf}}.
    \]
    The same notation applies to the frozen seeds \(t^{(1)}\) and
    \(t^{(2)}\).}

    The following Lemma provides a blockwise injective-reachable sequence for \(t\) from injective-reachable sequences for \(t^{(1)}\) and \(t^{(2)}\).

    \begin{lem}\cite[Theorem~4.5 and Remark~4.6]{cao2019uniform}
        \label{lem:concatenation-injective-reachable}
        Assume that \(\overleftarrow{\mu^{(1)}}\) is an injective-reachable sequence for \(t^{(1)}\), and that \(\overleftarrow{\mu^{(2)}}\) is an injective-reachable sequence for \(t^{(2)}\). Then the concatenated sequence \(\overleftarrow{\mu}:=\overleftarrow{\mu^{(2)}}\circ \overleftarrow{\mu^{(1)}}\), where \(\overleftarrow{\mu^{(1)}}\) is applied first and \(\overleftarrow{\mu^{(2)}}\) second, is an injective-reachable sequence for \(t\). Its associated reddening permutation \(\rho\) preserves the two blocks. Moreover,
        \[
            {I_i(t)=I_i(t^{(1)}),
            \qquad i\in I_{\mathrm{uf}}^{(1)},
            }\]
        inside the skew field \(\mathcal F(t)\).
        \end{lem}

    \begin{myproof}
        By \cite[Proposition~2.3.3 and Corollary~2.3.4]{qin2019bases}, injective-reachability is equivalent to the existence of a green-to-red sequence. Hence it suffices to show that the concatenation \(\overleftarrow{\mu}:=\overleftarrow{\mu^{(2)}}\circ\overleftarrow{\mu^{(1)}}\) is green-to-red for the full principal part. The sequences \(\overleftarrow{\mu^{(1)}}\) and \(\overleftarrow{\mu^{(2)}}\) give green-to-red sequences for the diagonal blocks on \(I_{\mathrm{uf}}^{(1)}\) and \(I_{\mathrm{uf}}^{(2)}\), respectively.

        With respect to the block order \(I_{\mathrm{uf}}^{(1)}, I_{\mathrm{uf}}^{(2)}\), the lower off-diagonal block is \((b_{ji})_{j\in I_{\mathrm{uf}}^{(2)},\, i\in I_{\mathrm{uf}}^{(1)}}\). We have \(b_{ij}\leq0\) for all \(i\in I_{\mathrm{uf}}^{(1)}\) and \(j\in I_{\mathrm{uf}}^{(2)}\). Hence, \(b_{ji}\geq0\) for all \(j\in I_{\mathrm{uf}}^{(2)}\) and \(i\in I_{\mathrm{uf}}^{(1)}\). Therefore the sign condition in \cite[Theorem~4.5]{cao2019uniform} is satisfied. It follows from \cite[Theorem~4.5 and Remark~4.6]{cao2019uniform} that applying first \(\overleftarrow{\mu^{(1)}}\) and then \(\overleftarrow{\mu^{(2)}}\) gives a green-to-red sequence for the full principal part. Thus we conclude that \(\overleftarrow{\mu}\) is an injective-reachable sequence for \(t\).

        {The proof of }\cite[Theorem~4.5]{cao2019uniform} {shows that the
        \(C\)-matrix obtained after applying \(\overleftarrow\mu\) is block-diagonal,
        with diagonal blocks given by the \(C\)-matrices obtained after applying
        \(\overleftarrow{\mu^{(1)}}\) and \(\overleftarrow{\mu^{(2)}}\) to the
        respective diagonal blocks of \(B(t)\). Hence the associated reddening
        permutation \(\rho\) preserves \(I_{\mathrm{uf}}^{(1)}\) and \(I_{\mathrm{uf}}^{(2)}\). After the first block has been mutated, the second block of mutations does not change the cluster variables indexed by \(I_{\mathrm{uf}}^{(1)}\). These variables are precisely the {injective cluster variables} obtained by applying \(\overleftarrow{\mu^{(1)}}\) to the frozen seed \(t^{(1)}\). Thus \(I_i(t)=I_i(t^{(1)})\) for \(i\in I_{\mathrm{uf}}^{(1)}\).
        }\end{myproof}

        \begin{rem}
        For the choice of injective cluster variables obtained from the concatenated sequence,
        Lemma~\ref{lem:concatenation-injective-reachable} identifies
        \(I_i(t^{(1)})\) with \(I_i(t)\) for every
        \(i\in I_{\mathrm{uf}}^{(1)}\). On the other hand, the injective cluster variables of \(t^{(2)}\)
        do not coincide with the corresponding ambient injective cluster variables in general.
        \end{rem}

    \begin{lem}[{Rotation Lemma}]
        {\cite[Theorem~2.2.4]{bruestle2017semiInvariant}
        Let \(\mathbf k=(k_1,\ldots,k_m)\) be a reddening sequence for a
        skew-symmetrizable matrix \(B\), with associated reddening permutation \(\rho\).
        Then
        \(
        (k_2,\ldots,k_m,\rho^{-1}(k_1))
        \)
        is a reddening sequence for \(\mu_{k_1}B\), with the same associated
        reddening permutation \(\rho\).}
        \label{lem:rotation-reddening}
    \end{lem}

    \begin{lem}%
        \label{lem:inverse-rotation-reddening}
        Let \(\mathbf k=(k_1,\ldots,k_m)\) be an injective-reachable
        sequence from a seed \(t\) to \(t[1]\), and let \(\rho\) denote the associated reddening permutation. Then there is a seed \(u=t[-1]\) such that
        \[
            {\rho(\mathbf k):=(\rho(k_1),\ldots,\rho(k_m))
            }\]
        is an injective-reachable sequence from \(u\) to \(t\)
        and has the same associated reddening permutation \(\rho\).
        \end{lem}

    \begin{myproof}
        {If \(m=0\), the \(C\)-matrix is the identity, so the sequence
        can be reddening only when there are no unfrozen vertices. In that case,
        take \(u=t\). We may therefore assume that \(m\geq1\).
        By the equivalence recalled after
        Definition~\ref{dfn:reddening-sequence}, \(\mathbf k\) is a reddening sequence for
        \(B_0:=B(t)\), with the same associated reddening permutation \(\rho\). Let
        \(B_r\) be the exchange matrix obtained after the first \(r\)
        mutations of \(\mathbf k\). Applying Lemma~\ref{lem:rotation-reddening}
        successively \(m-1\) times
        gives the reddening sequence
        }\[
            {(k_m,\rho^{-1}(k_1),\ldots,\rho^{-1}(k_{m-1}))
            }\]
        for \(B_{m-1}\), still with associated reddening permutation \(\rho\). %
        The \(C\)-matrix obtained after applying the original sequence \(\mathbf k\) to \(B_0\) is \(C_m=-P_\rho\).
        Let \(D\) be the skew-symmetrizer of \(B_0\).
        By \cite[Lemma~2.1.1]{bruestle2017semiInvariant},
        \(P_\rho D=DP_\rho\), and by
        \cite[proof of Theorem~2.2.4]{bruestle2017semiInvariant}, 
        \(DB_m=C_m^TDB_0C_m\). Thus we obtain
        \[
            {{B_m=D^{-1}P_\rho^{T}DB_0P_\rho
            =P_\rho^{T}B_0P_\rho.}
            }\]
        Since \(B_m=P_\rho^T B_0P_\rho\), relabeling each vertex \(j\) by
    \(\rho(j)\) sends \(B_m\) to \(B_0\). Under this relabeling, mutation
    at \(j\) becomes mutation at \(\rho(j)\). Thus the edge
    \(B_m\xrightarrow{k_m}B_{m-1}\) becomes
    \(
    B_0\xrightarrow{\rho(k_m)}P_\rho B_{m-1}P_\rho^T,\)
    so
    \(P_\rho B_{m-1}P_\rho^T=\mu_{\rho(k_m)}B_0.
    \)
    
    Now apply the same relabeling to the reddening sequence
    \((k_m,\rho^{-1}(k_1),\ldots,\rho^{-1}(k_{m-1}))\) for \(B_{m-1}\).
     Hence \(
    (\rho(k_m),k_1,\ldots,k_{m-1}) \)
    is a reddening sequence for \(\mu_{\rho(k_m)}B_0\). Its associated
    permutation is still \(\rho\), since simultaneously relabeling the
    rows and columns of its terminal \(C\)-matrix sends \(-P_\rho\) to
    \(P_\rho(-P_\rho)P_\rho^T=-P_\rho\). 
    
    To keep track of the starting seed at each step, set \(s_m=t\) and define
    \(s_{i-1}=\mu_{\rho(k_i)}s_i\), \(i=m,m-1,\ldots,1\). The first inverse rotation gives the reddening sequence \((\rho(k_m),k_1,\ldots,k_{m-1})\) for \(s_{m-1}\).
    At each subsequent step, the last remaining direction \(k_i\) moves
    to the front as \(\rho(k_i)\), and the starting seed changes from
    \(s_i\) to \(s_{i-1}\). Thus, after all \(m\) steps,
    \((\rho(k_1),\ldots,\rho(k_m))\) is a reddening sequence for
    \(u:=s_0\), still with associated permutation \(\rho\).
    By the involutivity of mutation, we also have
    \(\mu_{\rho(k_i)}s_{i-1}=s_i\). Hence, by reversing this sequence, we obtain an injective-reachable sequence from  \(u\) to \(t\): 
    \[
    u=s_0
    \xrightarrow{\rho(k_1)}s_1
    \xrightarrow{\rho(k_2)}\cdots
    \xrightarrow{\rho(k_m)}s_m=t.
    \]
    Thus \(t=u[1]\), and we may take \(u=t[-1]\).
        \end{myproof}

    \begin{lem}
        \label{lem:endpoint-optimization-first-block}
        Let \(t[-1]\) be the seed supplied by
        Lemma~\ref{lem:inverse-rotation-reddening} for the blockwise injective-reachable sequence in
        Lemma~\ref{lem:concatenation-injective-reachable}. Let \(s\) be the seed obtained after the first block, namely
        after the mutations in \(I_{\uf}^{(2)}\), and set
        \(s^{(2)}:=\mathfrak{f}_{I_{\uf}^{(1)}}(s)\). Then every newly frozen vertex
        \(i\in I_{\uf}^{(1)}\) is optimized in  \(s^{(2)}\). Equivalently,
        {\(b_{ij}(s)\geq0\) }for all \(i\in I_{\uf}^{(1)}\) and
        \(j\in I_{\uf}^{(2)}\).
    \end{lem}

    \begin{myproof}
        Write the blockwise injective-reachable sequence at \(t\) as
        \[
            \mathbf k=(\mathbf k^{(1)},\mathbf k^{(2)}),
            \]
        where \(\mathbf k^{(a)}\) is supported on \(I_{\uf}^{(a)}\).
        Equivalently, \(\mathbf k\) is a reddening sequence. Let \(\rho\)
        be its associated reddening permutation. By Lemma~\ref{lem:concatenation-injective-reachable}, the permutation \(\rho\) preserves both blocks. It then follows from Lemma~\ref{lem:inverse-rotation-reddening} that
        \[
        (\rho(\mathbf{k}^{(1)}),\rho(\mathbf{k}^{(2)}))
        \]
        is an injective-reachable sequence from \(t[-1]\) to \(t\).
        Since each mutation is involutive, we also obtain a mutation sequence from \(t\) to \(t[-1]\) by reversing this original sequence.
        Thus, the reverse sequence first applies the mutations in \(\rho(\mathbf{k}^{(2)})\) in reverse order, followed by those in \(\rho(\mathbf{k}^{(1)})\), also in reverse order. Since \(\rho\) preserves both blocks, these two stages involve only mutations at indices in \(I_{\mathrm{uf}}^{(2)}\) and \(I_{\mathrm{uf}}^{(1)}\), respectively. After the first stage, exactly the second block of the forward sequence has been reversed. Hence, the resulting seed \(s\) coincides with the intermediate seed obtained from \(t[-1]\) by applying \(\rho(\mathbf{k}^{(1)})\).

        For the resulting injective-reachable sequence from \(t[-1]\) to \(t\), the identity relating the exchange matrices at its two endpoints
        gives
        \[
            {{B(t)=P_\rho^{T}B(t[-1])P_\rho.}
            }\]
        {Since \(\rho\) preserves the two blocks, \(B(t[-1])\) is obtained from
        \(B(t)\) by simultaneous permutations within the two blocks. In particular,
        \(b_{ij}(t[-1])\leq0\) for
        \(i\in I_{\uf}^{(1)}\)}{,}  {\(j\in I_{\uf}^{(2)}\), and the lower off-diagonal
        block of \(B(t[-1])\) is nonnegative. Moreover,
        \(\rho(\mathbf k^{(a)})\) {\color{black}is obtained by relabeling the reddening sequence}
        corresponding to the original injective-reachable sequence for the
        }{\(a\)-th diagonal block.
        }

        {We make explicit the intermediate sign calculation in
        \cite[Theorem~4.5 and Remark~4.6]{cao2019uniform}. Put
        \(R_0=B(t[-1])_{I_{\uf}^{(2)},I_{\uf}^{(1)}}\geq0\).
        Let \(C_\ell\) be the \(C\)-matrix for the first
        diagonal block after the first \(\ell\) mutations of
        \(\rho(\mathbf k^{(1)})\), starting from \(C_0=\operatorname{Id}\).
        Let \(R_\ell\) be the lower off-diagonal block of the full principal
        exchange matrix after the same mutations. Then we claim that
        \[
            R_\ell=R_0C_\ell.
        \]
        {Indeed, this holds initially. Assume that \(R_\ell=R_0C_\ell\), and
        let the next mutation be in direction \(k\in I_{\uf}^{(1)}\). Write
        \(b_{kj}^{(\ell)}\) for the principal exchange-matrix entries after these
        \(\ell\) mutations. By sign-coherence, choose
        \(\varepsilon\in\{1,-1\}\) such that
        \(\varepsilon\operatorname{col}_k C_\ell\geq0\). Since \(R_0\geq0\), we also have
        \(\varepsilon\operatorname{col}_k R_\ell\geq0\).
        For either sequence \(T_\ell=C_\ell\) or \(T_\ell=R_\ell\), the mutation rule reads
        \[
            \begin{aligned}
                \operatorname{col}_k T_{\ell+1}
                &=-\operatorname{col}_k T_\ell,\\
                \operatorname{col}_j T_{\ell+1}
                &=\operatorname{col}_j T_\ell
                  +[\varepsilon b_{kj}^{(\ell)}]_+
                   \operatorname{col}_k T_\ell
                   \qquad(j\in I_{\uf}^{(1)}\setminus\{k\}).
            \end{aligned}
        \]
        These formulas give \(R_{\ell+1}=R_0C_{\ell+1}\), proving the identity
        by induction.} At the end of this first-block reddening
        sequence, \(C_\ell\) is a negative permutation matrix, say \(-P\).
        Consequently,
        \[
            B(s)_{I_{\uf}^{(2)},I_{\uf}^{(1)}}=-R_0P\leq0.
        \]
        Skew-symmetrizability gives
        \[
            b_{ij}(s)\geq0,
            \qquad i\in I_{\uf}^{(1)},\quad j\in I_{\uf}^{(2)}.
        \]
        }
        This is precisely the optimization condition for each newly frozen vertex
        \(i\in I_{\uf}^{(1)}\)  in \(s^{(2)}\).
    \end{myproof}

    Recall that the tropical transformation is only piecewise linear and does not preserve sums of degrees.
    Nevertheless, in the triangular-extension
    setting, the tropical transformation from \(t\) to \(t[-1]\)
    is additive on the degrees of the two factors of an ordered
    block product by the following Lemma.
    
    \begin{lem}\label{lem:blockwise-tropical-additivity}
    Let \(M=[b_2*b_1]^t\in\widetilde{\mathcal M}_{\mathcal B}\) with
    \(g_i=\deg^t b_i\) for \(i=1,2\). Choose \(t[-1]\) along the blockwise inverse
    injective sequence of Lemma~\ref{lem:endpoint-optimization-first-block}.
    Then
    \[
    \phi_{t[-1],t}(g_2+g_1)
    =\phi_{t[-1],t}(g_2)+\phi_{t[-1],t}(g_1).
    \]
    \end{lem}
    
    \begin{myproof}
     Recall from
    Section~\ref{tropical_rule} and Remark~\ref{sign_coh_of_phi} that
    if \(q_k=0\), then tropical mutation at \(k\) fixes the coordinates
    of \(q\) and satisfies
    \[
    \phi_{\mu_kt,t}(p+q)=\phi_{\mu_kt,t}(p)+q.
    \]
    Consequently, if \(q\) vanishes on \(I_{\uf}^{(i)}\), the same identity
    holds along any sequence of mutations in \(I_{\uf}^{(i)}\).
    
    Let \(s\) be the seed obtained after the first block of mutations,
    all of which lie in \(I_{\uf}^{(2)}\). By
    Lemma~\ref{lem:valuation-triangular-extension}, \(g_1\) vanishes
    on \(I_{\uf}^{(2)}\). Hence
    \[
    \phi_{s,t}(g_2+g_1)=\phi_{s,t}(g_2)+g_1.
    \]
    
    For the second block, it suffices to show that \(\phi_{s,t}(g_2)\) vanishes on
    \(I_{\uf}^{(1)}\). Freeze \(I_{\uf}^{(1)}\) and put
    \(s^{(2)}=\mathfrak f_{I_{\uf}^{(1)}}(s)\).
    We have \(\deg^{t^{(2)}}b_2=g_2\). Since the first block only
    mutates vertices in \(I_{\uf}^{(2)}\), freezing leaves the exchange
    column at each mutation unchanged. As \(\mathcal B^{(2)}\) is
    parametrized by tropical points, we obtain
    \[
    \deg^{s^{(2)}}b_2
    =\phi_{s^{(2)},t^{(2)}}(g_2)=\phi_{s,t}(g_2).
    \]
    Take any \(i\in I_{\uf}^{(1)}\). The valuation \(\nu_i(b_2)\)
    remains zero by Lemma~\ref{valu_independent}. Since \(s^{(2)}\)
    is \(i\)-optimized by Lemma~\ref{lem:endpoint-optimization-first-block},
    Lemma~\ref{lem:valuation-optimized} gives
    \[
    \bigl(\phi_{s,t}(g_2)\bigr)_i
    =\bigl(\deg^{s^{(2)}}b_2\bigr)_i=\nu_i(b_2)=0.
    \]
    Applying the same observation to the second block with
    \(q=\phi_{s,t}(g_2)\), we obtain
    \[
    \phi_{t[-1],t}(g_2+g_1)
    =\phi_{s,t}(g_2)+\phi_{t[-1],s}(g_1)
    =\phi_{t[-1],t}(g_2)+\phi_{t[-1],t}(g_1).
    \]
    \end{myproof}

    \begin{lem}\label{lem:split-standard-monomial-compatible}
    Let \(M\) be a standard monomial or an ordered block product of degree \(g\). Then \(M\) is compatibly pointed at \(t\) and
    \(t[-1]\) with 
    \[
        \deg^{t[-1]}M=\phi_{t[-1],t}(g),
        \qquad
        \codeg^t M=\codeg^t B_g.
    \]
    \end{lem}

    \begin{myproof}
    Write \(M=[X^m*b_2*b_1]^t\), where
    \(b_i\in\overline{\mathcal B^{(i),0}}\), \(i=1,2\), and
    \(m\in\mathbb Z^{I_{\mathrm f}}\). We take \(m=0\) for an
    ordered block product. Put \(g_i=\deg^t b_i\), so that
    \(g=m+g_2+g_1\).
    By Propositions~\ref{prop:standard_monomial_bipointed}
    and~\ref{swap}, \(M\) is bipointed at \(t\) and pointed at \(t[-1]\).
    
    Since \(b_i\in\mathcal B\) by Proposition~\ref{prop:intesection_basis},
    we have \(\deg^{t[-1]}b_i=\phi_{t[-1],t}(g_i)\).
    Since \(m\) is supported on \(I_{\mathrm f}\), tropical mutations
    commute with addition of \(m\).
    By Lemma~\ref{lem:blockwise-tropical-additivity}, we obtain
    \[
        \begin{aligned}
            \deg^{t[-1]}M
            &=m+\phi_{t[-1],t}(g_2)+\phi_{t[-1],t}(g_1)\\
            &=\phi_{t[-1],t}(m+g_2+g_1)=\phi_{t[-1],t}(g).
        \end{aligned}
    \]
    Thus \(M\) and \(B_g\) have the same degree at \(t[-1]\).
    Their codegrees at \(t\) coincide by Proposition~\ref{swap}
    and the injectivity of \(\psi_{t[-1],t}\)
    \cite[Lemma~3.3.5]{qin2019bases}.
    \end{myproof}

    \begin{lem}{\cite[Proposition~3.4.10]{qin2019bases}}\label{lem:degree_chain}
        Let \(\{Z_0,\ldots,Z_r\}\) be a finite  {set of elements bipointed at $t$. Suppose
        }\[
            {\operatorname{codeg}^t Z_0
            \preceq_t \operatorname{codeg}^t Z_i
            \preceq_t \operatorname{deg}^t Z_i
            \prec_t \operatorname{deg}^t Z_0
            }\]
        {{for every \(1\leq i\leq r\). Then
        \(\operatorname{SuppDim}^t Z_i<\operatorname{SuppDim}^t Z_0\) for every
        \(1\leq i\leq r\).}}
    \end{lem}

    \begin{myproof}
        For each \(i\), the assumptions imply that there exist
        \(n_1,n_2,n_3\in\mathbb N^{I_{\mathrm{uf}}}\), with \(n_1\neq0\), such that
        \[
            {\begin{aligned}
                \operatorname{deg}^t Z_i & =\operatorname{deg}^t Z_0+\widetilde{B}(t) n_1{,} \\
                \operatorname{codeg}^t Z_i & =\operatorname{deg}^t Z_i +\widetilde{B}(t) n_2{,} \\
                \operatorname{codeg}^t Z_0 & =\operatorname{codeg}^t Z_i+\widetilde{B}(t) n_3{.}
            \end{aligned}
            }\]
        Here \(n_1\neq0\) follows from the strict inequality
        \(\deg^t Z_i\prec_t\deg^t Z_0\). Since \(Z_i\) and \(Z_0\) are bipointed, we
        have \(\operatorname{SuppDim}^t Z_i=n_2\) and
        \(\operatorname{SuppDim}^t Z_0=n_1+n_2+n_3\). Therefore
        {\(
        \operatorname{SuppDim}^t Z_i
        =
        n_2
        <
        n_1+n_2+n_3
        =
        \operatorname{SuppDim}^t Z_0.
        \)
        }This proves the claim.
    \end{myproof}

    \begin{thm}\label{thm:bipointed_k_basis}
    \(\mathcal M_{\mathcal B}\) is a bipointed \(\mathbb K\)-basis of
    \(\mathcal U\). We call it the split basis.
\end{thm}

\begin{myproof}
    By Proposition~\ref{prop:standard_monomial_bipointed}, every element
    of \(\mathcal M_{\mathcal B}\) is bipointed. It remains to prove that
    \(\mathcal M_{\mathcal B}\) is a \(\mathbb K\)-basis of \(\mathcal U\). We first index the elements of \(\mathcal M_{\mathcal B}\) by their
    degrees. By Lemma~\ref{lem:split-degree_occupy}, for every
    \(g\in M^\circ(t)\), there exists a unique standard monomial
    \(M_g\in\mathcal M_{\mathcal B}\) such that \(\deg^t(M_g)=g\).
    Therefore \(\mathcal M_{\mathcal B}=\{M_g\mid g\in M^\circ(t)\}\).

    Since \(M_g\in\mathcal U\) and \(\mathcal B\) is a \(\mathbb K\)-basis
    of \(\mathcal U\), the expansion of \(M_g\) in \(\mathcal B\) is
    finite. By Lemma~\ref{untri_finite}, it has the form
    \(
        M_g=B_g+\sum_{g'\prec_t g}c_{g'}B_{g'}, c_{g'}\in\mathbb K.
    \)
    The \(M_g\) are linearly independent since they are pointed at distinct degrees.

    Put \(h_g:=\codeg^t(M_g)\). By
    Lemma~\ref{lem:split-standard-monomial-compatible}, we have
    \(
        \codeg^t(M_g)=\codeg^t(B_g)=h_g.
    \)
    We claim that every lower term \(B_{g'}\) appearing in the above
    finite expansion of \(M_g\) satisfies
    \(
        \operatorname{SuppDim}^t(B_{g'})
        <\operatorname{SuppDim}^t(B_g).
    \)
    Indeed, since \(M_g\) and \(B_g\) are copointed at \(h_g\), every
    Laurent monomial \(X(t)^a\) occurring in \(M_g-B_g\) satisfies
    \(h_g\prec_t a\). Distinct elements of \(\mathcal B\) are pointed at distinct degrees in \(t[-1]\), hence are copointed at distinct codegrees in \(t\) by
    Proposition~\ref{swap}. Applying Lemma~\ref{lem:finite-codegree-bound}
    to the finite expansion
    \(M_g-B_g=\sum_{g'\prec_t g}c_{g'}B_{g'}\), we obtain
    \(h_g\preceq_t\codeg^t(B_{g'})\) for every appearing lower term.

    Therefore each appearing lower term satisfies
    \[
        \codeg^t(M_g)=h_g
        \preceq_t\codeg^t(B_{g'})
        \preceq_t\deg^t(B_{g'})=g'
        \prec_t g=\deg^t(M_g).
    \]
    By Lemma~\ref{lem:degree_chain}, we
    obtain
    \(
        \operatorname{SuppDim}^t(B_{g'})
        <\operatorname{SuppDim}^t(M_g).
    \)
    Since \(\codeg^t(M_g)=\codeg^t(B_g)\) and
    \(\deg^t(M_g)=\deg^t(B_g)=g\), we have
    \(
        \operatorname{SuppDim}^t(M_g)=\operatorname{SuppDim}^t(B_g).
    \)
    Thus every lower term \(B_{g'}\) appearing in the expansion of \(M_g\)
    has strictly smaller support dimension than \(B_g\).

    Solving the above expansion for \(B_g\), we obtain
    \(
    B_g=M_g-\sum_{k\prec_t g}c_kB_k.
    \)
    We successively apply the same substitution to each remaining
    \(B_k\). Along any chain of substitutions, the support
    dimensions strictly decrease in the finite interval
    \(
    \{n\in N_{\uf}^{\geq0}(t)\mid
    n\leq\operatorname{SuppDim}^t(B_g)\}.
    \)
    Since each substitution involves only finitely many terms,
    the process must stop after finitely many steps.
    
    As the degrees also strictly decrease along each chain and
    \(M_k\) and \(B_k\) have the same bidegree for every \(k\),
    we obtain a finite expansion
    \[
    B_g=M_g+
    \sum_{\substack{g'\prec_t g\\
        \operatorname{SuppDim}^t(M_{g'})
        <\operatorname{SuppDim}^t(B_g)}}
    b_{g,g'}M_{g'},
    \qquad b_{g,g'}\in\mathbb K.
    \]
    Thus \(\mathcal M_{\mathcal B}\) spans \(\mathcal U\).
    Together with linear independence and bipointedness,
    this completes the proof.
\end{myproof}

    \begin{rem}
    The basis assertion also follows from
    \cite[Lemma~5.1.1(1)]{qin2019bases}
    and Lemmas~\ref{lem:split-degree_occupy}
    and~\ref{lem:split-standard-monomial-compatible}.
    The direct proof above also gives the bound on
    support dimensions in both directions. Notice that a standard monomial \(M_g\) might not be \([g]\)-pointed. See Example~\ref{ex:A2-split-tropical}.
    \end{rem}

    \begin{cor}\label{cor:ordered-block-product-bases}
    Let \(\mathcal S\) be a subset of
    \(\widetilde{\mathcal M}_{\mathcal B}\) such that
    \(
    \deg^t:\mathcal S\longrightarrow M^\circ(t)
    \)
    is bijective. Then \(\mathcal S\) is a bipointed
    \(\mathbb K\)-basis of \(\mathcal U\).
    \end{cor}
    
    \begin{myproof}
    Denote by \(\widetilde M_g\) the element of \(\mathcal S\)
    of degree \(g\). By Proposition~\ref{prop:standard_monomial_bipointed}
    and Lemma~\ref{lem:split-standard-monomial-compatible},
    \(\widetilde M_g\) is bipointed and has the same
    bidegree as \(M_g\).
    We can thus replace \(M_g\) by \(\widetilde M_g\)
    in the proof of Theorem~\ref{thm:bipointed_k_basis}.
    \end{myproof}

    \begin{cor}\label{cor:full-standard-set-criterion}
    The following conditions are equivalent.
    \begin{enumerate}
    \item \(\widetilde{\mathcal M}_{\mathcal B}\)
    is a \(\mathbb K\)-basis of \(\mathcal U\).
    \item The degree map \(\deg^t\) is injective on
    \(\widetilde{\mathcal M}_{\mathcal B}\).
    \item Both families \(\overline{\mathcal B^{(i),0}}\),
    \(i=1,2\), factor through the original frozen variables.
    \end{enumerate}
    In this case,
    \(\widetilde{\mathcal M}_{\mathcal B}=\mathcal M_{\mathcal B}\).
    \end{cor}
    
    \begin{myproof}
    Recall that \(\deg^t\) is surjective by
    Lemma~\ref{lem:split-degree_occupy}.
    By Corollary~\ref{cor:ordered-block-product-bases},
    any choice of one element from each fiber gives a basis
    of \(\mathcal U\). This proves the equivalence of (1)
    and (2).
    
    Assume (3). By Lemma~\ref{lem:split-degree_occupy},
    we have \(M_{g,d}=M_g\) for any \(g\) and \(d\).
    Thus \(\widetilde{\mathcal M}_{\mathcal B}
    =\mathcal M_{\mathcal B}\), whence (1) by
    Theorem~\ref{thm:bipointed_k_basis}.
    
    It remains to show that (2) implies (3).
    Assume (2). Take \(m\in\mathbb Z^{I_{\mathrm f}}\)
    and \(i\in\{1,2\}\). Let \(b_m^{(i)}\) be the element of
    \(\mathcal B^{(i)}\) of degree \(m\) at \(t^{(i)}\).
    Both the tropical transformation and the degree transformation
    from \(t^{(i)}\) to \(t^{(i)}[-1]\) fix \(m\).
    By compatible pointedness and Proposition~\ref{swap},
    \(\codeg^{t^{(i)}}b_m^{(i)}=m\). Hence \(b_m^{(i)}=X^m\).
    Its newly frozen valuations vanish, so \(X^m\) belongs to both
    families. This applies in particular to \(1\).

    Take \(b,b'\in\overline{\mathcal B^{(i),0}}\) of degrees \(q,q+m\),
    respectively. Pair \(b'\) with \(1\) and \(b\) with \(X^m\) in the
    other block. The two ordered block products have degree \(q+m\).
    Since \(\Lambda(m,\widetilde Bn)=0\) for all
    \(n\in\mathbb Z^{I_{\mathrm{uf}}}\), \(X^m\) commutes with every Laurent term of \(b\) up to the same power of \(v\).
    By injectivity,
    \[
        b'=[X^m*b]^t=[b*X^m]^t.
    \]
    This proves (3).
\end{myproof}

   \begin{lem}\label{lem:commutator-lower-support-dimension}
    Let \(M=[b_2*b_1]^t\in\widetilde{\mathcal M}_{\mathcal B}\)
    be an ordered block product. Then
    \[
        [b_1*b_2]^t-[b_2*b_1]^t
        =
        \sum_{\operatorname{SuppDim}^t(M_{g'})
              <\operatorname{SuppDim}^t(M)}
        c_{g'}M_{g'},
    \]
    where the sum is finite, \(c_{g'}\in\mathbb K\), and
    \(M_{g'}\in\mathcal M_{\mathcal B}\).
\end{lem}

\begin{myproof}
    Notice that \([b_1*b_2]^t\) is also
    bipointed with the same bidegree with respect to \(t\) as \(M\). Then the claim follows by
    Lemma~\ref{lem:split-standard-monomial-compatible} and  the finite expansion argument in the proof of
    Theorem~\ref{thm:bipointed_k_basis}.
\end{myproof}

    We can view Lemma~\ref{lem:commutator-lower-support-dimension}
    as a PBW-type straightening relation for ordered block products.
    
    \begin{prop}\label{prop:bar-triangular-split-basis}
    For each \(M_g\in\mathcal M_{\mathcal B}\), we have
    \[
        \overline{M_g}
        =
        M_g+
        \sum_{\operatorname{SuppDim}^t(M_{g'})
              <\operatorname{SuppDim}^t(M_g)}
        c_{g,g'}M_{g'},
        \qquad c_{g,g'}\in\mathbb K.
    \]
    \end{prop}
    
    \begin{myproof}
    Set \(h=\codeg^t(M_g)\). Since the coefficients of
    \(X(t)^g\) and \(X(t)^h\) in \(M_g\) are both \(1\),
    \(\overline{M_g}\) is bipointed with the same bidegree \((h,g)\).
    The conclusion then follows by arguing as in the proof of
    Lemma~\ref{lem:commutator-lower-support-dimension}.
    \end{myproof}

    \begin{rem}
     Suppose that \(\mathcal B=\mathbf L\) is the common triangular
    basis. By Corollary~\ref{cor:full-standard-set-criterion}, every
    \(M_g\in\mathcal M_{\mathbf L}\) can be written as an ordered block
    product \(M_g=[b_2*b_1]^t\). Both factors belong to \(\mathbf L\)
    by Proposition~\ref{prop:intesection_basis}, and hence are
    bar-invariant. Thus
    \(
    \overline{M_g}=[b_1*b_2]^t,
    \)
    and in this case Proposition~\ref{prop:bar-triangular-split-basis}
    also follows directly from
    Lemma~\ref{lem:commutator-lower-support-dimension}. 
    \end{rem}

    We now specialize to the case where \(\mathcal B=\mathbf L\) is the common triangular basis. By Remark~\ref{factor_through} and 
    Corollary~\ref{cor:full-standard-set-criterion}, we have
    \(\widetilde{\mathcal M}_{\mathbf L}=\mathcal M_{\mathbf L}\).
    For later use, we introduce a blockwise version of the injective pointed set (see Section~\ref{subsection:triangular_basis}) associated
    with the frozen seed
    \(
    t^{(1)}=\mathfrak{f}_{I_{\mathrm{uf}}^{(2)}}(t).
    \)
    For \(i\in I_{\mathrm{uf}}^{(1)}\), let
    \(
    I_i^{(1)}(t):=I_i(t^{(1)})
    \)
    be the injective cluster variable of the frozen seed \(t^{(1)}\), viewed in the original skew field \(\mathcal F(t)\). For \(p,q\in\mathbb N^{I_{\mathrm{uf}}^{(1)}}\), set
    \[
        X_{(1)}^p
        :=
        \left[
        \prod_{i\in I_{\mathrm{uf}}^{(1)}}X_i(t)^{p_i}
        \right]^t,
        \qquad
        I_{(1)}^q
        :=
        \left[
        \prod_{i\in I_{\mathrm{uf}}^{(1)}}I_i^{(1)}(t)^{q_i}
        \right]^t{.}
    \]
    We denote by \(\mathbf I_{(1)}^t\) the set of normalized products
    \[
        I_{(1),\alpha}^t
        =
        [X^m*X_{(1)}^p*I_{(1)}^q]^t,
        \qquad
        m\in\mathbb Z^{I_f},\quad
        p,q\in\mathbb N^{I_{\mathrm{uf}}^{(1)}}.
    \]
    {Here \(\alpha=(m,p,q)\) indexes the normalized products, and we require \(p_iq_i=0\) for every
    \(i\in I_{\mathrm{uf}}^{(1)}\), as in
    \cite[Definition~5.4.1]{qin2017triangular}. Indeed, the {unfrozen part of the degree in \(t^{(1)}\)}
    is \(u=p-q\), so this condition gives \(p=[u]_+\) and
    \(q=[-u]_+\); the original frozen part of the degree then determines
    \(m\). In particular, these products have pairwise distinct degrees.}
    Equivalently, \(\mathbf I_{(1)}^t\) is the block-\(I_{\mathrm{uf}}^{(1)}\) part of the
    injective pointed set of the frozen seed \(t^{(1)}\), viewed in the original torus, with
    no coefficient monomial factor in the newly frozen variables
    \(\{X_j\mid j\in I_{\mathrm{uf}}^{(2)}\}\).

    \begin{lem}
        \label{lem:blockwise-substitution-split-standard}
        Assume that  {\(\mathcal B=\mathbf L\) }is the common triangular basis. Let
        \(M=[b_2*b_1]^t\in\mathcal M_{\mathbf L}\). Then \(M\) is
        \((\prec_t,\mathbf m)\)-unitriangular to  \(\mathbf I^t\).
    \end{lem}

    \begin{myproof}
    For any choice of \(t[1]\), the common triangular basis \(\mathbf L\)
    contains the quantum cluster monomials of \(t[1]\).
    Hence the corresponding \(\mathbf I^t\) is
    \((\prec_t,\mathbf m)\)-unitriangular to \(\mathbf L\).
    By Lemmas~\ref{lem:unitriangular-composition}
    and~\ref{lem:inverse-unitriangular-degree-chain}, it suffices to use
    the concatenated sequence of Lemma~\ref{lem:concatenation-injective-reachable}.

        Write \(g_i=\deg^t(b_i)\) and
        \(h_2=\operatorname{codeg}^t(b_2)=g_2+\widetilde Bn_2\), where
        \(n_2=\operatorname{SuppDim}^t(b_2)\in\mathbb N^{I_{\mathrm{uf}}^{(2)}}\).
        Lemma~\ref{lem:valuation-triangular-extension} gives
        \((g_1)_j=0\) for \(j\in I_{\mathrm{uf}}^{(2)}\) and
        \((h_2)_i=0\) for \(i\in I_{\mathrm{uf}}^{(1)}\).

    Fix \(i\in I_{\mathrm{uf}}^{(1)}\) and \(j\in I_{\mathrm{uf}}^{(2)}\).
    As an unfrozen cluster variable of \(t^{(1)}[1]\),
    \(I_i^{(1)}(t)\) has \(j\)-valuation zero there.
    Since \(j\) is frozen in \(t^{(1)}\) and \(t^{(1)}\) is \(j\)-optimized,
    Lemmas~\ref{valu_independent} and~\ref{lem:valuation-optimized}(1) give
    \[
    (\deg^t I_i^{(1)}(t))_j=\nu_j(I_i^{(1)}(t))=0.
    \]

    By Section~\ref{subsection:triangular_basis} and
    Lemma~\ref{lem:inverse-unitriangular-degree-chain}, we have
    \[
        b_1=\mathbf I_{g_1}^{t^{(1)}}+
        \sum_{g'\prec_{t^{(1)}}g_1}c_{g'}\mathbf I_{g'}^{t^{(1)}},
        \qquad c_{g'}\in\mathbf m.
    \]
    Let \(g'_\lambda\), \(\lambda\in\Omega\), be the distinct degrees
    of the nonzero lower terms and put \(c_\lambda=c_{g'_\lambda}\).
    Separating the newly frozen variables, we can write
    \[
        \mathbf I_{g'_\lambda}^{t^{(1)}}
        =[X^{m_\lambda+d_\lambda}*X_{(1)}^{p_\lambda}*I_{(1)}^{q_\lambda}]^t
        =[X^{d_\lambda}*I_{(1),\alpha(\lambda)}^t]^t,
    \]
    where \(m_\lambda\in\mathbb Z^{I_{\mathrm f}}\) and
    \(d_\lambda\in\mathbb Z^{I_{\mathrm{uf}}^{(2)}}\) are the two
    components of the frozen exponent, extended by zero.
    Here \(\alpha(\lambda)=(m_\lambda,p_\lambda,q_\lambda)\),
    \(p_\lambda,q_\lambda\in\mathbb N^{I_{\mathrm{uf}}^{(1)}}\),
    \((p_\lambda)_i(q_\lambda)_i=0\) for all \(i\in I_{\mathrm{uf}}^{(1)}\), and
    \[
        I_{(1),\alpha(\lambda)}^t
        =[X^{m_\lambda}*X_{(1)}^{p_\lambda}*I_{(1)}^{q_\lambda}]^t
        \in\mathbf I_{(1)}^t.
    \]
    We obtain
    \begin{equation}\label{eq:blockwise-first-factor-expansion}
        b_1=\mathbf I_{g_1}^{t^{(1)}}+
        \sum_{\lambda\in\Omega}c_\lambda
        [X^{d_\lambda}*I_{(1),\alpha(\lambda)}^t]^t,
        \qquad c_\lambda\in\mathbf m.
    \end{equation}

    We claim that \(d_\lambda\geq0\).
    By the above calculation, \(\deg^t I_{(1),\alpha(\lambda)}^t\)
    vanishes on \(I_{\mathrm{uf}}^{(2)}\). Similarly, the leading term
    has no newly frozen factor since \(g_1\) vanishes on this block.
    As \(g'_\lambda\prec_{t^{(1)}}g_1\), we have
    \[
        d_\lambda+\deg^t I_{(1),\alpha(\lambda)}^t
        =g'_\lambda=g_1+\widetilde Bn_\lambda
    \]
    for a unique \(n_\lambda\in\mathbb N^{I_{\mathrm{uf}}^{(1)}}\setminus\{0\}\)
    by Assumption~\ref{asm:full-rank}. We extend \(n_\lambda\) by zero
    on \(I_{\mathrm{uf}}^{(2)}\), since freezing retains precisely the
    columns indexed by \(I_{\mathrm{uf}}^{(1)}\).
    Taking the \(j\)-th coordinate for \(j\in I_{\mathrm{uf}}^{(2)}\) gives
    \[
        (d_\lambda)_j=\sum_{i\in I_{\mathrm{uf}}^{(1)}}
        b_{ji}(n_\lambda)_i\geq0,
    \]
    where the inequality follows from the triangular extension.
    Notice that \(d_\lambda\) might not vanish.

    Since \(h_2\) vanishes on \(I_{\mathrm{uf}}^{(1)}\) and
    \(\widetilde Bn_\lambda\) agrees with \(d_\lambda\) on
    \(I_{\mathrm{uf}}^{(2)}\), compatibility gives
    \[
    \begin{aligned}
    -\Lambda(g_2,\widetilde Bn_\lambda)
    &=\Lambda(\widetilde Bn_2,\widetilde Bn_\lambda)
    =\Lambda(\widetilde Bn_2,d_\lambda)\\
    &=\sum_{j\in I_{\mathrm{uf}}^{(2)}}d'_j(n_2)_j(d_\lambda)_j
    =:r_\lambda\geq0.
    \end{aligned}
    \]
    The \(\lambda\)-th lower term in
    \eqref{eq:blockwise-first-factor-expansion} has degree
    \(g_1+\widetilde Bn_\lambda\). Thus left multiplication by \(b_2\)
    followed by degree normalization contributes the factor
    \(v^{-r_\lambda}\), giving
    \begin{equation}\label{eq:blockwise-product-expansion}
        M=[b_2*\mathbf I_{g_1}^{t^{(1)}}]^t+
        \sum_{\lambda\in\Omega} c_\lambda v^{-r_\lambda}
        [[b_2*X^{d_\lambda}]^t*I_{(1),\alpha(\lambda)}^t]^t.
    \end{equation}
    \ignorespaces
    
    To pass from codegree to degree normalization, observe that
    \[
    \Lambda(h_2,d_\lambda)-\Lambda(g_2,d_\lambda)
    =\Lambda(\widetilde Bn_2,d_\lambda)=r_\lambda.
    \]
    Since \(d_\lambda\geq0\), Remark~\ref{rem:common-basis-codegree-triangularity}
    and Lemma~\ref{lem:codegree-monomial-multiplication} applied in
    \(\mathcal U^{(2)}\) give the finite expansion
    \[
    [b_2*X^{d_\lambda}]^t
    =v^{r_\lambda}\{b_2*X^{d_\lambda}\}^t
    =v^{r_\lambda}\sum_\eta c'_{\lambda,\eta}L_\eta,
    \qquad L_\eta\in\mathbf L^{(2)}.
    \]
    In the codegree-normalized expansion, the term of codegree
    \(h_2+d_\lambda\) has coefficient \(1\), and all other coefficients
    belong to \(\mathbf m\). Since \(\mathbf L^{(2)}\) is both triangular
    and codegree-triangular, the \(L_\eta\) have pairwise distinct degrees
    and pairwise distinct codegrees.
    The product is regular along every newly frozen vertex of \(t^{(2)}\).
    By Proposition~\ref{prop:intesection_basis} and uniqueness of the basis
    expansion, every \(L_\eta\) with \(c'_{\lambda,\eta}\ne0\) belongs to
    \(\overline{\mathbf L^{(2)}}\subseteq\mathbf L\).
    
    The factor \(v^{r_\lambda}\) cancels \(v^{-r_\lambda}\) in
    \eqref{eq:blockwise-product-expansion}, giving
    \[
    c_\lambda v^{-r_\lambda}[b_2*X^{d_\lambda}]^t
    =\sum_\eta u_{\lambda,\eta}L_\eta,\qquad
    u_{\lambda,\eta}:=c_\lambda c'_{\lambda,\eta}\in\mathbf m,
    \]
    since \(c_\lambda\in\mathbf m\) and
    \(c'_{\lambda,\eta}\in\mathbb Z[v^{-1}]\).
        
        The degree-normalized product \([b_2*X^{d_\lambda}]^t\) is pointed at
        \(g_2+d_\lambda\). Applying Lemma~\ref{untri_finite} in \(t^{(2)}\) to its
        finite \(\mathbf L^{(2)}\)-expansion above gives
        \(\deg^t(L_\eta)=g_2+d_\lambda+\widetilde Bn_{\lambda,\eta}\)
        with \(n_{\lambda,\eta}\in\mathbb N^{I_{\mathrm{uf}}^{(2)}}\)
        for every \(\eta\) with \(u_{\lambda,\eta}\neq0\).

        By Lemma~\ref{lem:concatenation-injective-reachable},
        \(I_i^{(1)}(t)=I_i(t)\) for \(i\in I_{\mathrm{uf}}^{(1)}\).
        Both \(m_\lambda+p_\lambda\) and \(\deg^t(I_{(1)}^{q_\lambda})\)
        have zero coordinates on \(I_{\mathrm{uf}}^{(2)}\). Hence, for every
        \(n\in\mathbb N^{I_{\mathrm{uf}}^{(2)}}\), compatibility gives
        \[
            \Lambda(m_\lambda+p_\lambda,\widetilde Bn)=0,
            \qquad \Lambda(\widetilde Bn,\deg^t(I_{(1)}^{q_\lambda}))=0.
        \]
        The first equality shows that \(X^{m_\lambda+p_\lambda}\) \(q\)-commutes with every
        Laurent monomial of \(b_2*X^{d_\lambda}\), with a scalar independent
        of that Laurent monomial.
        Thus we may move this factor to the left after normalization.
        Moreover, the two equalities show that replacing the middle leading
        degree \(g_2+d_\lambda\) by \(g_2+d_\lambda+\widetilde Bn_{\lambda,\eta}\)
        does not change the normalization of the resulting product.
        Consequently,
        
        \begin{equation}\label{eq:blockwise-lower-term-substitution}
            c_\lambda v^{-r_\lambda}
            [b_2*X^{d_\lambda}*I_{(1),\alpha(\lambda)}^t]^t
            =\sum_\eta u_{\lambda,\eta}
            [X^{m_\lambda}*X_{(1)}^{p_\lambda}*L_\eta*I_{(1)}^{q_\lambda}]^t.
        \end{equation}
        \ignorespaces
    Consider a term on the right hand side of
    \eqref{eq:blockwise-lower-term-substitution} with
    \(u_{\lambda,\eta}\neq 0\). Recall that
    \[
    \deg^t(L_\eta)=g_2+d_\lambda+\widetilde B n_{\lambda,\eta},
    \qquad
    \deg^t I_{(1),\alpha(\lambda)}^t
    =g_1+\widetilde B n_\lambda-d_\lambda.
    \]
    By Lemma~\ref{substitution} the normalized product
    \([X^{m_\lambda}*X_{(1)}^{p_\lambda}*L_\eta*I_{(1)}^{q_\lambda}]^t\)
    is \((\prec_t,\mathbf m)\)-unitriangular to \(\mathbf I^t\).
    Its degree is
    \[
    g_2+g_1+\widetilde B(n_\lambda+n_{\lambda,\eta})
    \preceq_t g_2+g_1+\widetilde B n_\lambda
    \prec_t g_2+g_1,
    \]
    since \(n_{\lambda,\eta}\geq0\) and \(n_\lambda\geq0\) with
    \(n_\lambda\neq0\). Thus each lower contribution has coefficients
    in \(\mathbf m\) and strictly lower degrees.

     Put \(g=g_2+g_1\) and fix \(h\preceq_t g\).
    If \(X^h\) occurs in some \(\mathbf I_a^t\) arising from
    the \(\lambda\)-th lower summand of
    \eqref{eq:blockwise-product-expansion}, then
    \[
    h\preceq_t a\preceq_t g_2+g'_\lambda
    =g+\widetilde Bn_\lambda\prec_t g.
    \]
    By Lemma~\ref{lem:finite_domin}, there are only finitely
    many possibilities for \(a\) and \(g_2+g'_\lambda\).
    Since the \(g'_\lambda\) are pairwise distinct and the
    sum over \(\eta\) in
    \eqref{eq:blockwise-lower-term-substitution} is finite
    for each \(\lambda\), only finitely many triples
    \((\lambda,\eta,a)\) contribute to the coefficient of \(X^h\).
    
    Thus we may substitute the \(\mathbf I^t\)-expansions of
    the products in \eqref{eq:blockwise-lower-term-substitution}
    into \eqref{eq:blockwise-product-expansion} coefficientwise.
    The resulting lower coefficients still belong to \(\mathbf m\).

    It remains to consider the leading term of
    \eqref{eq:blockwise-product-expansion}. Since
    \(\mathbf I_{g_1}^{t^{(1)}}\) has no newly frozen factor, write
    \[
        \mathbf I_{g_1}^{t^{(1)}}=[X^m*X_{(1)}^p*I_{(1)}^q]^t,
        \qquad m\in\mathbb Z^{I_{\mathrm f}},\quad
        p,q\in\mathbb N^{I_{\mathrm{uf}}^{(1)}}.
    \]
    As above, \(X^{m+p}\) commutes with all Laurent monomials
    of \(b_2\) up to the same power of \(v\). Thus
    \[
        [b_2*\mathbf I_{g_1}^{t^{(1)}}]^t
        =[X^m*X_{(1)}^p*b_2*I_{(1)}^q]^t.
    \]
    Since \(b_2\in\mathbf L\), by Lemma~\ref{substitution} again,  this product is \((\prec_t,\mathbf m)\)-unitriangular to \(\mathbf I^t\). All other terms  have degrees strictly
    below \(g\) and coefficients in \(\mathbf m\). The assertion follows.
\end{myproof}

        \begin{thm}[Theorem~\ref{thm:intro-triangular-basis-control-suppdim}]
        \label{thm:triangular-basis-control-suppdim}
        Assume that \(\mathcal B=\mathbf L\). Then:
        \begin{enumerate}
            \item \(\mathcal M_{\mathbf L}\) is
            \((\prec_t,\mathbf m)\)-unitriangular to \(\mathbf L\).
            \item For every \(L_g\in\mathbf L\), we have
            \[
                {L_g
                =
                M_g+
                \sum_{\deg^t(M_{g'})\prec_t\deg^t(M_g)}
                c_{g'}M_{g'},
                \qquad
                c_{g'}\in\mathbf m,\quad M_g,M_{g'}\in\mathcal M_{\mathbf L}.
                }\]
            Moreover, 
            {\(
            \operatorname{SuppDim}^t(M_{g'})
            <
            \operatorname{SuppDim}^t(M_g)
            =
            \operatorname{SuppDim}^t(L_g)
            \)
            } for every \(g'\) with \(c_{g'}\neq 0\).
        \end{enumerate}
    \end{thm}

    \begin{myproof}
    Let \(M=[b_2*b_1]^t\in\mathcal M_{\mathbf L}\).
    Since \(\mathbf I^t\) is
    \((\prec_t,\mathbf m)\)-unitriangular to \(\mathbf L\),
    Lemmas~\ref{lem:blockwise-substitution-split-standard}
    and~\ref{lem:unitriangular-composition} imply that
    \(M\) is \((\prec_t,\mathbf m)\)-unitriangular to
    \(\mathbf L\).

    By Lemma~\ref{lem:split-standard-monomial-compatible}, \(M_g\) and \(L_g\) have the same bidegree, hence the same support dimension. As in the proof of Theorem~\ref{thm:bipointed_k_basis}, each lower term in the expansion of \(M_g\) in \(\mathbf{L}\) has strictly smaller support dimension. By (1), its coefficient belongs to \(\mathbf{m}.\) Solving for \(L_g\) and proceeding by successive substitutions, we obtain a finite expansion in \(\mathcal M_{\mathbf L}\). Each lower coefficient in the inverse expansion is then a finite sum of products of elements of \(\mathbf{m}\), so it belongs to \(\mathbf{m}.\) Every resulting lower term still has strictly smaller support dimension. 
    \end{myproof}

    In the following Example~\ref{subsec:worked-gr27}, we compute the bar-invariant
    correction and illustrate the strict decrease in support dimension
    asserted by Theorem~\ref{thm:triangular-basis-control-suppdim}.
    On the same rank-four seed, Example~\ref{ex:gr27-blockwise-substitution}
    presents the cancellation of \(v^{-r_\lambda}\) and \(v^{r_\lambda}\)
    in Lemma~\ref{lem:blockwise-substitution-split-standard}
    with \(d_\lambda=f_3\) and \(r_\lambda=1\).

    \begin{eg}[An example from a double Bott--Samelson cell]
        \label{subsec:worked-gr27}
        Take the type $A_2$ signed word
        $\underline{\mathbf i}=(-1,1,2,2,1,2).$ At the level  of classical seeds, let
        $t=\sigma\mu_1\dot{\mathbf t}(\underline{\mathbf i}),$ where $\sigma=(3\,4)$.
        Appendix~\ref{app:gr27-seed-construction} gives its double
        Bott--Samelson construction, following
        \cite[Sections~6.1--6.3 and 7.1]{qin2023analogs}.
        We use $I_{\mathrm{uf}}=\{1,2,3,4\}$,
        $I_{\mathrm f}=\{5,6\}$, and $x_k=X_k(t)$.
        The principal quiver is $4\to3\to2\to1$.

        {Choose the compatible quantum pair}
        \begin{equation}\label{eq:gr27-compatible-pair}
            \tB=\begin{pmatrix}
                0&-1&0&0\\1&0&-1&0\\0&1&0&-1\\0&0&1&0\\
                0&-1&1&0\\0&0&-1&0
            \end{pmatrix},\qquad
            \Lambda=\begin{pmatrix}
                0&-1&0&-1&0&0\\
                1&0&0&0&0&0\\
                0&0&0&-1&0&0\\
                1&0&1&0&0&0\\
                0&0&0&0&0&0\\
                0&0&0&0&0&0
            \end{pmatrix}.
        \end{equation}
        Here $\tB^T\Lambda=(I_4\quad0_{4\times2}).$ %

        Take $I_{\mathrm{uf}}^{(1)}=\{1,2\}$ and
        $I_{\mathrm{uf}}^{(2)}=\{3,4\}$, so $b_{23}=-1$.
        Since $t$ is acyclic and skew-symmetric,
        $\mathcal A=\mathcal U$ by \cite[Theorem~7.5]{BerensteinZelevinsky05}.
        The triangular basis $\mathbf L$ of
        \cite[Theorem~3.1.3]{qin2019compare} contains all quantum cluster
        monomials and is common by \cite[Proposition~6.4.3]{qin2020dual},
        applied along mutation paths. Its frozen bases are given by
        Proposition~\ref{prop:intesection_basis}.

        In $t^{(1)}=\mathfrak f_{\{3,4\}}(t)$ and
        $t^{(2)}=\mathfrak f_{\{1,2\}}(t)$, the original frozen variables
        $x_5,x_6$ remain invertible. Let $D$ and $A$ be the variables produced
        at the final steps of mutations $(1,2)$ in $t^{(1)}$ and $(3,4)$ in
        $t^{(2)}$, respectively. Quantum mutation gives, in the $Y$-variables of $t$
        (cf. Example~\ref{ex_A2}),
        \begin{equation}\label{eq:gr27-factors}
            \begin{aligned}
                D&=X^{-f_2+f_5}+X^{-f_1-f_2+f_3}+X^{-f_1+f_3}
                  =X^{-f_2+f_5}\cdot\left(1+Y_2+Y_1\cdot Y_2\right),\\
                A&=X^{f_2-f_4+f_6}+X^{f_2-f_3-f_4+f_6}+X^{-f_3+f_5}
                  =X^{f_2-f_4+f_6}\cdot\left(1+Y_4+Y_3\cdot Y_4\right).
            \end{aligned}
        \end{equation}
        Thus $\deg^t D=d:=-f_2+f_5$, $\deg^t A=a:=f_2-f_4+f_6$,
        with support dimensions $e_1+e_2$ and $e_3+e_4$, respectively:
        both directions of each block occur.
        The same expansions give
        $\nu_3(D)=\nu_4(D)=\nu_1(A)=\nu_2(A)=0$,
        $\operatorname{pr}_{\{3,4\}}\deg^t D=0$, and
        $\operatorname{pr}_{\{1,2\}}\codeg^t A=0$.
        Hence $D\in\overline{\mathbf L^{(1),0}}$ and
        $A\in\overline{\mathbf L^{(2),0}}$, and
        $M=[A*D]^t=A*D$ since $\Lambda(a,d)=0$. In this example and the next, every ordered block product is a
        standard monomial since
        \(\widetilde{\mathcal M}_{\mathbf L}=\mathcal M_{\mathbf L}\).

        Mutate $t$ in directions $(1,4,3,2)$, with resulting mutable variables
        $(z_1,z_2,z_3,z_4)$. The normalized cluster monomials
        $U=x_5*z_2$ and $V=v^{-1}x_6*z_4*z_1$ belong to $\mathbf L$.
        Set $g=-f_4+f_5+f_6$ and $h=-f_1+f_5$. Then we have
        \begin{equation}\label{eq:gr27-first-correction}
            M=M_g=U+v^{-1}V=L_g+v^{-1}L_{g+\tB e_2},
        \end{equation}
        and direct expansion gives
        \[
            \begin{array}{c|c|c|c}
                &\deg^t&\codeg^t&\operatorname{SuppDim}^t\\\hline
                U&g&h&(1,1,1,1)\\
                V&g+\tB e_2&h-\tB e_3&(1,0,0,1).
            \end{array}
        \]
        Thus $\deg^t V\prec_t g$, $h\prec_t\codeg^t V$, and the lower term
        has strictly smaller support dimension, as in
        Theorem~\ref{thm:triangular-basis-control-suppdim}.
        Moreover, $z_1=x_1(\mu_1(t))$ and $z_4=x_4(\mu_4(t))$ are cluster
        variables of $t^{(1)}$ and $t^{(2)}$ with zero newly frozen valuations.
        Hence $V=[(x_6*z_4)*z_1]^t$ is also a split basis element, so
        $U=M-v^{-1}V$ is the bar-invariant correction of $M$ and
        $\overline M-M=(v-v^{-1})V\ne0$ realizes
        Proposition~\ref{prop:bar-triangular-split-basis}.
    \end{eg}

    \begin{eg}
        \label{ex:gr27-blockwise-substitution}
        In Example~\ref{subsec:worked-gr27}, take
        \[
            b_1:=x_2(\mu_2t)
            =X^{f_1-f_2+f_5}+X^{-f_2+f_3},\qquad b_2:=A.
        \]
        Their valuations vanish along the respective newly frozen directions,
        so $N:=[b_2*b_1]^t$ is a standard monomial.
        Choose the {injective cluster variables of the frozen seeds}
        along $(1,2)$ and $(3,4)$ and the {ambient injective cluster variables}
        $I_1,\ldots,I_4$ along $(1,2,3,4)$. All normalizations are at $t$.
        Writing $g_1,g_2$ for the degrees of $b_1,b_2$ and $h_2$ for the
        codegree of $b_2$, we have
        \[
            g_1=f_1-f_2+f_5,\qquad
            g_2=f_2-f_4+f_6,\qquad h_2=-f_3+f_5.
        \]

        The first-block inverse expansion is
        \[
            b_1=\mathbf I_{g_1}^{t^{(1)}}-v^{-1}x_3,\qquad
            \mathbf I_{g_1}^{t^{(1)}}=[x_1*D]^t=v^{-1}x_1*D.
        \]
        Its lower term has
        \[
            n_\lambda=e_1+e_2,\quad d_\lambda=f_3\ne0,\quad
            c_\lambda=-v^{-1},\quad I_{(1),\alpha(\lambda)}^t=1.
        \]
        Since $f_3-g_1=\tB n_\lambda$ and $h_2=g_2+\tB(e_3+e_4)$,
        the quantity $r_\lambda$ in
        Lemma~\ref{lem:blockwise-substitution-split-standard} equals $1$.
        Put $W:=[b_2*\mathbf I_{g_1}^{t^{(1)}}]^t$.
        The pairings $\Lambda(g_2,g_1)=0$,
        $\Lambda(g_2,\tB n_\lambda)=-1$, and $\Lambda(h_2,f_3)=0$ give
        \[
            [b_2*x_3]^t=v b_2*x_3,\qquad
            N=W-v^{-2}[b_2*x_3]^t.
        \]
        Thus degree normalization changes the lower coefficient from
        $-v^{-1}$ to $c_\lambda v^{-r_\lambda}=-v^{-2}$.
        Put $Q:=x_6*[x_2*x_4(\mu_4t)]^t$.
        The normalized localized cluster monomials $x_5,Q$ of
        $\mu_4(t^{(2)})$ have valuations $(0,0),(0,1)$ at the newly frozen
        vertices $1,2$, respectively. Thus $Q\in
        \overline{\mathbf L^{(2)}}\subseteq\mathbf L$ by
        Proposition~\ref{prop:intesection_basis}, and multiplication gives the
        codegree-normalized expansion
        \[
            v^{-1}[b_2*x_3]^t=\{b_2*x_3\}^t=x_5+v^{-1}Q,
            \qquad N=W-v^{-1}x_5-v^{-2}Q.
        \]

        The second-block {injective cluster variable} is not the ambient one:
        $b_2=I_4(t^{(2)})\ne I_4(t)$, since their degrees are $g_2$ and
        $-f_4+f_6$, respectively. The ambient expansion is
        $b_2=\mathbf I_{g_2}^t-v^{-1}I_1$.
        Substitution and multiplication give
        \[
            N=\mathbf I_{g_1+g_2}^t+v^{-1}\mathbf I_{f_3-f_4+f_6}^t
            -v^{-2}D-v^{-1}x_5.
        \]
        Here $D=\mathbf I_{\deg^t D}^t$ and $x_5=\mathbf I_{f_5}^t$, and
        \[
            \begin{aligned}
                (f_3-f_4+f_6)-(g_1+g_2)&=\tB e_2,\\
                \deg^t D-(g_1+g_2)&=\tB(e_2+e_3+e_4),\\
                f_5-(g_1+g_2)&=\tB(e_1+e_2+e_3+e_4).
            \end{aligned}
        \]
        Every lower degree is therefore strictly below $g_1+g_2$, and every
        lower coefficient lies in $\mathbf m$, as asserted by
        Lemma~\ref{lem:blockwise-substitution-split-standard}.
        Appendix~\ref{app:gr27-blockwise-substitution-calculation} gives the
        Laurent expansions and intermediate products.
    \end{eg}

    Proposition~\ref{prop:bar-triangular-split-basis} and
    Theorem~\ref{thm:triangular-basis-control-suppdim} demonstrate that the common
    triangular basis \(\mathbf{L}\) is the Kazhdan--Lusztig-type basis associated with the split basis \(\mathcal M_{\mathbf L}\).

    \begin{cor}[Kazhdan--Lusztig-type characterization]
    \label{cor:KL-characterization-from-split}
    Let \(\mathcal M_{\mathbf L}=\{M_g\mid g\in M^\circ(t)\}\). Then for each
    \(g\in M^\circ(t)\), \(L_g\) is the unique bar-invariant element
    of \(\mathcal U\) of the form
    \[
        M_g+
        \sum_{\substack{
            g'\prec_t g\\
            \operatorname{SuppDim}^t M_{g'}<
            \operatorname{SuppDim}^t M_g
        }}
        c_{g'}M_{g'},
        \qquad c_{g'}\in\mathbf m.
    \]
    \end{cor}

    \begin{myproof}
        Existence follows from Theorem~\ref{thm:triangular-basis-control-suppdim}. It remains to prove uniqueness. Suppose that \(C_g\) is another element satisfying the
        conditions above. Then
        \(
        D:=C_g-L_g
        \)
        is bar-invariant and has an expansion
        \(
        D=\sum_{g'} d_{g'}M_{g'},
        d_{g'}\in\mathbf m,
        \)
        where every \(M_{g'}\) with \(d_{g'}\neq 0 \) satisfies
        \(g'\prec_t g\) and
        \(\operatorname{SuppDim}(M_{g'})<\operatorname{SuppDim}(M_g)\).
        If \(D\neq0\), choose an appearing term \(M_{g'_0}\) whose support
        dimension is maximal among the finitely
        many appearing support dimensions.
        Let \(a_{h,g'}\) denote the coefficient of \(M_h\) in
    \(\overline{M_{g'}}\). Then the
    coefficient of \(M_{g'_0}\) in \(\overline D\) is
    \(
    \sum_{g'} \overline{d_{g'}}\,a_{g'_0,g'}\).
      
    By Proposition~\ref{prop:bar-triangular-split-basis},
    \(a_{g',g'}=1\), and for \(h\ne g'\), the condition \(a_{h,g'}\ne0\)
    implies \(\operatorname{SuppDim}(M_h)<\operatorname{SuppDim}(M_{g'})\).
    By maximality of \(\operatorname{SuppDim}(M_{g'_0})\), we therefore have
    \(a_{g'_0,g'}=\delta_{g'_0,g'}\) whenever \(d_{g'}\ne0\). Hence the
    coefficient of \(M_{g'_0}\) in \(\overline D\) is
    \(
    \sum_{g'} \overline{d_{g'}}\,a_{g'_0,g'}
    = \overline{d_{g'_0}}.
    \)
        Since \(D\) is bar-invariant, we get
        \(
        d_{g'_0}=\overline{d_{g'_0}}.
        \)
        But \(d_{g'_0}\in\mathbf m\), while
        \(\mathbf m\cap\overline{\mathbf m}=0\). Hence \(d_{g'_0}=0\), a
        contradiction. Therefore \(D=0\), and \(C_g=L_g\).
    \end{myproof}

    \subsection{Comparison with the Berenstein--Zelevinsky basis}

    Fix a quantum seed \(t\). After relabeling, write
    \(I=\{1,\ldots,m\}\) and
    \(I_{\mathrm{uf}}=\{1,\ldots,n\}\).
    Assume that its principal part $B = B(t)$ is acyclic; that is, there exists a total order $\triangleleft$ on the set of vertices $\{1, \ldots, n\}$ such that $b_{ij} \leq 0$ whenever $i \triangleleft j$. In this case, we say that $t$ is an \emph{acyclic seed}. We write $j\triangleright i$ when $i\triangleleft j$.

    {A vertex \(j\in I_{\mathrm{uf}}\) is a \emph{source}
    (respectively, a \emph{sink}) of the principal part of \(t\) if
    \(b_{jk}\geq0\) (respectively, \(b_{jk}\leq0\)) for every
    \(k\in I_{\mathrm{uf}}\setminus\{j\}\). With our convention that
    \(b_{ij}>0\) corresponds to an arrow \(i\to j\), a
    \(\triangleleft\)-maximal vertex is a source, and a
    \(\triangleleft\)-minimal vertex is a sink. Note that the converses need not
    hold for a fixed compatible total order.}

    For any \(1 \leq k \leq n\), let \(b_k = \widetilde{B} e_k\) denote the \(k\)-th column of \(\widetilde{B}\). Let \(S_k = S_k(t)\) denote the quantum cluster variable \(X_k(\mu_k t)\). Note that \(S_k = X^{-f_k + [-b_k]_+} \cdot (1 + Y_k)\), and hence \(\deg S_k = -f_k + [-b_k]_+\).

    For each \(a\in\mathbb Z^m\), the normalized standard monomial \(E_a\) of Berenstein and Zelevinsky is given by
    \[
        E_a
        =
        \left[
        \prod_{n<j\le m}X_j^{a_j}
        *
        \prod_{1\le k\le n}X_k^{[a_k]_+}
        *
        \prod_{1\le k\le n}^{\triangleleft}S_k^{[-a_k]_+}
        \right].
    \]
    {Here the last factor is taken in increasing
    \(\triangleleft\)-order.} We refer to the elements \(E_a\) as
    \emph{BZ standard monomials}.

    Following \cite{BerensteinZelevinsky2012}, set
    \(
    r(a):=\sum_{k=1}^{n}[-a_k]_+.
    \)
    We use the BZ order
    \(
    a'\prec_{\mathrm{BZ}} a
    \quad\Longleftrightarrow\quad
    r(a')<r(a).
    \)

    \begin{dfn}
        Let \(t\) be an acyclic quantum seed. The Berenstein--Zelevinsky acyclic
        triangular basis associated with \(t\) is the basis
        \(
        C^t=\{C_a^t\mid a\in\mathbb Z^m\}
        \)
        such that each \(C_a^t\) is bar-invariant and
        \[
            C_a^t
            =
            E_a+\sum_{a'\prec_{\mathrm{BZ}}a}c_{a,a'}E_{a'},
            \qquad
            {c_{a,a'}\in v\mathbb Z[v]},
        \]
        where \(E_a\) denotes the BZ standard monomial.
        We call \(C^t\) the BZ basis.
    \end{dfn}

    Since \(C_a^t\) is bar-invariant, applying the bar involution gives
    \[
        C_a^t
        =
        \overline{E_a}
        +
        \sum_{a'\prec_{\mathrm{BZ}}a}\overline{c_{a,a'}}\,\overline{E_{a'}},
        \qquad
        {\overline{c_{a,a'}}\in v^{-1}\mathbb Z[v^{-1}]}.
    \]
    Thus \(C^t\) is {\((\prec_{\mathrm{BZ}},\mathbf m)\)-unitriangular to
    \(\{\overline{E_a}\}\), where}
    \[
        \overline{E_a}
        =
        \left[
        \prod_{1\le k\le n}^{\triangleright} S_k^{[-a_k]_+}
        *
        \prod_{1\le k\le n}X_k^{[a_k]_+}
        *
        \prod_{n<j\le m}X_j^{a_j}
        \right],
    \]
    where the first product is taken in decreasing \(\triangleleft\)-order.
    {{\color{black}For every acyclic seed \(t\), each \(C_a^t\) is
    \((\prec_t,\mathbf m)\)-unitriangular to the family \(\{\overline{E_{a'}}\}\); see}
    \cite[Lemma~3.1.1]{qin2019compare}.}

    \begin{eg}
    Consider the seed of type \(A_2\) from Example~\ref{ex_A2}.
    For \(a=(a_1,a_2,a_3)\in\mathbb Z^3\), the bar involution sends
    the BZ standard monomial \(E_a\) to
    \[
    \overline{E_a}
    =\left[
        S_2^{[-a_2]_+}*S_1^{[-a_1]_+}
        *X_1^{[a_1]_+}*X_2^{[a_2]_+}*X_3^{a_3}
    \right].
    \]
    In particular, for \(a=(-1,-1,0)\), the computation in
    Example~\ref{ex_A2} gives
    \[
    E_a=[S_1*S_2]=X_3\cdot I_2+v,
    \qquad
    \overline{E_a}=[S_2*S_1]=X_3\cdot I_2+v^{-1}.
    \]
    \end{eg}

    {For a fixed quantum cluster algebra, the BZ basis is independent
    of the acyclic seed and the compatible acyclic order by
    \cite[Theorem~1.6]{BerensteinZelevinsky2012}. Therefore, we denote this basis by \(C\).}

    Relabel the unfrozen vertices so that the chosen acyclic order is the usual order. Thus \(b_{ij}\leq0\) whenever \(i<j\).
    For \(1\le a\le b\le n\), set
    \(
    I_{[a,b]}:=\{a,a+1,\ldots,b\}.
    \) We define
    \(
    t^{[a,b]}
    :=
    \mathfrak f_{I_{\mathrm{uf}}\setminus I_{[a,b]}}(t),
    \)
    that is, \(t^{[a,b]}\) is obtained from \(t\) by freezing all unfrozen
    vertices outside \(I_{[a,b]}\). Its remaining unfrozen vertices are exactly
    \(I_{[a,b]}\). When \(t\) is skew-symmetric, the principal part of
    \(t^{[a,b]}\) is the full subquiver on \(I_{[a,b]}\); the other originally
    unfrozen vertices remain in the ice quiver as frozen vertices. Denote the
    corresponding upper cluster algebra by
    \(
    \mathcal U_{[a,b]}:=\mathcal U(t^{[a,b]}).
    \)

    Assume that \(\mathcal U\) admits the common triangular basis  \(\mathbf L\).
    Since an acyclic seed is injective-reachable, \cite[Theorem~3.17]{qin2023analogs} implies that \(\mathcal U_{[a,b]}\) has the common triangular basis
    \(
    \mathbf L_{[a,b]}
    :=\mathfrak f_{I_{\mathrm{uf}}\setminus I_{[a,b]}}(\mathbf L)
    =
    \{L_g^{[a,b]}\mid g\in M^\circ(t^{[a,b]})\}.
    \)
    Similarly, we define the interval partial compactification by
    \[
        \overline{\mathcal U}_{[a,b]}
        :=
        \bigl\{Z\in\mathcal U_{[a,b]}\bigm|
        \nu_j(Z)\geq0\text{ for every }
        j\in I_{\mathrm{uf}}\setminus I_{[a,b]}\bigr\},
    \]
    and set
    \(
    \overline{\mathbf L}_{[a,b]}
    :=
    \mathbf L_{[a,b]}\cap \overline{\mathcal U}_{[a,b]}.
    \)
    We write \(L_g^{[a,b]}\), or \(\ell_{[a,b]}\), for an element of \(\overline{\mathbf L}_{[a,b]}\).

    For an interval vertex set $J=I_{[a,b]}$, we adopt the following notation for convenience:
    \[
        {t^J:=t^{[a,b]},\qquad
        \mathcal U_J:=\mathcal U_{[a,b]},\qquad
        \mathbf L_J:=\mathbf L_{[a,b]},\qquad
        \overline{\mathbf L}_J:=\overline{\mathbf L}_{[a,b]}.
        }\]

    {For degrees \(g,g'\in M^\circ(t^J)=M^\circ(t)\), write
    \[
        g'\preceq_J g
        \quad\Longleftrightarrow\quad
        g'=g+\widetilde Bn
        \quad\text{for some }n\in\mathbb N^J,
    \]
    and write \(g'\prec_Jg\) when \(g'\preceq_Jg\) and \(g'\neq g\).
    This is precisely the dominance order of the interval seed \(t^J\),
    viewed in the common ambient lattice. For \(J=I_{[a,b]}\), we also use
    the notation \(\preceq_{[a,b]}\) and \(\prec_{[a,b]}\).}

    \begin{lem}
        \label{lem:interval-expansion-partial-compactification}
        \label{cor:interval-partial-compactification-basis}
        Let \(J=I_{[a,b]}\). If \(Z\in\overline{\mathcal U}_{[a,b]}\) has a finite basis
            expansion
            \[
                Z=\sum_s c_sL_s,\qquad c_s\in\mathbb K,\quad L_s\in\mathbf L_J,
            \]
            then every \(L_s\) with \(c_s\neq 0\) belongs to \(\overline{\mathbf L}_J\). Moreover, \(\overline{\mathbf L}_J\) is a \(\mathbb K\)-basis of
            \(\overline{\mathcal U}_{[a,b]}\).
    \end{lem}
    
    \begin{myproof}
    We may assume \(Z\neq0\). Let \(S=\{s\mid c_s\neq0\}\) be the finite support of the expansion. In what follows, \(r\) and \(s\) range over \(S\). Fix \(j\in I_{\mathrm{uf}}\setminus J\). Suppose first that \(j>b\). Then \(b_{jk}\ge0\) for every
    \(k\in J\), so \(t^J\) is \(j\)-optimized. Put
    \(g_s=\deg^{t^J}L_s\). By Lemma~\ref{lem:valuation-optimized},
    \(\nu_j(L_s)=(g_s)_j\). Set \(m=\min_{s\in S}(g_s)_j\), and
    choose \(g_r\) maximal among the
    degrees satisfying this minimum condition. If \(X(t^J)^{g_r}\) occurs in
    \(L_s\), then pointedness gives \(g_r\preceq_J g_s\), while
    \(
        m\le (g_s)_j=\nu_j(L_s)\le (g_r)_j=m.
    \)
    Hence \(g_s=g_r\) by the choice, and \(s=r\) since the degrees
    are distinct. Thus \(X(t^J)^{g_r}\) occurs in \(Z\) with
    coefficient \(c_r\ne0\), and
    \(
        \nu_j(Z)=m=\min_{s\in S}\nu_j(L_s).
    \)
    Since \(\nu_j(Z)\ge0\), every \(L_s\) has nonnegative \(j\)-valuation.
    
    Suppose now that \(j<a\). Then \(b_{jk}\le0\) for every
    \(k\in J\), so \(t^J\) is \(j\)-inverse optimized. By
    Remark~\ref{rem:weak-copointedness}, the elements of
    \(\mathbf L_J\) are  weakly compatibly copointed in
    \(t^J\). Thus
    Proposition~\ref{prop:inverse-optimized-intersection-basis}
    shows that 
    \( \mathbf{L}_J \cap \{Y\in\mathcal U_J\mid \nu_j(Y)\ge0\}\) is a basis of \(\{Y\in\mathcal U_J\mid \nu_j(Y)\ge0\}\). 
    Uniqueness of the \(\mathbf L_J\)-expansion therefore forces  \(\nu_j(L_s)\ge0\) for all
    \(s\in S\). Thus we have shown that \(\overline{\mathbf L}_J\) spans
    \(\overline{\mathcal U}_{[a,b]}\). It is linearly independent
    as a subset of \(\mathbf L_J\).
    \end{myproof}

    \begin{lem}
        \label{lem:rank-one-filtered-multiplication}
        {Let \(2\leq k\leq n\), \(J=I_{[1,k-1]}\), and
        \(J'=I_{[1,k]}\). Set
        \[
            F_k=[S_k^r*X_k^s]^t,\qquad
            \gamma_k=\deg^t(F_k),\qquad
            r,s\in\mathbb N,\quad rs=0.
        \]
        Let \(L_g,L_{g'}\in\overline{\mathbf L}_{J}\) satisfy
        \(\nu_k(L_g)=0\) and \(g'\preceq_J g\). Then
        \[
            v^{\Lambda(\gamma_k,g'-g)}[F_k*L_{g'}]^t
            \in
            \sum_{\eta\preceq_{J'}\gamma_k+g'}
            \mathbb Z[v^{-1}]\,L_\eta,
            \qquad L_\eta\in\overline{\mathbf L}_{J'}.
        \]
        Moreover, \([F_k*L_g]^t\) is
        \((\prec_{J'},\mathbf m)\)-unitriangular to
        \(\overline{\mathbf L}_{J'}\), with leading degree
        \(\gamma_k+g\).}
    \end{lem}

    \begin{myproof}
        By the definition of \(\preceq_J\), write \(g'=g+\widetilde Bn\), with
        \(n\in\mathbb N^J\). Recall that the positive integers \(d'_i\) are
        the diagonal entries of \(D'\) in Remark~\ref{rem: compatibility condition}.
        Since \(k\) is optimized in the frozen
        interval seed \(t^J\), Lemma~\ref{lem:valuation-optimized} gives
        \(g_k=\nu_k(L_g)=0\) and
        \[
            d:=\nu_k(L_{g'})=g'_k-g_k
            =\sum_{i<k}\widetilde b_{ki}n_i\geq0.
        \]
        If \(F_k=X_k^s\), compatibility gives
        \(\Lambda(\gamma_k,g'-g)=0\). If \(F_k=S_k^r\), then
        \(\gamma_k=r(-f_k+[-\widetilde Be_k]_+)\). The source condition for
        \(k\) in the principal part of the interval seed \(t^{J'}\), together with
        \(d'_i\widetilde b_{ik}=-d'_k\widetilde b_{ki}\) gives
        \[
            \Lambda(\gamma_k,g'-g)
            =-\sum_{i<k}d'_i(\gamma_k)_in_i
            =-r d'_k\sum_{i<k}\widetilde b_{ki}n_i
            =-r d'_k d.
        \]

        The decomposition \(J'=J\sqcup\{k\}\) is a triangular extension. Since
        \(L_{g'}\in\overline{\mathbf L}_J\), by Proposition~\ref{prop:intesection_basis}, we can view \(L_{g'}\) as an
        element of \(\mathbf L_{J'}\).

        If \(F_k=X_k^s\), then \(F_k\) is a quantum cluster monomial in \(t^{J'}\). By Lemma~\ref{lem:normalized-cluster-monomial-multiplication}, \([X_k^s*L_{g'}]^t\) has a finite \((\prec_{J'},\mathbf m)\)-unitriangular expansion into  \(\mathbf{L}_{J'}\). In particular, all its coefficients belong to \(\mathbb Z[v^{-1}]\).

        If \(F_k=S_k^r\), the case \(r=0\) was covered above.
        Let \(t_k:=\mu_k(t^{J'})\). We have already shown that
        \(L_{g'}\in\mathbf L_{J'}\) and \((g')_k=d\geq0\).
        By Lemma~\ref{lem:degree-normalization-single-mutation} applied to \(t^{J'}\), we have
        \[
            v^{\Lambda(\gamma_k,g'-g)}[S_k^r*L_{g'}]^t
            =v^{-rd'_kd}[S_k^r*L_{g'}]^{t^{J'}}
            =[S_k^r*L_{g'}]^{t_k}
            \in\operatorname{span}_{\mathbb Z[v^{-1}]}\mathbf L_{J'}.
        \]

    In both cases, \([F_k*L_{g'}]^t\) is pointed at \(\gamma_k+g'\).
    Thus each \(L_\eta\) occurring in its \(\mathbf L_{J'}\)-expansion
    satisfies \(\eta\preceq_{J'}\gamma_k+g'\).
    
    Notice that \(\nu_i(F_k)=0\) for all \(i\in I_{\mathrm{uf}}\setminus\{k\}\)
    in the seed \(t^{[k,k]}\). This is clear for \(X_k^s\).
    For \(S_k^r\), it follows from
    \[
    \nu_i(S_k)=\min\{[-\widetilde b_{ik}]_+,
                 [\widetilde b_{ik}]_+\}=0.
    \]
    In particular, for \(k<j\leq n\) we have
    \(\nu_j([F_k*L_{g'}]^t)=\nu_j(L_{g'})\geq 0\).
    By Lemma~\ref{lem:interval-expansion-partial-compactification},
    all the terms belong to \(\overline{\mathbf L}_{J'}\).
    This proves the first assertion.
    
    Now take \(g'=g\). As a cluster monomial in \(t^{[k,k]}\) or
    \(\mu_k t^{[k,k]}\), \(F_k\) belongs to \(\mathbf L_{[k,k]}\),
    hence to \(\overline{\mathbf L}_{[k,k]}\) by the above calculation.
    Since \(\nu_i(F_k)=0\) for \(i\in J\) and \(\nu_k(L_g)=0\), we can
    apply Theorem~\ref{thm:triangular-basis-control-suppdim}(1) to
    \(J'=J\sqcup\{k\}\). Thus \([F_k*L_g]^t\) is
    \((\prec_{J'},\mathbf m)\)-unitriangular to \(\mathbf L_{J'}\),
    with leading degree \(\gamma_k+g\). The first assertion and
    uniqueness of the expansion give the desired decomposition into
    \(\overline{\mathbf L}_{J'}\).
    \end{myproof}

    \begin{rem}
        We point out that the scalar in Lemma~\ref{lem:rank-one-filtered-multiplication}
        is essential. In Example~\ref{ex_A2}, take \(k=2\),
        \(L_g=X_3\), and \(L_{g'}=X_2\). Then
        \([S_2*X_2]^t=X_1+vX_3\), which is not a
        \(\mathbb Z[v^{-1}]\)-linear expansion of elements of \(\mathbf L\), whereas
        \(\Lambda(\deg^tS_2,g'-g)=-1\) and
        \(v^{-1}[S_2*X_2]^t=v^{-1}X_1+X_3\).
    \end{rem}

    \begin{thm}[Theorem~\ref{thm:BZ-common-triangular-coincidence}]\label{thm:coincide-bz-qin}
    Let \(t\) be a quantum seed whose principal part \(B(t)\) is acyclic. Then the Berenstein--Zelevinsky triangular basis \(C\)
    coincides with the common triangular
    basis \(\mathbf L\) of \(\mathcal U(t)\).
    \end{thm}

    \begin{myproof}
        Since \(t\) is acyclic, the quantum cluster algebra \(\mathcal A(t)\)
        coincides with its upper cluster algebra \(\mathcal U(t)\) by
        \cite[Theorem~7.5]{BerensteinZelevinsky05}.
        The existence of the common triangular basis \(\mathbf L\)
        follows from \cite{qin2020dual}.
        It suffices to prove that every \(\overline{E_a}\) is \((\prec_t,\mathbf m)\)-unitriangular to \(\mathbf L\). Indeed, {by \cite[Lemma 3.1.1]{qin2019compare}, }\(C_a\) is bar-invariant and  {\((\prec_t,\mathbf m)\)}-unitriangular to  {the family \(\{\overline{E_{a'}}\}\). Composing this transition with the claimed \((\prec_t,\mathbf m)\)-unitriangular transition from \(\{\overline{E_{a'}}\}\) to \(\mathbf L\) gives
        }\[
            {C_a=L_g+\sum_{g'\prec_t g}c_{g'}L_{g'},\qquad c_{g'}\in\mathbf m.}
        \]
        Since \(C_a\) and all \(L_{g'}\) are bar-invariant, applying the bar involution gives \(c_{g'}=\overline{c_{g'}}\). But \(\mathbf m\cap \overline{\mathbf m}=0\). Hence all \(c_{g'}\) vanish and \(C_a=L_g\).

        It remains to prove the unitriangularity of \(\overline{E_a}\). Write
        \[
            \overline{E_a}
            =
            \left[
            \prod_{1\leq k\leq n}^{\triangleright} S_k^{[-a_k]_+}
            *
            \prod_{1\leq k\leq n}^{\triangleright} X_k^{[a_k]_+}
            *
            \prod_{n<j\leq m} X_j^{a_j}
            \right]^t,
        \]
        where the products over \(1\leq k\leq n\) are taken in decreasing acyclic order. For each \(k\), set \(F_k:=[S_k^{[-a_k]_+}*X_k^{[a_k]_+}]^t\). Since one of the two exponents \([-a_k]_+\) and \([a_k]_+\) is zero, \(F_k\) is a rank-one basis element in \(\overline{\mathbf L}_{[k,k]}\).

        For \(1\leq k\leq n\), define \(P_k:=[F_k*F_{k-1}*\cdots *F_1]^t\). We prove by induction on \(k\) that \(P_k\) is \((\prec_{[1,k]},\mathbf m)\)-unitriangular to \(\overline{\mathbf L}_{[1,k]}\). The case \(k=1\) is trivial. Assume we already have
        \begin{equation}\label{eqref_reduction}
            P_{k-1}=L_g+\sum_{g'\prec_{[1,k-1]} g}c_{g'}L_{g'},\qquad
            c_{g'}\in\mathbf m,\qquad
            L_g,L_{g'}\in\overline{\mathbf L}_{[1,k-1]}.
        \end{equation}

    We claim that \(\nu_k(L_g)=0\). Indeed, by \eqref{eqref_reduction}, both \(P_{k-1}\)
    and \(L_g\) are pointed at \(g\) in
    \(t^{[1,k-1]}\).
    Since \(k\) is optimized in this seed,
    Lemma~\ref{lem:valuation-optimized} gives
    \[
    \nu_k(L_g)=g_k=\nu_k(P_{k-1})=0,
    \]
    where the last equality follows from
    \(\nu_k(F_i)=0\) for all \(i<k\).

        Now multiply the expansion~\eqref{eqref_reduction} by \(F_k\). Put \(\gamma_k:=\deg^t(F_k)\). Since the leading term is \(F_k*L_g\), we obtain
        \[
            {P_k=[F_k*L_g]^t+\sum_{g'\prec_{[1,k-1]} g}c_{g'}
            v^{\Lambda(\gamma_k,g'-g)}[F_k*L_{g'}]^t.}
        \]
        Put \(h=\gamma_k+g\). Since \(\nu_k(L_g)=0\),
        Lemma~\ref{lem:rank-one-filtered-multiplication} shows that
        \([F_k*L_g]^t\) is
        \((\prec_{[1,k]},\mathbf m)\)-unitriangular to
        \(\overline{\mathbf L}_{[1,k]}\) with leading term \(L_h\).
        
        For each \(g'\prec_{[1,k-1]}g\) occurring in
        \eqref{eqref_reduction}, the same lemma gives a finite expansion of
        \[
        v^{\Lambda(\gamma_k,g'-g)}[F_k*L_{g'}]^t
        \]
        in \(\overline{\mathbf L}_{[1,k]}\) with coefficients in
        \(\mathbb Z[v^{-1}]\).
        Every degree \(\eta\) occurring in this expansion satisfies
        \[
        \eta\preceq_{[1,k]}\gamma_k+g'
        \prec_{[1,k]}\gamma_k+g=h.
        \]
        Since \(c_{g'}\in\mathbf m\) and
        \(\mathbb Z[v^{-1}]\mathbf m\subseteq\mathbf m\),
        it follows that \(P_k\) is
        \((\prec_{[1,k]},\mathbf m)\)-unitriangular to
        \(\overline{\mathbf L}_{[1,k]}\).
        This completes the induction.

        To collect the \(S_i\)-factors on the left in \(P_n\),
        it suffices to move \(S_i\) past \(X_j\) for \(i<j\).
        These two variables \(q\)-commute since they belong to
        the same cluster of \(\mu_i t\).
        Hence, after degree normalization, we obtain
        \[
        P_n=
        \left[
        \prod_{1\leq k\leq n}^{\triangleright}S_k^{[-a_k]_+}
        *
        \prod_{1\leq k\leq n}^{\triangleright}X_k^{[a_k]_+}
        \right]^t.
        \]
        
    By the above induction, \(P_n\) is
    \((\prec_t,\mathbf m)\)-unitriangular to
    \(\overline{\mathbf L}_{[1,n]}=\mathbf L\).
    The factor-through property then implies that
    \(\overline{E_a}\) is
    \((\prec_t,\mathbf m)\)-unitriangular to \(\mathbf L\)
    after multiplication by the original frozen Laurent monomial
    \(\prod_{n<j\leq m}X_j^{a_j}\) and degree normalization.
    \end{myproof}

    \begin{rem} 
    At each induction step of the above proof,
    Lemma~\ref{lem:rank-one-filtered-multiplication} applies
    Theorem~\ref{thm:triangular-basis-control-suppdim}(1) to the
    leading term. The basis elements in lower terms, however, might not
    satisfy the valuation-zero conditions. Instead, the lemma
    provides finite expansions of the weighted products
    \(
    v^{\Lambda(\gamma_k,g'-g)}[F_k*L_{g'}]^t
    \)
    in \(\mathbf{L}\), with coefficients in
    \(\mathbb Z[v^{-1}]\) and with all occurring degrees strictly
    dominated by \(\gamma_k+g\).
    \end{rem}

    \appendix
    \begingroup\color{black}
\section{Supplementary details for the worked examples}
\label{app:worked-example-details}

\subsection{Supplementary details for the \(A_2\) example}
\label{app:a2-details}

{We use the initial quantum seed \(t_0\), its quiver \(Q\), and the
notation \(X_i,Y_i,S_i,I_i,P_i\) of Example~\ref{ex_A2}. The original frozen
variable \(X_3\) is invertible.}

\subsubsection{Module labels and the Auslander--Reiten quiver}

        Consider the unfrozen part of the quiver in {Figure~\ref{fig_A2_coe}}, i.e., the subquiver $Q_{\textup{uf}}$ of $Q$ of type $A_2$. {\color{black}Figure~\ref{fig:overall} shows the Auslander--Reiten quiver of {the category of finite-dimensional \(\C\)-representations of \(Q_{\mathrm{uf}}^{\mathrm{op}}\)}; see \cite{crawleyboevey1992lectures}.} {Note that \(P_2=S_2\), \(I_1=S_1\), and \(P_1=I_2\), where \(P_i,I_i,S_i\) denote, respectively, the indecomposable projective, injective, and simple modules at vertex \(i\), for \(i=1,2\).}

        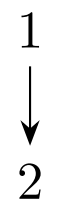

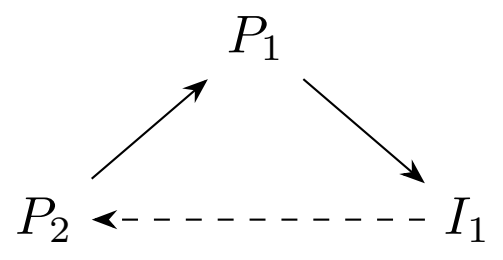
\begin{figure}[ht]
            \centering

            \begin{subfigure}[t]{.35\textwidth}
                \centering
                \begin{tikzpicture}[>=Stealth]
                    \node (v1) at (0,1.0) {$1$};
                    \node (v2) at (0,0.0) {$2$};
                    \draw[->] (v1) -- (v2);
                \end{tikzpicture}
                \caption{\(Q_{\mathrm{uf}}^{\mathrm{op}}\)}
            \end{subfigure}
            \begin{subfigure}[t]{.35\textwidth}
                \centering
                \begin{tikzpicture}[>=Stealth]
                    \node (P1) at (0,1.2) {$P_1$};
                    \node (P2) at (-1.4,0) {$P_2$};
                    \node (I1) at ( 1.4,0) {$I_1$};

                    \draw[->] (P2) -- (P1);
                    \draw[->] (P1) -- (I1);

                    \draw[dashed,->] (I1) -- node[below] {} (P2);
                \end{tikzpicture}
                \caption{The AR quiver of \(\mathrm{Rep}\,Q_{\mathrm{uf}}^{\mathrm{op}}\)}
                \label{ar_quiver}
            \end{subfigure}

            \caption{The quiver \(Q_{\mathrm{uf}}^{\mathrm{op}}\) and the Auslander--Reiten quiver of \(\mathrm{Rep}\,Q_{\mathrm{uf}}^{\mathrm{op}}\).}
            \label{fig:overall}
        \end{figure}

{At \(v=1\), the Caldero--Chapoton correspondence labels the
non-initial cluster variables by the indecomposable modules above; see
\cite{CalderoChapoton06,CalderoKeller06,CalderoKeller08,Palu08a,Keller12}.
These module names serve as labels for the corresponding quantum cluster
variables. The quantum Laurent expansions displayed in Example~\ref{ex_A2}
are computed directly from the exchange relations, without invoking a
quantum cluster-character formula.}

\subsubsection{The full calculation for the product of the squares}
\label{app:a2-squares}

The powers of \(S_1,S_2,I_2\) below are twisted product powers while products in \(F_{22}\) are
commutative Laurent products. The degree-normalized product is
        \begin{equation*}
            \begin{aligned}
                [S_2^2*S_1^2]
                &= v^{-\Lambda\!\bigl(2(f_1-f_2),\,2(-f_1+f_3)\bigr)}\,(S_2^2*S_1^2) = X^{-2f_2+2f_3}\cdot F_{22}(Y_1,Y_2),
            \end{aligned}
        \end{equation*}
        where
        \[
            \begin{aligned}
                F_{22}(Y_1,Y_2):={}&
                1+(v^{-1}+v^{-3})Y_1+v^{-4}Y_1^2 + (v+v^{-1})Y_2 + (v+2v^{-1}+v^{-3})Y_1\!\cdot\!Y_2 \\
                &+ (v^{-1}+v^{-3})Y_1^2\!\cdot\!Y_2+Y_2^2+(v+v^{-1})Y_1\!\cdot\!Y_2^2+Y_1^2\!\cdot\!Y_2^2.
            \end{aligned}
        \]
{Thus the final identity in Example~\ref{ex_A2} is}
        \[
            [S_2^{2}*S_1^{2}]
            =
            X_3^{2}\cdot I_2^{2}
            +\bigl(v^{-1}+v^{-3}\bigr)\,X_3\cdot I_2
            +v^{-4}.
        \]

\subsubsection{The freezing operator in the \(A_2\) example}
\label{app:a2-freezing}

{Figure~\ref{Freezing operator} illustrates
Example~\ref{ex:A2-freezing-operator}. The left part shows the initial
seed \(t=t_0\), and the right part shows the seed after freezing vertex
\(2\). For \(Z=I_2\), the freezing operator retains only the leading
Laurent monomial \(X^{-f_2}\).}

\begin{figure}[htbp]
            \centering
            \begin{subfigure}{0.35\textwidth} %
                \centering
                \tikzset{every picture/.style={line width=0.75pt}} %

                \tikzset{every picture/.style={line width=0.75pt}} %

                \begin{tikzpicture}[x=0.75pt,y=0.75pt,yscale=-1,xscale=1]

                    \draw    (123.2,173.6) -- (123.1,141.6) -- (123.01,117) ;
                    \draw [shift={(123,115)}, rotate = 89.78] [color={rgb, 255:red, 0; green, 0; blue, 0 }  ][line width=0.75]    (10.93,-3.29) .. controls (6.95,-1.4) and (3.31,-0.3) .. (0,0) .. controls (3.31,0.3) and (6.95,1.4) .. (10.93,3.29)   ;
                    \draw    (181.37,167.24) -- (170.01,175.36) -- (155.98,186.31) -- (147.8,192.4) ;
                    \draw [shift={(146.2,193.6)}, rotate = 323.29] [color={rgb, 255:red, 0; green, 0; blue, 0 }  ][line width=0.75]    (10.93,-3.29) .. controls (6.95,-1.4) and (3.31,-0.3) .. (0,0) .. controls (3.31,0.3) and (6.95,1.4) .. (10.93,3.29)   ;
                    \draw  [fill={rgb,255:red,65;green,159;blue,232}  ,fill opacity=1 ] (187,131) -- (209.2,131) -- (209.2,157.6) -- (187,157.6) -- cycle ;

                    \draw    (144.2,98.6) -- (180.61,126.39) ;
                    \draw [shift={(182.2,127.6)}, rotate = 217.35] [color={rgb, 255:red, 0; green, 0; blue, 0 }  ][line width=0.75]    (10.93,-3.29) .. controls (6.95,-1.4) and (3.31,-0.3) .. (0,0) .. controls (3.31,0.3) and (6.95,1.4) .. (10.93,3.29)   ;

                    \draw  [color=black  ,draw opacity=1 ][fill={rgb,255:red,255;green,77;blue,61}  ,fill opacity=1 ]  (123.1, 196.2) circle [x radius= 15.26, y radius= 15.26]   ;
                    \draw (123.1,196.2) node  [font=\large]  {$2$};
                    \draw  [color=black  ,draw opacity=1 ][fill={rgb,255:red,255;green,77;blue,61}  ,fill opacity=1 ]  (123.1, 87.2) circle [x radius= 15.26, y radius= 15.26]   ;
                    \draw (123.1,87.2) node  [font=\large]  {$1$};
                    \draw (198.1,144.3) node    {$3$};

                \end{tikzpicture}
                \caption{Seed $t$}
                $Z = X^{-f_2} \cdot\left(1+Y_2+Y_1 \cdot Y_2\right)$
            \end{subfigure}
            \hfill
            \begin{subfigure}{0.35\textwidth} %
                \centering
                \tikzset{every picture/.style={line width=0.75pt}} %

                \begin{tikzpicture}[x=0.75pt,y=0.75pt,yscale=-1,xscale=1]

                    \draw  [fill={rgb,255:red,65;green,159;blue,232}  ,fill opacity=1 ] (111,185) -- (134.2,185) -- (134.2,208.6) -- (111,208.6) -- cycle ;

                    \draw    (122.7,173.6) -- (122.6,141.6) -- (122.51,117) ;
                    \draw [shift={(122.5,115)}, rotate = 89.78] [color={rgb, 255:red, 0; green, 0; blue, 0 }  ][line width=0.75]    (10.93,-3.29) .. controls (6.95,-1.4) and (3.31,-0.3) .. (0,0) .. controls (3.31,0.3) and (6.95,1.4) .. (10.93,3.29)   ;
                    \draw    (181.37,167.24) -- (170.01,175.36) -- (155.98,186.31) -- (147.8,192.4) ;
                    \draw [shift={(146.2,193.6)}, rotate = 323.29] [color={rgb, 255:red, 0; green, 0; blue, 0 }  ][line width=0.75]    (10.93,-3.29) .. controls (6.95,-1.4) and (3.31,-0.3) .. (0,0) .. controls (3.31,0.3) and (6.95,1.4) .. (10.93,3.29)   ;
                    \draw  [fill={rgb,255:red,65;green,159;blue,232}  ,fill opacity=1 ] (187,131) -- (209.2,131) -- (209.2,157.6) -- (187,157.6) -- cycle ;

                    \draw    (144.2,98.6) -- (180.61,126.39) ;
                    \draw [shift={(182.2,127.6)}, rotate = 217.35] [color={rgb, 255:red, 0; green, 0; blue, 0 }  ][line width=0.75]    (10.93,-3.29) .. controls (6.95,-1.4) and (3.31,-0.3) .. (0,0) .. controls (3.31,0.3) and (6.95,1.4) .. (10.93,3.29)   ;

                    \draw  [color=black  ,draw opacity=1 ][fill={rgb,255:red,255;green,77;blue,61}  ,fill opacity=1 ]  (122.6, 87.2) circle [x radius= 15.26, y radius= 15.26]   ;
                    \draw (122.6,87.2) node  [font=\large]  {$1$};
                    \draw (198.1,144.3) node    {$3$};
                    \draw (122.6,196.8) node    {$2$};

                \end{tikzpicture}
                \caption{New seed $\mathfrak{f}_{\{2\}}(t)$ }
                $\mathfrak{f}_{\{2\}}(Z) = X^{-f_2}$
            \end{subfigure}
            \caption{Freezing operator}
            \label{Freezing operator}
        \end{figure}

{We retain the arrows between frozen vertices in
Figure~\ref{Freezing operator} to  better illustrate the effect of freezing on the quiver; such arrows are often omitted in the literature.}

\subsection{\texorpdfstring{{Construction of the rank-four seed}}{Construction of the rank-four seed}}
\label{app:gr27-seed-construction}

{This subsection records the triangulation, string diagram, and local
arrow construction of the double Bott--Samelson cell seed in
Example~\ref{subsec:worked-gr27}. The construction uses position labels
before applying $\sigma=(3\,4)$; its relabeled seed is the seed $t$ with
compatible quantum pair~\eqref{eq:gr27-compatible-pair}.}

        Let $J=\{1,2\}$ and
        $C=\left(\begin{smallmatrix}2&-1\\-1&2\end{smallmatrix}\right)$.
        For the standard positive braid generators $\sigma_1,\sigma_2$ of type $A_2$,
        take $\underline{\zeta}=(1)$ and $\underline{\eta}=(1,2,2,1,2)$, representing
        $\beta_{\underline{\zeta}}=\sigma_1$ and
        $\beta_{\underline{\eta}}=\sigma_1\sigma_2^2\sigma_1\sigma_2$.
        We construct a seed of the half-decorated double Bott--Samelson cell
        $\dot X_{\beta_{\underline{\eta}}}^{\beta_{\underline{\zeta}}}$ for
        $\mathrm{SL}_3(\mathbb C)$ using the signed word
        \[
            \underline{\mathbf i}=(-\underline{\zeta},\underline{\eta})=(-1,1,2,2,1,2).
        \]
        The seed construction follows
        \cite[Sections~6.1--6.2 and 7.1]{qin2023analogs}; we refer to
        \cite[Sections~2.1--2.2 and 3.1]{shen2021cluster} for the geometric background.
        Figure~\ref{fig:gr27-seed-construction}(\subref{fig:gr27-triangulation},\subref{fig:gr27-string-diagram})
        gives the triangulation $\Delta$ of
        $\Sigma_{\underline{\eta}}^{\underline{\zeta}}$ and its string diagram,
        defining the reduced seed
        $\dot{\mathbf t}(\underline{\mathbf i})
        =\dot{\mathbf t}(\underline{\zeta},\underline{\eta},\Delta)$.
        The interval immediately to the right of the node in $T_k$
        has position label $k$ and interval label
        \[
            \begin{array}{c|cccccc}
                k&1&2&3&4&5&6\\ \hline
                \text{interval label}&
                \binom{1}{0}&\binom{1}{1}&\binom{2}{0}&
                \binom{2}{1}&\binom{1}{2}&\binom{2}{2}.
            \end{array}
        \]
        The dashed left boundary intervals
        $\binom{1}{-1},\binom{2}{-1}$ are omitted; the right-unbounded
        intervals are frozen. Thus $I_{\mathrm f}=\{5,6\}$ and
        $I_{\mathrm{uf}}=\{1,2,3,4\}$, with position labels used for the quiver
        and exchange matrix.
        In the local arrow rule of
        Figure~\ref{fig:gr27-seed-construction}(\subref{fig:gr27-local-arrows}),
        $\ell_a^-,\ell_a^+$ lie immediately to the left and right of the 
        node on $L_a$, and $\ell_b$ intersects the triangle on the other layer.
        Combining these contributions, removing the left boundary vertices,
        and omitting arrows between frozen vertices gives the initial ice quiver in
        Figure~\ref{fig:gr27-seed-construction}(\subref{fig:gr27-initial-quiver}).

        \begin{figure}[htbp]
            \centering
            \begin{subfigure}[t]{0.48\textwidth}
                \centering
                \begin{tikzpicture}[x=0.90cm,y=0.85cm,
                    font=\small,text=black,draw=black,semithick,
                    every node/.style={draw=none}]
                    \coordinate (A) at (0,3);
                    \coordinate (B) at (1.2,3);
                    \foreach \j in {0,...,5}
                        \coordinate (P\j) at ({1.2*\j},0);
                    \fill[orange!12] (A)--(B)--(P1)--(P0)--cycle;
                    \draw (A)--(B)--(P5)--(P0)--cycle;
                    \foreach \j in {1,...,4} \draw (B)--(P\j);
                    \draw[orange!85!black,very thick] (B)--(P0);
                    \foreach \j in {1,...,4} \fill[black] (P\j) circle (1.3pt);
                    \node[above] at (0.6,3) {$-1$};
                    \node[above left] at (A) {$-\underline{\zeta}$};
                    \node[below left] at (P0) {$\underline{\eta}$};
                    \foreach \x/\a in {0.6/1,1.8/2,3.0/2,4.2/1,5.4/2}
                        \node[below] at (\x,0) {$\a$};
                    \node at (0.4,2) {$T_1$};
                    \foreach \x/\k in {0.8/2,1.6/3,2.4/4,3.2/5,4.0/6}
                        \node at (\x,1) {$T_\k$};
                \end{tikzpicture}
                \caption{The triangulation $\Delta$ of $\Sigma_{\underline{\eta}}^{\underline{\zeta}}$.}
                \label{fig:gr27-triangulation}
            \end{subfigure}\hfill
            \begin{subfigure}[t]{0.48\textwidth}
                \centering
                \begin{tikzpicture}[x=0.90cm,y=0.85cm,>=stealth,
                    font=\small,text=black,draw=black,semithick,
                    every node/.style={draw=none}]
                    \coordinate (A) at (0,3);
                    \coordinate (B) at (1.2,3);
                    \foreach \j in {0,...,5}
                        \coordinate (P\j) at ({1.2*\j},0);
                    \draw[black!55] (A)--(B)--(P5)--(P0)--cycle;
                    \foreach \j in {0,...,4} \draw[black!55] (B)--(P\j);
                    \node[above] at (0.6,3) {$-1$};
                    \foreach \x/\a in {0.6/1,1.8/2,3.0/2,4.2/1,5.4/2}
                        \node[below] at (\x,0) {$\a$};
                    \draw[gray,dashed] (-0.35,0.9)--(0.18,0.9);
                    \draw[gray,dashed] (-0.35,1.5)--(1.5,1.5);
                    \draw[cyan!65!blue] (0.18,0.9)--(4.9,0.9);
                    \draw[cyan!65!blue] (1.5,1.5)--(4.1,1.5);
                    \node[left,cyan!65!blue] at (-0.35,0.9) {$L_1$};
                    \node[left,cyan!65!blue] at (-0.35,1.5) {$L_2$};
                    \begin{scope}[draw=teal!85!black,thin]
                        \draw[->] (0.30,0.9) .. controls (0.30,0.72) and (0.06,0.72) .. (0.06,0.9);
                        \draw[->,dashed] (0.30,1.5)--(0.30,0.9);
                        \draw[->,dashed] (0.06,0.9)--(0.30,1.5);
                        \draw[->] (0.53,0.9) .. controls (0.53,0.72) and (1.06,0.72) .. (1.06,0.9);
                        \draw[->,dashed] (1.06,0.9)--(0.90,1.5);
                        \draw[->,dashed] (0.90,1.5)--(0.53,0.9);
                        \draw[->] (1.36,1.5) .. controls (1.36,1.32) and (1.67,1.32) .. (1.67,1.5);
                        \draw[->,dashed] (1.67,1.5)--(1.62,0.9);
                        \draw[->,dashed] (1.62,0.9)--(1.36,1.5);
                        \draw[->] (1.97,1.5) .. controls (1.97,1.32) and (2.26,1.32) .. (2.26,1.5);
                        \draw[->,dashed] (2.26,1.5)--(2.40,0.9);
                        \draw[->,dashed] (2.40,0.9)--(1.97,1.5);
                        \draw[->] (3.06,0.9) .. controls (3.06,0.72) and (3.55,0.72) .. (3.55,0.9);
                        \draw[->,dashed] (3.55,0.9)--(2.68,1.5);
                        \draw[->,dashed] (2.68,1.5)--(3.06,0.9);
                        \draw[->] (3.14,1.5) .. controls (3.14,1.32) and (3.48,1.32) .. (3.48,1.5);
                        \draw[->,dashed] (3.48,1.5)--(4.08,0.9);
                        \draw[->,dashed] (4.08,0.9)--(3.14,1.5);
                    \end{scope}
                    \foreach \x/\y in {0.18/0.9,0.78/0.9,1.5/1.5,
                        2.1/1.5,3.3/0.9,3.3/1.5}
                        \fill[black] (\x,\y) circle (2.0pt);
                    \node[red!75!black,below,fill=white,inner sep=1pt] at (0.48,0.9) {$\binom{1}{0}$};
                    \node[red!75!black,below,fill=white,inner sep=1pt] at (2.04,0.9) {$\binom{1}{1}$};
                    \node[red!75!black,above,fill=white,inner sep=1pt] at (1.8,1.5) {$\binom{2}{0}$};
                    \node[red!75!black,above,fill=white,inner sep=1pt] at (2.7,1.5) {$\binom{2}{1}$};
                    \node[blue,below,fill=white,inner sep=1pt] at (4.1,0.9) {$\binom{1}{2}$};
                    \node[blue,above,fill=white,inner sep=1pt] at (3.7,1.5) {$\binom{2}{2}$};
                \end{tikzpicture}
                \caption{The string diagram $D(\underline{\zeta},\underline{\eta},\Delta)$.}
                \label{fig:gr27-string-diagram}
            \end{subfigure}

            \medskip
            \begin{subfigure}[t]{0.54\textwidth}
                \centering
                \begin{tikzpicture}[>=stealth,semithick,
                    font=\small,text=black,draw=black,
                    mutable/.style={circle,draw=black,text=black,
                    fill={rgb,255:red,255;green,77;blue,61},minimum size=7mm,inner sep=0pt},
                    frozen/.style={rectangle,draw=black,text=black,
                    fill={rgb,255:red,65;green,159;blue,232},minimum size=7mm,inner sep=2pt}]
                    \node[mutable] (m1) at (0,0) {$1$};
                    \node[mutable] (m2) at (2.6,0) {$2$};
                    \node[mutable] (m3) at (1.4,1.5) {$3$};
                    \node[mutable] (m4) at (4.4,1.5) {$4$};
                    \node[frozen] (p) at (6,0) {$5$};
                    \node[frozen] (q) at (7.3,1.5) {$6$};
                    \draw[->] (m1)--(m2);
                    \draw[->] (m3)--(m4);
                    \draw[->] (m4)--(m2);
                    \draw[->] (m2)--(p);
                    \draw[->] (p)--(m4);
                    \draw[->] (m4)--(q);
                \end{tikzpicture}
                \caption{The initial ice quiver of $\dot{\mathbf t}(\underline{\mathbf i})$.}
                \label{fig:gr27-initial-quiver}
            \end{subfigure}\hfill
            \begin{subfigure}[t]{0.44\textwidth}
                \centering
                \begin{tikzpicture}[x=0.80cm,y=0.80cm,>=stealth,
                    font=\small,text=black,semithick,
                    every node/.style={draw=none}]
                    \begin{scope}
                        \draw[black!55] (0,0)--(2.4,0)--(1.2,2.4)--cycle;
                        \draw[cyan!65!blue] (0.2,1)--(2.2,1);
                        \draw[cyan!65!blue] (0.2,1.7)--(2.2,1.7);
                        \node[left,cyan!65!blue] at (0.2,1) {$L_a$};
                        \node[left,cyan!65!blue] at (0.2,1.7) {$L_b$};
                        \fill[black] (1.2,1) circle (1.8pt);
                        \draw[->,teal!85!black] (0.8,1) .. controls (0.8,0.65) and (1.6,0.65) .. (1.6,1);
                        \draw[->,dashed,teal!85!black] (1.6,1)--(1.2,1.7);
                        \draw[->,dashed,teal!85!black] (1.2,1.7)--(0.8,1);
                        \node[below left,inner sep=1pt] at (0.8,1) {$\ell_a^-$};
                        \node[below right,inner sep=1pt] at (1.6,1) {$\ell_a^+$};
                        \node[above,inner sep=1pt] at (1.2,1.7) {$\ell_b$};
                        \node[below] at (1.2,0) {$+a$};
                    \end{scope}
                    \begin{scope}[xshift=2.9cm]
                        \draw[black!55] (0,2.4)--(2.4,2.4)--(1.2,0)--cycle;
                        \draw[cyan!65!blue] (0.2,1)--(2.2,1);
                        \draw[cyan!65!blue] (0.2,1.7)--(2.2,1.7);
                        \fill[black] (1.2,1) circle (1.8pt);
                        \draw[->,teal!85!black] (1.6,1) .. controls (1.6,0.65) and (0.8,0.65) .. (0.8,1);
                        \draw[->,dashed,teal!85!black] (1.2,1.7)--(1.6,1);
                        \draw[->,dashed,teal!85!black] (0.8,1)--(1.2,1.7);
                        \node[below left,inner sep=1pt] at (0.8,1) {$\ell_a^-$};
                        \node[below right,inner sep=1pt] at (1.6,1) {$\ell_a^+$};
                        \node[above,inner sep=1pt] at (1.2,1.7) {$\ell_b$};
                        \node[above] at (1.2,2.4) {$-a$};
                    \end{scope}
                \end{tikzpicture}
                \caption{The local arrow contributions of a triangle.}
                \label{fig:gr27-local-arrows}
            \end{subfigure}
            \caption{The seed construction for
            $\underline{\mathbf i}=(-1,1,2,2,1,2)$.}
            \label{fig:gr27-seed-construction}
        \end{figure}
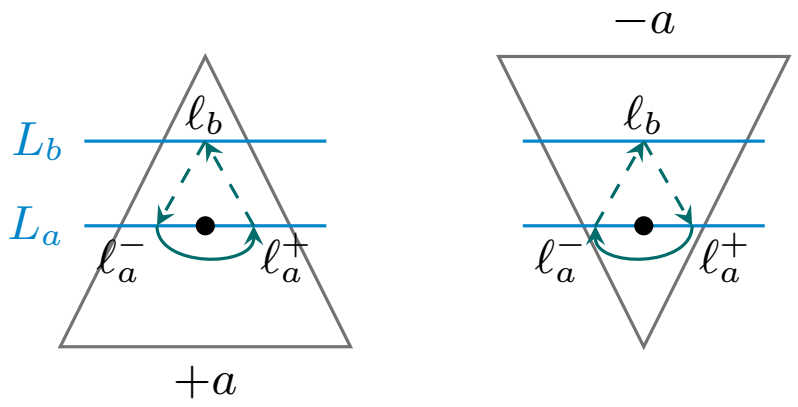

        In these labels, the initial exchange matrix is
        \[
            \tB_0:=\tB\bigl(\dot{\mathbf t}(\underline{\mathbf i})\bigr)
            =\begin{pmatrix}
                0&1&0&0\\
                -1&0&0&-1\\
                0&0&0&1\\
                0&1&-1&0\\
                0&-1&0&1\\
                0&0&0&-1
            \end{pmatrix},
        \]
        with rows $1,\ldots,6$ and columns $1,\ldots,4$; compare
        \cite[Lemma~6.3]{qin2023analogs}.
        Mutation at vertex $1$ flips the orange diagonal shared by $T_1,T_2$
        and gives $\underline{\mathbf i}'=(1,-1,2,2,1,2)$, with
        $\dot{\mathbf t}(\underline{\mathbf i}')
        =\mu_1\dot{\mathbf t}(\underline{\mathbf i})$ at the level of
        classical seeds \cite[Section~6.3]{qin2023analogs}.
        Put $t:=\sigma\dot{\mathbf t}(\underline{\mathbf i}')$, where
        $\sigma=(3\,4)$ acts as in \cite[Section~4.1]{qin2023analogs}:
        the order $(1,2,4,3,5,6)$ assigns old vertices $4,3$ to new labels $3,4$.
        Since vertex $1$ is incident only to $1\to2$, mutation reverses
        this arrow; relabeling gives Figure~\ref{fig:gr27-ice-quiver}.
        Its mutable quiver is $4\to3\to2\to1$.

{The resulting relabeled ice quiver is presented below; its principal
part and quantization are used in Example~\ref{subsec:worked-gr27}.}

        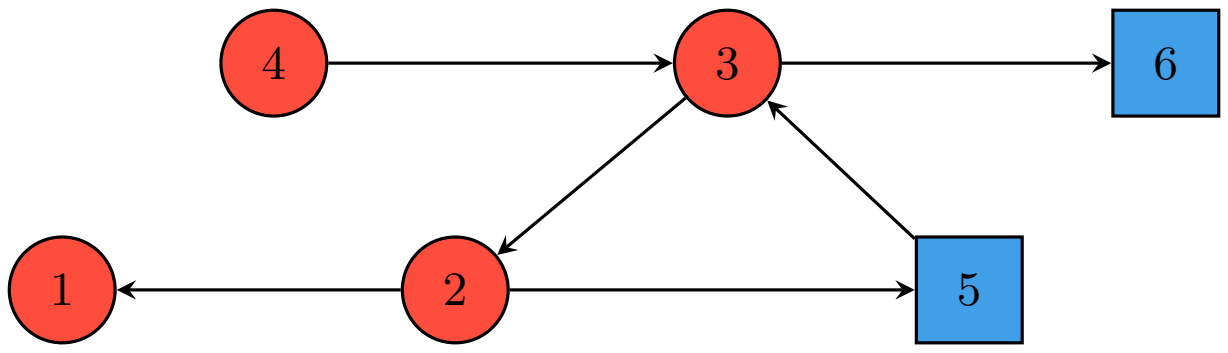
\begin{figure}[htbp]
            \centering
            \begin{tikzpicture}[
                >=stealth, semithick, font=\small, text=black, draw=black,
                mutable/.style={circle,draw=black,text=black,
                fill={rgb,255:red,255;green,77;blue,61},minimum size=7mm,inner sep=0pt},
                frozen/.style={rectangle,draw=black,text=black,
                fill={rgb,255:red,65;green,159;blue,232},minimum size=7mm,inner sep=2pt}]
                \node[mutable] (m1) at (0,0) {$1$};
                \node[mutable] (m2) at (2.6,0) {$2$};
                \node[mutable] (m3) at (4.4,1.5) {$3$};
                \node[mutable] (m4) at (1.4,1.5) {$4$};
                \node[frozen] (p) at (6,0) {$5$};
                \node[frozen] (q) at (7.3,1.5) {$6$};
                \draw[->] (m2) -- (m1);
                \draw[->] (m3) -- (m2);
                \draw[->] (m4) -- (m3);
                \draw[->] (m2) -- (p);
                \draw[->] (p) -- (m3);
                \draw[->] (m3) -- (q);
            \end{tikzpicture}
            \caption{{The ice quiver of the double Bott--Samelson seed $t$,
            {following the relabeling} $\sigma=(3\,4)$.}}
            \label{fig:gr27-ice-quiver}
        \end{figure}

\begingroup\color{black}
\subsection{Blockwise substitution in the rank-four example}
\label{app:gr27-blockwise-substitution-calculation}
We expand the calculation in Example~\ref{ex:gr27-blockwise-substitution},
retaining its notation $b_1,b_2,g_1,g_2,h_2,N,W,Q$ and its {choices of
injective cluster variables for the frozen and ambient seeds}. The compatible pair is \eqref{eq:gr27-compatible-pair},
and $D,A$ are the factors in \eqref{eq:gr27-factors} of
Example~\ref{subsec:worked-gr27}. All normalizations are at $t$.

Quantum mutation gives
\[
    I_1=X^{-f_1}+X^{-f_1+f_2},\qquad I_2=D,
\]
\[
    I_4=X^{-f_4+f_6}+X^{-f_3-f_4+f_6}
    +X^{-f_2-f_3+f_5}+X^{-f_1-f_2}+X^{-f_1}.
\]
The pairing $\Lambda(f_1,\deg^t D)=1$ gives
$\mathbf I_{g_1}^{t^{(1)}}=v^{-1}x_1*D$ and hence
\[
    W=[b_2*\mathbf I_{g_1}^{t^{(1)}}]^t=v^{-1}b_2*x_1*D.
\]
For the lower term, $\Lambda(g_2,f_3)=-1$ and
$\Lambda(h_2,f_3)=0$ give the degree and codegree normalizations in the example.

The remaining mutation and multiplication in the codegree step are
\[
    x_4(\mu_4t)=X^{f_3-f_4}+X^{-f_4},\qquad
    b_2*x_3=x_5+v^{-1}Q.
\]
The elements $x_5,Q$ are normalized localized cluster monomials of
$\mu_4(t^{(2)})$. Moreover, we have
\[
    \deg^t Q=g_2+f_3,\qquad
    \codeg^t(x_5)=f_5=h_2+f_3,\qquad
    \codeg^t Q=f_5-\tB e_3\succ_t f_5.
\]
Thus this multiplication is codegree-triangular; no further commutation
is needed for the lower term, since $I_{(1),\alpha(\lambda)}^t=1$.

For the ambient substitution, the required normalized products are
\[
    \begin{aligned}
        \mathbf I_{g_2}^t&=[x_2*I_4]^t=x_2*I_4,\\
        \mathbf I_{g_1+g_2}^t&=[x_5*x_1*I_4]^t=v^{-1}x_5*x_1*I_4,\\
        \mathbf I_{f_3-f_4+f_6}^t&=[x_3*I_4]^t=v^{-1}x_3*I_4,\\
        \mathbf I_{g_2+f_3}^t&=[x_2*x_3*I_4]^t=v^{-1}x_2*x_3*I_4,\\
        \mathbf I_{-f_1+f_3}^t&=[x_3*I_1]^t=x_3*I_1.
    \end{aligned}
\]
Each has $p_iq_i=0$ for every $i\in I_{\mathrm{uf}}$.
Their scalars follow from $\Lambda(f_2,\deg^t I_4)=0$ and
$\Lambda(f_1,\deg^t I_4)=\Lambda(f_3,\deg^t I_4)=1$.
The Laurent expansions give the ambient expansion of $b_2$ in the example and
\[
    Q=\mathbf I_{g_2+f_3}^t-v^{-1}x_5
    -v^{-2}\mathbf I_{-f_1+f_3}^t.
\]
For the leading term, the substitution parameters are
$(m,p,q)=(0,e_1,e_2)$. We have
$\Lambda(f_1,g_2)=\Lambda(f_1,\tB e_3)=\Lambda(f_1,\tB e_4)=0$ and
$\Lambda(\tB e_3,\deg^t D)=\Lambda(\tB e_4,\deg^t D)=0$.
Uniform commutation, followed by the ambient expansion of $b_2$, gives
\[
    W=[x_1*b_2*D]^t=[x_1*\mathbf I_{g_2}^t*D]^t
    -v^{-2}[x_1*I_1*D]^t.
\]
Using
\[
    x_2*D=x_5+v^{-1}\mathbf I_{-f_1+f_3}^t,\qquad
    x_1*I_1=1+v^{-1}x_2,
\]
together with $D*I_4=I_4*D$ and the commutation of $x_3$ with $x_1,x_2$,
we obtain
\[
    \begin{aligned}
        [x_1*\mathbf I_{g_2}^t*D]^t
        &=\mathbf I_{g_1+g_2}^t+v^{-1}[x_1*x_3*I_1*I_4]^t\\
        &=\mathbf I_{g_1+g_2}^t+v^{-1}\mathbf I_{f_3-f_4+f_6}^t
          +v^{-2}\mathbf I_{g_2+f_3}^t,\\
        [x_1*I_1*D]^t
        &=D+v^{-1}x_5+v^{-2}\mathbf I_{-f_1+f_3}^t.
    \end{aligned}
\]
The intermediate product $x_1*x_3*I_1*I_4$ has leading coefficient $v$.
Substituting these formulas and the expansion of $Q$ into
$N=W-v^{-1}x_5-v^{-2}Q$ cancels the
$\mathbf I_{g_2+f_3}^t$ and $\mathbf I_{-f_1+f_3}^t$ terms and gives the
final expansion in Example~\ref{ex:gr27-blockwise-substitution}.
\endgroup
\endgroup

    \bibliographystyle{amsalphaURL}
    \bibliography{referenceEprint}
\end{document}